\documentclass[a4paper,reqno,11pt]{amsart}
\usepackage[rgb,dvipsnames]{xcolor}
\usepackage[vmargin=1.18in,hmargin=28.972mm]{geometry}
\usepackage{amssymb,amsmath,esint,mathrsfs,bm,cite}
\usepackage{tikz}
\usepackage{microtype}
\usepackage[hidelinks]{hyperref}

\allowdisplaybreaks[4]
\numberwithin{equation}{section}
\newtheorem{theorem}{Theorem}[section]
\newtheorem{corollary}[theorem]{Corollary}
\newtheorem{lemma}[theorem]{Lemma}
\newtheorem{prop}[theorem]{Proposition}
\theoremstyle{definition}
\newtheorem{remark}[theorem]{Remark}

\theoremstyle{remark}
\newtheorem*{remark*}{Remark}
\newcommand{\RN}[1]{\textup{\uppercase\expandafter{\romannumeral#1}}}

\newcommand{\Div}{\operatorname{div}}
\def\bA{\mathbb{A}} 
 \def\cB{\mathcal{B}}
 \def\cC{\mathcal{C}}
 
\def\bE{\mathbb{E}} \def\cE{\mathcal{E}}
 
\def\bG{\mathbb{G}} 
 
\def\bI{\mathbb{I}} 
\def\bJ{\mathbb{J}} 
 \def\cK{\mathcal{K}}
 
 \def\cM{\mathcal{M}}
 \def\cN{\mathcal{N}}
 
\def\bP{\mathbb{P}} \def\cP{\mathcal{P}}
 \def\cQ{\mathcal{Q}}
\def\bR{\mathbb{R}} \def\cR{\mathcal{R}}
\def\bS{\mathbb{S}} 
 \def\cT{\mathcal{T}}

\def\bZ{\mathbb{Z}} \def\cZ{\mathcal{Z}}
\def\rd{\mathrm{d}}\def\ri{\mathrm{i}}
\def\Re{\operatorname{Re}}
\newcommand{\tdet}{\operatorname{det}}
\newcommand{\be}{\begin{equation}}
\newcommand{\ee}{\end{equation}}
\newcommand\lb{\label}\newcommand\eq{\eqref}
\newcommand{\pa}{\partial}
\newcommand{\dist}{\operatorname{dist}}
\newcommand{\diag}{\operatorname{diag}}

\begin{document}
\title[Higher derivative estimates in three dimensions]{Sharp higher derivative estimates for the three-dimensional conductivity problem}

\author[Y.~Gong]{Yihao Gong}
\address[Y.~Gong]{School of Mathematical Sciences, Beijing Normal University, Laboratory of Mathematics and Complex Systems, Ministry of Education, Beijing 100875, China}
\email{yhgong@mail.bnu.edu.cn}

\author[H.~Li]{Haigang Li}
\address[H.~Li]{School of Mathematical Sciences, Beijing Normal University, Laboratory of Mathematics and Complex Systems, Ministry of Education, Beijing 100875, China}
\email{hgli@bnu.edu.cn}

\begin{abstract}
We establish uniform pointwise estimates for the derivatives of the electric potential in a three-dimensional medium containing two nearly touching spheres of arbitrary fixed radii. The estimates hold at every order in each phase as the gap $\varepsilon$ and the relative conductivities $k_1,k_2>0$ vary independently.
For two highly conducting spheres, concentration is governed by $\varepsilon$ and $k_1^{-1}+k_2^{-1}$, and for two poorly conducting spheres by $\varepsilon$ and $k_1+k_2$.
The sharp rates involve a logarithmic correction in the first regime and an irrational exponent in the second. Both arise from the growth of positive harmonic functions for two killed Markov chains associated with the limiting reflection kernels at~\mbox{contact}.
A single uniform applied field yields matching lower bounds at every order.
We recover the optimal gradient blow-up rates $(\varepsilon|\log\varepsilon|)^{-1}$ and $\varepsilon^{-(2-\sqrt2)/2}$ in the perfectly conducting and insulating limits, respectively.
When the conductivities lie on opposite sides of the matrix value, the derivative bounds are independent of the gap and both conductivities.
\end{abstract}


\maketitle

\section{Introduction and main results}

\subsection{Background and motivation}\lb{sec:background}
In the regularity theory of elliptic transmission problems, two distinct degeneracies arise from the loss of uniform ellipticity and the vanishing separation of interfaces. At fixed ellipticity, interior gradient estimates may be independent of the distance between interfaces. In the perfectly conducting and insulating limits, however, gradients can blow up as the interfaces approach contact. For finite conductivities, the central problem is to determine the sharp dependence of the derivative estimates on the separation and the individual conductivities. Even for the same geometry, ellipticity ratio and applied field, the gradient may remain bounded or blow up at either of two distinct rates. For the three-dimensional conductivity equation with two spherical inclusions, we resolve this problem for derivatives of every order, allowing the separation and the two finite conductivities to vary independently.

One motivation for these estimates was the numerical study of failure in fiber composites by Babu\v{s}ka et al.~\cite{BASL99}. Bonnetier and Vogelius~\cite{BV00} were the first to prove that the gradient remains bounded near the point of contact of two disks with the same finite positive conductivity. Li and Vogelius~\cite{LV00} established gradient estimates independent of the distance between smooth interfaces in arbitrary dimensions. Li and Nirenberg~\cite{LN03} subsequently extended these estimates to elliptic systems, including linear elasticity. Ammari, Bonnetier, Triki and Vogelius~\cite{ABTV15} obtained uniform piecewise $C^{1,\alpha}$ estimates in two dimensions by an integral equation approach. Uniform estimates for higher derivatives at fixed ellipticity were recently established in~\cite{DX26,K25}.

The joint dependence of derivative estimates on the gap between inclusions and the conductivity contrasts has attracted sustained interest. {In particular,} Li and Vogelius~\cite[pp.~94--95, questions (b) and (c)]{LV00} asked how the gradient bound depends on ellipticity and whether analogous bounds hold for higher derivatives with smooth data. In his 2022~ICM lecture, Kang~\cite[Section~2.2, p.~5689]{K23} asked whether the estimates for two disks with opposite contrasts extend to more general shapes and to higher dimensions, {including the case of two spheres}. For a perfect conductor and an insulator, he also asked whether the gradient remains bounded and at what rate higher derivatives might blow up.

For two disks with gap $\varepsilon$ and relative conductivities $k_1,k_2$, Ammari, Kang and Lim~\cite{AKL05} combined single-layer potentials with the method of images, leading to matching gradient bounds for contrasts of the same sign~\cite{AKLLL07}.
Bonnetier and Triki~\cite{BT12} recovered the gradient blow-up rates for two equal disks from the Neumann--Poincar\'e spectrum (see also~\cite{BT13}).
Kang, Lim and Yun~\cite{KLY13} identified the singular field for two perfectly conducting or two insulating disks.
Ammari, Ciraolo, Kang, Lee and Yun~\cite{ACKLY13} used osculating disks to describe the singular field for smooth strictly convex inclusions.
For perfect conductors in two and three dimensions, Li~\cite{Li20} derived gradient asymptotics by energy iteration.

For two adjacent disks of arbitrary fixed radii and finite conductivities, Dong and Li~\cite{DL19} constructed a Green function for the nonhomogeneous equation by successive circle inversions.
For normalized piecewise $C^{m-1,\gamma}$ divergence data, they obtained
\[
 |D^m u|\le\frac{C}{(1-|\theta_1\theta_2|+\sqrt{\varepsilon})^m},\qquad m\ge1,
\]
where $\theta_i:=\frac{1-k_i}{1+k_i}$ for $i=1,2$.
This estimate answers the questions of Li and Vogelius~\cite{LV00} for two disks.
For opposite contrasts ($\theta_1\theta_2<0$), however, it does not capture the cancellation in the reflection series.
Using a spectral expansion, Ji and Kang~\cite{JK23,JK23corr} obtained a gradient bound independent of $\varepsilon,k_1,k_2$ for suitably weighted, compactly supported piecewise $C^{1,\gamma}$ data.
Dong and Yang~\cite{DY23} proved uniform bounds of order $m$ for $\theta_1\theta_2<-\tfrac12$ and normalized piecewise $C^{2m-1,\gamma}$ data and posed the higher-dimensional problem~\cite[pp.~15, 21]{DY26}.

Consider two spheres in $\bR^3$ of fixed radii $r_1,r_2$, separation $\varepsilon$ and relative conductivities $k_1,k_2>0$. For a spherical harmonic of degree $\ell$, the reflection coefficient on sphere $i$ is
$\frac{(1-k_i)\ell}{(1+k_i)\ell+1}$, $\ell\ge1$.
Since changing centers mixes degrees, even a linear applied field leads to an infinite system of coupled modes. Write $\log^+z=\max\{\log z,0\}$. For normalized piecewise $C^{m-1,\gamma}$ divergence data, $m\ge1$, Theorems~\ref{thm:general} and~\ref{thm:intromixed} give the following rates for $|D^m u|$ in the matrix and $(1+k_i)|D^m u|$ in sphere $i$, up to a factor $C_m$:
\[
\begin{array}{@{}l@{\qquad}l@{\qquad}l@{}}
\displaystyle 1+\lambda_+^{-m-1}\Bigl(1+\log^+\!\frac{1}{\lambda_+}\Bigr)^{-1}
 & \text{if } k_1,k_2>1, & \displaystyle \lambda_+:={\sqrt{\frac{\varepsilon}{r_1+r_2}}}+{\frac1{k_1}+\frac1{k_2}},\\[12pt]
\displaystyle 1+\lambda_-^{\sqrt2-1-m}
 & \text{if } k_1,k_2<1, & \displaystyle \lambda_-:={\sqrt{\frac{\varepsilon}{r_1+r_2}}}+k_1+k_2,\\[9pt]
1 & \multicolumn{2}{@{}l}{\text{if } (k_1-1)(k_2-1)\le0.}
\end{array}
\]
For comparison, the planar estimates of Dong and Li~\cite{DL19} give $C_m/\lambda_+^m$ and $C_m/\lambda_-^m$ in the first two regimes, respectively, with the same interior weights. Thus the transition scales are unchanged in three dimensions, but the two blow-up rates differ.
With the $x_1$-axis along the line of centers (Figure~\ref{fig:geometry}), the single incident field $H=x_1+x_2$ attains both blow-up rates for the weighted derivative maxima in each phase (Theorem~\ref{thm:affine}). For $m=1$ we recover the optimal gradient blow-up rates in three dimensions, $(\varepsilon|\log\varepsilon|)^{-1}$ in the perfectly conducting limit~\cite{BLY09,LY09,KLY14,Li20} and $\varepsilon^{-(2-\sqrt2)/2}$ in the insulating limit~\cite{DLY25,Y16} (see also~\cite{DLY24,LY23,W23}). For any fixed entire harmonic incident field, phasewise derivatives of every order are uniformly bounded on compact sets as the gap closes between an insulator and a perfect conductor (Remark~\ref{rem:mixedlimit}).

\vspace{0pt plus 8pt}
At contact the normalized kernels define two Markov chains tracking the sphere and the harmonic degree. The logarithm and the irrational exponent arise from their different killing rules. For perfect conductors the chain is killed on hitting zero. For insulators it can be killed at every step, with probability $1/(\ell+1)$ at degree $\ell$. The asymptotics of the corresponding harmonic weights determine the two concentration rates for positive gaps and finite conductivities.

\begingroup
\setlength{\abovedisplayskip}{5pt plus 2pt minus 3pt}
\setlength{\belowdisplayskip}{5pt plus 2pt minus 3pt}
\setlength{\belowdisplayshortskip}{3pt plus 1pt minus 2pt}
\displaywidowpenalty=10000
\subsection{The problem and normalization}
\leavevmode Let $\cB_i=B_{r_i}(\bm o_i)\subset\bR^3$, $S_i=\pa\cB_i$, $i=1,2$, with fixed $r_i>0$ and gap $0<\varepsilon\le\varepsilon_0$. Center $x=(x_1,x')$, $x'=(x_2,x_3)$, at the gap midpoint, with coordinate vectors $\bm e_1,\bm e_2,\bm e_3$ and $\bm e_1$ pointing from $\bm o_1$ to $\bm o_2$. Then
\[
\bm o_1=-\Bigl(r_1+\frac{\varepsilon}{2}\Bigr)\bm e_1,\qquad \bm o_2=\Bigl(r_2+\frac{\varepsilon}{2}\Bigr)\bm e_1,\qquad \cB_0:=\bR^3\setminus(\overline\cB_1\cup\overline\cB_2).
\]
Fix domains $D_1\Subset D$ with $\overline{\cB_1}\cup\overline{\cB_2}\subset D_1$ for all such $\varepsilon$ (Figure~\ref{fig:geometry}).

\begingroup
\setlength{\intextsep}{8pt plus 1pt minus 2pt}
\begin{figure}[!htb]
\centering
\begin{tikzpicture}[x=1.05cm,y=1.05cm,>=stealth,font=\small,scale=0.78,transform shape]
\draw[gray!65,line width=0.5pt] (0.15,0) ellipse (6.60 and 3.30);
\draw[gray!75,densely dashed,line width=0.5pt] (0.15,0) ellipse (5.60 and 2.65);
\node[fill=white,inner sep=1pt] at (5.75,1.75) {$\partial D$};
\node[fill=white,inner sep=1pt] at (4.25,1.80) {$\partial D_1$};
\pgfdeclareradialshading{lightsphere}{\pgfpoint{-4bp}{5bp}}{color(0bp)=(white);color(15bp)=(gray!8);color(25bp)=(gray!20)}
\shade[shading=lightsphere] (-1.05,0) circle (0.85);
\shade[shading=lightsphere] (1.20,0) circle (1.00);
\draw[gray!60,line width=0.55pt] (-1.05,0) circle (0.85);
\draw[gray!60,line width=0.55pt] (1.20,0) circle (1.00);
\draw[gray!45,densely dashed,line width=0.35pt] (-0.20,0) arc[start angle=0,end angle=180,x radius=0.85,y radius=0.24];
\draw[gray!50,line width=0.35pt] (-1.90,0) arc[start angle=180,end angle=360,x radius=0.85,y radius=0.24];
\draw[gray!45,densely dashed,line width=0.35pt] (2.20,0) arc[start angle=0,end angle=180,x radius=1.00,y radius=0.28];
\draw[gray!50,line width=0.35pt] (0.20,0) arc[start angle=180,end angle=360,x radius=1.00,y radius=0.28];
\draw[->,gray!80,line width=0.45pt] (-4.05,0) -- (4.35,0) node[right,text=black] {$x_1$};
\fill (-1.05,0) circle (1.25pt);
\fill (1.20,0) circle (1.25pt);
\fill (-0.20,0) circle (1.25pt);
\fill (0.20,0) circle (1.25pt);
\node[above right=1pt,font=\scriptsize] at (-1.05,0) {$\bm o_1$};
\node[above left=1pt,font=\scriptsize] at (1.20,0) {$\bm o_2$};
\node[font=\scriptsize,fill=white,inner sep=0.5pt] at (0,-0.27) {$0$};
\draw[->,line width=0.5pt] (-1.05,0) -- (-1.59637,0.65114) node[midway,above right=1pt] {$r_1$};
\draw[->,line width=0.5pt] (1.20,0) -- (1.84279,0.76604) node[midway,above left=1pt] {$r_2$};
\node[font=\scriptsize] at (-1.05,-0.51) {$\cB_1$};
\node[font=\scriptsize] at (1.20,-0.55) {$\cB_2$};
\draw[gray!65,line width=0.4pt] (-0.20,-0.08) -- (-0.20,-1.72);
\draw[gray!65,line width=0.4pt] (0.20,-0.08) -- (0.20,-1.72);
\draw[<->,line width=0.5pt] (-0.20,-1.65) -- (0.20,-1.65) node[midway,below=2pt] {$\varepsilon$};
\end{tikzpicture}
\caption{The two spheres and their closest points $\pm(\varepsilon/2)\bm e_1$. The gap is enlarged for clarity.}
\lb{fig:geometry}
\end{figure}
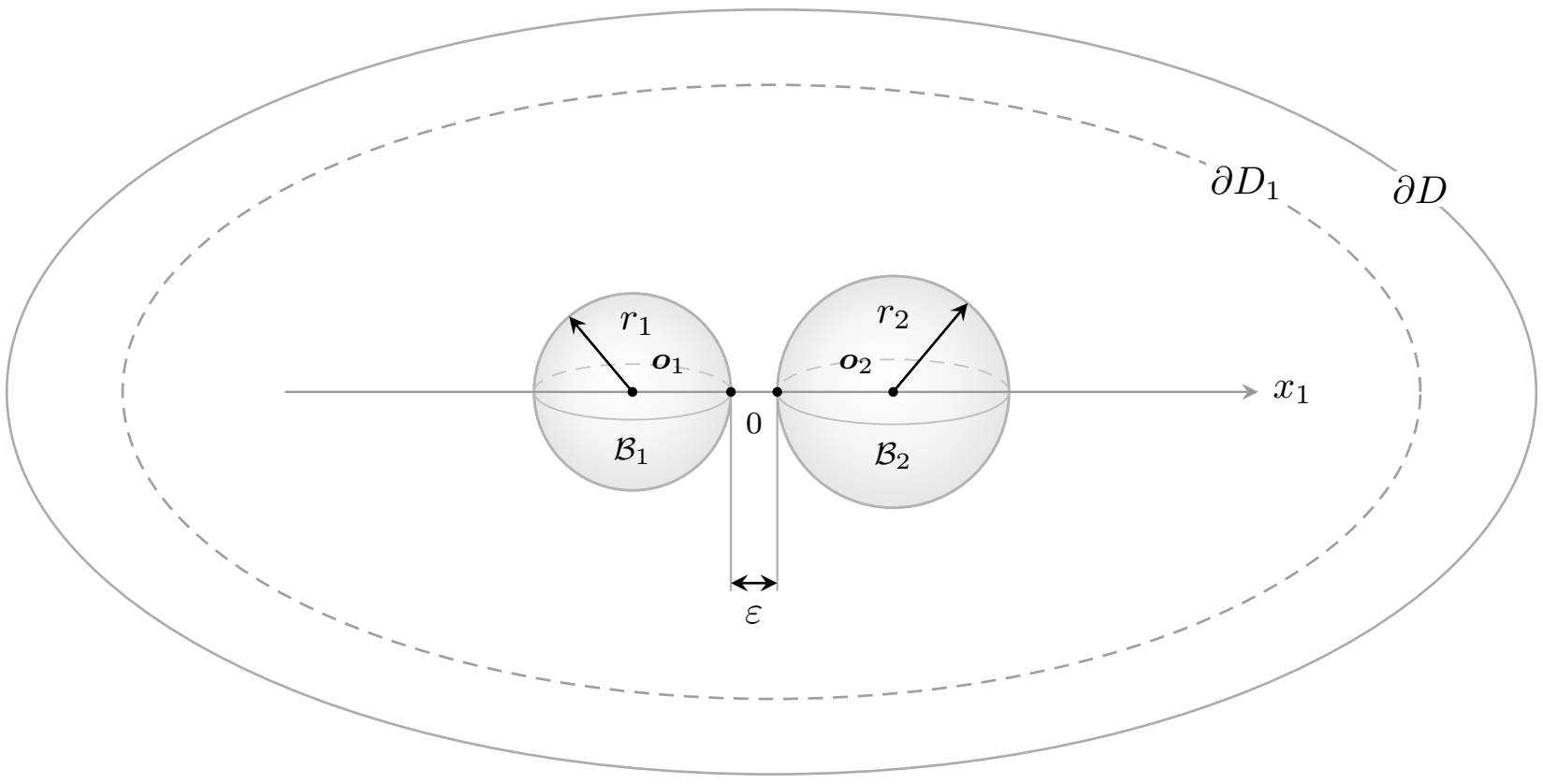
\endgroup

Normalize $k_0=1$ in the matrix. Phase subscripts denote restrictions, e.g., $u_j=u|_{D\cap\cB_j}$, $j=0,1,2$, and likewise for $\bm f$. For $k_1,k_2>0$ consider weak solutions $u\in H^1(D)$ of
\be\lb{equation}
\Div(a_{k_1,k_2}\nabla u)=\Div\bm f\quad\text{in }D,\qquad
\text{where } a_{k_1,k_2}=1+(k_1-1)\mathbf1_{\cB_1}+(k_2-1)\mathbf1_{\cB_2}.
\ee
For an integer $m\ge1$ and $0<\gamma<1$, assume
\be\lb{data}
\|u\|_{L^2(D)}\le M_m,\qquad
\|\bm f_j\|_{C^{m-1,\gamma}(\overline{D\cap\cB_j})}\le M_m\min\{1,k_j\},\qquad j=0,1,2,
\ee
for some $M_m>0$. The factor $\min\{1,k_j\}$ controls both $\bm f_j$ and the normalized datum $\bm f_j/k_j$. The matrix H\"older seminorm includes pairs of points on opposite sides of the gap.

With $\nu_i$ the outward unit normal to $\cB_i$, \eq{equation} is equivalent to
\be\lb{transmission}
\left\{
\begin{alignedat}{3}
k_j\Delta u_j &= \Div\bm f_j &&\qquad\text{in }D\cap\cB_j, &\qquad j&=0,1,2,\\
u_i &= u_0 &&\qquad\text{on }S_i, & i&=1,2,\\
(k_i\nabla u_i-\bm f_i)\cdot\nu_i &= (\nabla u_0-\bm f_0)\cdot\nu_i &&\qquad\text{on }S_i, & i&=1,2.
\end{alignedat}
\right.
\ee
The phase equations hold in distributions. For $\varepsilon>0$ the interface conditions hold pointwise by Lemma~\ref{lem:oneinterface}. Integrating the current balance over each ball gives
\be\lb{balance}
\int_{S_i}(\nabla u_0-\bm f_0)\cdot\nu_i\,\rd S=0,\qquad i=1,2.
\ee

We use the operator norm of each phasewise derivative, including one-sided traces. Unless stated otherwise, constants may depend on $m,\gamma,r_1,r_2,\varepsilon_0,D_1,D$ and are uniform in $\varepsilon,k_1,k_2$, with no restriction on $k_1/k_2$.

\subsection{Same-side conductivities}
Recall $\lambda_\pm=\sqrt{\varepsilon/(r_1+r_2)}+k_1^{\mp1}+k_2^{\mp1}$ from Subsection~\ref{sec:background}. Write $\bm z_i^*=(-1)^i(\varepsilon/2)\bm e_1$ for the facing pole of $S_i$. In the matrix, $\lambda_\pm$ determine the transverse scale of concentration.

\begin{theorem}\lb{thm:general}
Assume~\eq{equation}--\eq{data}.\par\nopagebreak[4]
\textup{(i) Two high conductivities.} If $k_1,k_2\ge2$, then
\be\lb{upperh}
\begin{aligned}
|D^mu_0(x)|\le C_mM_m{\Biggl[1+\biggl(\lambda_++\frac{|x'|}{r_1+r_2}\biggr)^{-m-1}\biggl(1+\log^+\!\frac{1}{\lambda_+}\biggr)^{-1}\Biggr]},&\quad x\in D_1\cap\cB_0,\\[3pt]
(1+k_i)\|D^mu_i\|_{L^\infty(\cB_i)}\le C_mM_m{\Biggl[1+\lambda_+^{-m-1}\biggl(1+\log^+\!\frac{1}{\lambda_+}\biggr)^{-1}\Biggr]},&\quad i=1,2.
\end{aligned}
\ee

\textup{(ii) Two low conductivities.} If $0<k_1,k_2\le\frac12$, then
\begin{alignat}{2}
|D^mu_0(x)|&\le C_mM_m{\Biggl[1+\biggl(\lambda_-+\frac{|x'|}{r_1+r_2}\biggr)^{\sqrt2-1-m}\Biggr]},&\quad &x\in D_1\cap\cB_0,\lb{uppers}\\[3pt]
(1+k_i)|D^mu_i(x)|&\le C_mM_m{\Biggl[1+\biggl(\lambda_-+\frac{|x-\bm z_i^*|}{r_1+r_2}\biggr)^{\sqrt2-1-m}\Biggr]},&\quad &x\in\cB_i,\quad i=1,2.\lb{inners}
\end{alignat}

\textup{(iii) One moderate conductivity.} If either conductivity lies in $[\eta,\eta^{-1}]$, $0<\eta\le1$, then
\[
\|D^mu_0\|_{L^\infty(D_1\cap\cB_0)}+\sum_{i=1}^2(1+k_i)\|D^mu_i\|_{L^\infty(\cB_i)}\le C_{m,\gamma,\eta}M_m.
\]
In all three cases, for every $\delta>0$ and $j=0,1,2$,
\[
(1+k_j)|D^mu_j(x)|\le C_{m,\delta}M_m,\qquad
 x\in D_1\cap\cB_j,\quad \min_{i=1,2}|x-\bm z_i^*|\ge\delta.
\]
\end{theorem}

\begin{remark*}
Lian and Qin~\cite{LQ22} found the transition scale in \textup{(i)} for the contact capacitance of two dielectric particles, with relative permittivities in place of $k_i$ (see also~\cite{BO77,P88}).
\end{remark*}

\begin{corollary}\lb{cor:model}
For unit balls of equal conductivity $k$, assume~\eq{equation}--\eq{data}. Each of the norms $\|D^mu_0\|_{L^\infty(D_1\cap\cB_0)}$ and $(1+k)\|D^mu_i\|_{L^\infty(\cB_i)}$, $i=1,2$, is bounded by
\be\lb{equalh}
C_{m,\gamma}M_m
\begin{cases}
{1+(\sqrt\varepsilon+k^{-1})^{-m-1}\biggl[1+\log^+\!\dfrac{1}{\sqrt\varepsilon+k^{-1}}\biggr]^{-1}},&k\ge2,\\[10pt]
{1+(\sqrt\varepsilon+k)^{\sqrt2-1-m}},&0<k\le\dfrac12,\\[9pt]
1,&\dfrac12<k<2.
\end{cases}
\ee
\end{corollary}

To test sharpness, take an entire harmonic field $H$ and let $u\in H^1_{\rm loc}(\bR^3)$ solve
\be\lb{incident}
\Div(a_{k_1,k_2}\nabla u)=0\quad\text{in }\bR^3,\qquad u-H=O(|x|^{-2})\quad\text{as }|x|\to\infty.
\ee
Let $u_+$ denote the solution of~\eq{incident} with $H=x_1$ and $u_-$ the solution with $H=x_2$. For $j=0,1,2$, write $u_{j,\pm}:=u_\pm|_{\cB_j}$.

\begin{theorem}[Sharpness]\lb{thm:affine}
For every $m\ge1$ there exist $c_m,\rho_m>0$ such that the following bounds hold for $j=0,1,2$.

\textup{(i)} If $k_1,k_2\ge2$ and $\lambda_+\le\rho_m$, then
\[
(1+k_j)\|D^mu_{j,+}\|_{L^\infty(D_1\cap\cB_j)}\ge c_m{\Biggl[1+\lambda_+^{-m-1}\biggl(1+\log^+\!\frac{1}{\lambda_+}\biggr)^{-1}\Biggr]}.
\]
\textup{(ii)} If $0<k_1,k_2\le\frac12$ and $\lambda_-\le\rho_m$, then
\[
(1+k_j)\|D^mu_{j,-}\|_{L^\infty(D_1\cap\cB_j)}\ge c_m{\Bigl[1+\lambda_-^{\sqrt2-1-m}\Bigr]}.
\]
For $m=1$ the restrictions $\lambda_\pm\le\rho_m$ may be dropped. In the matrix $(j=0)$ one may restrict the supremum to $D_1\cap\cB_0\cap B_{(r_1+r_2)\lambda_\pm}(\bm z_i^*)$ for either pole $i=1,2$. {The solution for $H=x_1+x_2$ satisfies both bounds in their respective regimes.}
\end{theorem}

\endgroup
\setlength{\abovedisplayskip}{4pt plus 2pt minus 3pt}
\setlength{\belowdisplayskip}{4pt plus 2pt minus 3pt}
\setlength{\abovedisplayshortskip}{0pt plus 2pt}
\setlength{\belowdisplayshortskip}{3pt plus 1pt minus 2pt}
\begin{remark}[Perfect conductors and insulators]
At fixed gap the proof of Corollary~\ref{cor:midpoint} gives convergence in every $C^m$ norm up to the interfaces for the scattered fields outside and the potentials inside. By~\eq{transmission}--\eq{balance}, the limit $u_+^\infty$ as $k_1,k_2\to\infty$ is constant on each ball with zero total exterior flux through its boundary. The limit $u_-^0$ as $k_1,k_2\to0$ has zero exterior normal derivative on each sphere and extends harmonically inside. Thus~\eq{affine} and Theorem~\ref{thm:affine} give, as $\varepsilon\to0$,
\[
\begin{aligned}
 c_m\varepsilon^{-(m+1)/2}|\log\varepsilon|^{-1}
 &\le \|D^mu_+^\infty\|_{L^\infty(\cB_0)}
 \le C_m\varepsilon^{-(m+1)/2}|\log\varepsilon|^{-1},\\
 c_m\varepsilon^{(\sqrt2-1-m)/2}
 &\le \|D^mu_-^0\|_{L^\infty(\cB_0)}
 \le C_m\varepsilon^{(\sqrt2-1-m)/2}.
\end{aligned}
\]
The second rate also holds in each ball. For uniform finite element estimates in the perfectly conducting case see~\cite{LLY24,LLLZ26}.
\end{remark}

\subsection{Mixed conductivities and the ellipticity ratio}\lb{sec:mixed-intro}
The next bound remains uniform even when one conductivity tends to zero and the other to infinity.
\begin{theorem}\lb{thm:intromixed}
Assume~\eq{equation}--\eq{data}. If $(k_1-1)(k_2-1)\le0$, then
\be\lb{mixeduniform}
\|D^mu_0\|_{L^\infty(D_1\cap\cB_0)}+\sum_{i=1}^2(1+k_i)\|D^mu_i\|_{L^\infty(\cB_i)}\le C_{m,\gamma}M_m,
\ee
uniformly in $\varepsilon,k_1,k_2$.
\end{theorem}

\begin{remark}[One insulator and one perfect conductor]\lb{rem:mixedlimit}
For entire harmonic $H$ in~\eq{incident} and fixed $\varepsilon>0$, Section~\ref{sec:mixed} gives $u_j\to u_j^{0,\infty}$ in $C^m_{\rm loc}(\overline{\cB_j})$ as $(k_1,k_2)\to(0,\infty)$. The exterior limit satisfies
\[
 \pa_{\nu_1}u_0^{0,\infty}=0\quad\text{on }S_1,\qquad
 u_0^{0,\infty}=\mathrm{const}\quad\text{on }S_2,\qquad
 \int_{S_2}\pa_{\nu_2}u_0^{0,\infty}\,\rd S=0.
\]
The interior limits extend the traces harmonically. For every $m\ge1$, the three norms $\|D^m u_j^{0,\infty}\|_{L^\infty(D_1\cap\cB_j)}$ remain bounded as $\varepsilon\to0$. For this limiting problem, Dong and Yang~\cite[Theorem~1.4]{DY23} proved exponential decay of derivatives in the gap between smooth strictly convex inclusions in any dimension $n\ge2$. For two spheres in three dimensions, Theorem \ref{thm:intromixed} resolves the higher-dimensional problem for opposite contrasts raised by Kang, and subsequently reformulated by Dong and Yang, under the normalization ~\eq{data}.
\end{remark}

\smallskip\textit{Three regimes at the same ellipticity ratio.}
For two unit spheres take $H=x_1+x_2$ and $\varepsilon=K^{-2}$. In each case the ellipticity ratio is $K$. As $K\to\infty$,
\[
\begin{aligned}
 c\,\frac{K^2}{1+\log K}\le|\nabla u(0)|&\le C\,\frac{K^2}{1+\log K} &&(k_1=k_2=K),\\
 cK^{2-\sqrt2}\le|\nabla u(0)|&\le CK^{2-\sqrt2} &&(k_1=k_2=K^{-1}),\\
 |\nabla u(0)|&\le C &&(k_1=\sqrt K,\ k_2=\frac1{\sqrt K}).
\end{aligned}
\]
Symmetry gives $\pa_1u(0)=\pa_1u_+(0)$ and $\pa_2u(0)=\pa_2u_-(0)$. Apply Corollary~\ref{cor:midpoint} for the lower bounds and Theorems~\ref{thm:general} and~\ref{thm:intromixed} with Proposition~\ref{prop:loading} for the upper bounds.

Thus the ellipticity ratio alone does not determine the strength of field concentration. The next corollary, however, gives the sharp dependence of the uniform derivative bound on $K$. In the first configuration, $\|D^m u_0\|_{L^\infty(D_1\cap\cB_0)}$ attains this rate for every $m\ge1$.

\begin{corollary}[Ellipticity dependence for two spheres]\lb{cor:ellipticity}
Let $D$ be bounded and $K\ge1$. Consider all $0<\varepsilon\le\varepsilon_0$ and $k_1,k_2>0$ with
$\frac{\max\{1,k_1,k_2\}}{\min\{1,k_1,k_2\}}\le K$.
For $m\ge1$, let $\cC_m(K)$ be the least constant such that every weak solution of~\eq{equation} with $\bm f=0$ satisfies
\be\lb{CmK}
\max_{0\le j\le2}\|D^m u_j\|_{L^\infty(D_1\cap\cB_j)}\le\cC_m(K)\|u\|_{L^2(D)}.
\ee
Then
\be\lb{lowerbound}
\frac{c_m K^{m+1}}{1+\log K}\le\cC_m(K)\le\frac{C_m K^{m+1}}{1+\log K},\qquad K\ge1.
\ee
\end{corollary}

\begin{proof}
{For $u\ne0$ take $\gamma=1/2$ and $M_m=\|u\|_{L^2(D)}$ in~\eq{data}. If some $k_i\in[1/2,2]$, Theorem~\ref{thm:general}\textup{(iii)} with $\eta=1/2$ bounds the left side of~\eq{CmK} by $C_mM_m$ independently of $K$. Theorem~\ref{thm:intromixed} gives the same bound for opposite contrasts. In the remaining cases $K^{-1}\le k_i\le K$ implies $\lambda_\pm\ge K^{-1}$. The upper bound follows from Theorem~\ref{thm:general}\textup{(i)--(ii)} since $t^{m+1}(1+\log^+(1/t))$ increases and $K^{m+1-\sqrt2}\le K^{m+1}/(1+\log K)$.} For large $K$ take $k_1=k_2=K$ and $\varepsilon=K^{-2}$, so $K\lambda_+=2+(r_1+r_2)^{-1/2}$. {Proposition~\ref{prop:loading} gives $\|u_+\|_{L^2(D)}\le C_D$ uniformly in $K$. Since $k_0=1$, Theorem~\ref{thm:affine}\textup{(i)} with $j=0$ and~\eq{CmK} give the lower bound.} For bounded $K$ take $k_1=k_2=1$ and $u=\Re[(x_1+\ri x_2)^m]$.
\end{proof}

This lower bound also applies to the piecewise smooth, possibly anisotropic coefficients of Li and Vogelius~\cite{LV00}. Indeed, the class $\lambda\bI\le\bA\le\Lambda\bI$ contains $\bA=\lambda a_{K,K}\bI$ for $K=\Lambda/\lambda$.

\subsection{Outline of the proof}
\leavevmode {The novelty of this paper is to combine a probabilistic analysis of how spherical harmonic degrees evolve under reflection with uniform estimates for the elliptic transmission problem. For the affine fields of Theorem~\ref{thm:affine}, the gap and the conductivities select a degree scale $1/\lambda_\pm$ common to derivatives of every fixed order as $\lambda_\pm\to0$. At this scale the harmonic weights of the limiting reflection kernels account for the logarithmic correction at high conductivities and the irrational exponent at low conductivities.}

{For the divergence data in~\eq{data}, Section~\ref{sec:green} reduces the problem to harmonic incident fields $h_i$ on $\cB_i$ satisfying}
\[
 h_i=g_i+\cR_jh_j,\qquad \|g_i\|_{C^{m,\gamma}(\overline\cB_i)}\le C_mM_m,\qquad i,j\in\{1,2\},\ i\ne j,
\]
{where $g_i$ is harmonic in $\cB_i$ and $\cR_j$ denotes reflection at $S_j$. For an applied field $H$, $g_i=H|_{\cB_i}$.}

\smallskip{\textit{The origin of the two rates.}
For $H=x_1$ with $k_i\ge2$ and $H=x_2$ with $k_i\le1/2$, the coefficients $\widehat h_{i,n}^\pm$ in~\eq{incidence} are nonnegative. In the moment of order $m-1$, degree $\ell=n+1$ has weight $\ell^{m-1}$. For each fixed $m\ge1$ and small $\lambda_\pm$, Proposition~\ref{prop:resolv} shows that degrees comparable to $1/\lambda_\pm$ carry at least a fixed fraction of this moment. For $m=1$ this moment is the total mass.
The proof uses the discrete potential theory of two Markov chains with negative binomial transitions and different killing rules. At contact the harmonic weights of the limiting kernels satisfy, for $\ell\ge1$,}
\[
 c\,\frac{\log(1+\ell)}{\ell}\le W_i^+(\ell)\le C\,\frac{\log(1+\ell)}{\ell},
 \qquad c\ell^{\sqrt2-1}\le W_i^-(\ell)\le C\ell^{\sqrt2-1}.
\]
{For conductors the potential kernel $A_i$ grows logarithmically and $W_i^+(\ell)=r_iA_i(\ell)/\ell$ tends to zero. For insulators cancellation of the leading drift of a shifted power gives $\sigma^2+2\sigma-1=0$ for its exponent.}

{The Doob transform turns the limiting reflection kernels into transition probabilities. Start at degree one on $S_i$ and let $\ell_s$ be the degree after $s$ reflections. The weight ratios telescope. After $q$ round trips the terminal weight in the moment and the gap factor are, respectively,}
\[
 \frac{W_i^\pm(1)\,\ell_{2q}^{m-1}}{W_i^\pm(\ell_{2q})},\qquad
 \left(1+\frac{\varepsilon}{r_1+r_2}\right)^{-\mathcal S_{2q}},\qquad
 \mathcal S_{2q}:=\sum_{s=0}^{2q-1}(\ell_s+\ell_{s+1}+1).
\]
{The conductivity factors depend on the departure degrees, but each sphere contributes $q$ departures. Thus~\eq{ratios} bounds their product below by $\exp[-4q(k_1^{\mp1}+k_2^{\mp1})]$. By~\eq{paths}, with probability at least $1/8$ under the transformed law, $q\le\ell_{2q}\le Cq$ and $\mathcal S_{2q}\le Cq^2$. On these paths the gap factor is at least $\exp(-C\varepsilon q^2)$. For $1\le q\le2/\lambda_\pm$ both lower bounds are uniform and the combined contribution of $2q$ and $2q+1$ reflections is comparable to}
\[
 \frac{q^{m-1}}{W_i^\pm(q)},\qquad\text{hence to}\qquad
 \begin{cases}
 \displaystyle\frac{q^m}{1+\log q}&\text{for conductors},\\[4pt]
 q^{m-\sqrt2}&\text{for insulators}.
 \end{cases}
\]
{For all $q\ge1$,~\eq{iterates1}--\eq{iterates2} bound this contribution by $C_m e^{-cq\lambda_\pm}q^{m-1}/W_i^\pm(q)$. For insulators at $m=1$ this requires a negative moment of the terminal degree. On the tail $q>2/\lambda_+$ the bound $1+\log q\ge1+\log(1/\lambda_+)$ preserves the logarithmic gain.}

{For small $\lambda_\pm$, take $\ell$ comparable to $1/\lambda_\pm$. The full moment and the sum over $1/\lambda_\pm\le q\le2/\lambda_\pm$ are both of order $\ell^m/W_i^\pm(\ell)$. Corollary~\ref{cor:midpoint} bounds the weighted phasewise maxima by these moments. In Section~\ref{sec:sharpness} positivity gives matching lower bounds at the poles except for even orders in the matrix. To avoid cancellation there, we use the moment of order $m$ to bound a derivative of order $m+1$ from below and recover order $m$ by Taylor expansion along a meridian.}

\smallskip{\textit{High conductivities.}
The axial transfer matrices give the exact recurrence for $H=x_1$ and propagate radial bounds on reflected gradients. Applying the positive operator from~\eq{gradient} to a radial monomial and expanding about the other center along the facing axis gives a column of the transfer matrix. Summation with weight $(j+1)^{m-1}$ for $j$ reflections gives Theorem~\ref{thm:maximum}.
To retain the logarithm off the axis, Section~\ref{sec:hard} minimizes the energy with surface means $\pm1/2$. The total energy is of order $1+\log^+(1/\lambda_+)$, while the energy in the balls stays bounded. Testing against the minimizer controls the difference of the surface means of $u$. A Poisson kernel estimate transfers the gain to the harmonic remainder. The factor $(\min_i k_i)^{-1}$ on the flux jumps in~\eq{transverse} preserves it.}

\smallskip{\textit{Low conductivities.}
At each small scale $r\ge\lambda_-$ the oscillation of $u_-$ has order $1/W_i^-(\ell)$ for $\ell$ comparable to $1/r$. In Proposition~\ref{prop:resolv}, summing over $1/r\le q\le2/r$ gives the lower bound $cr^{\sqrt2-2}$ for the mass in these degrees, matched by~\eq{weights}. Write $u_-=x_2V_-(x_1,\rho)$, $\rho=|x'|$. Section~\ref{sec:soft} transfers the axial lower bound for $V_-$ to the neck. Where $\rho$ and $|x|$ are comparable to $r$, the amplitude $\rho V_-$ therefore has order $r^{\sqrt2-1}$. For homogeneous solutions the angular $H^1$ norm of the mean-zero part is a subsolution of the first mode equation. Comparison with $\rho V_-$ controls all nonzero modes. For the angular mean, subtracting the equatorial value gives the energy decay factor $(r/R)^{2\sqrt2}$ in~\eq{energya}. The square root of the energy divided by the radius decays with exponent $\sqrt2-1$.}

{For $\gamma<\sqrt2-1$, separate $C^{1,\gamma}$ bounds on $g_1,g_2$ can lose the sharp rate. Theorems~\ref{thm:source} and~\ref{thm:matdata} turn this decay into a factor $R^{\sqrt2-1-m}$ at scale $R$. Theorem~\ref{thm:material} couples the weighted energy $E_q$ at tangential order $q$ to unweighted bounds on the scaled tangential gradient and normal current at order $q-1$. Trace interpolation in the more conductive ball and a factor $R$ across the gap leave $C_q(\sqrt{E_q}+R^2E_q)$ to absorb in~\eq{energym}--\eq{fluxm} once $E_{q-1}$ is bounded. Polynomial correction and homogeneous replacement treat~\eq{data}.}

\smallskip\textit{Opposite contrasts.}
{After projection off constants, energy reciprocity makes the round-trip operator self-adjoint and nonpositive. In Section~\ref{sec:mixed} Euler's transformation yields geometric decay in the modified energy norm. Interpolation with polynomial bounds in $C^{m,\gamma}$ gives summability in $C^m$ and proves~\eq{mixeduniform}.}

\section{Spherical transmission and reduction to harmonic fields}\lb{sec:green}
{Proposition~\ref{prop:reduction} controls the harmonic data $g_i$ uniformly in $C^{m,\gamma}$. The interaction of the spheres enters through the incident fields $h_i$ in~\eq{traces}.}

\subsection{The two-sphere reflection system}
\begingroup
\setlength{\abovedisplayskip}{3pt plus 1pt minus 2.5pt}
\setlength{\belowdisplayskip}{3pt plus 1pt minus 2.5pt}
\setlength{\belowdisplayshortskip}{2pt plus 1pt minus 2pt}
{Let $V$ be the potential for the same source in a medium of unit conductivity.
Assume $V\in L^1_{\rm loc}(\bR^3)$ is continuous near $S_1\cup S_2$ and $C^1$ up to each sphere on both sides. Write $V_j=V|_{\cB_j}$, $j=0,1,2$. To isolate the source in each ball, set
\be\lb{source}
 b_i:=V_i-g_i,\qquad i=1,2,
\ee
where $g_i$ is harmonic in $\cB_i$ with trace $V_i$ on $S_i$.} Inversion in $S_i$ and the Kelvin transform are
\[
 I_i x:=\bm o_i+\frac{r_i^2(x-\bm o_i)}{|x-\bm o_i|^2},\qquad
 \cK_i h(x):=\frac{r_i}{|x-\bm o_i|}\,h(I_i x).
\]
{On $S_i$,
\be\lb{kelvin-boundary}
 \cK_i h=h,\qquad
 \pa_{\nu_i}\cK_i h=-\pa_{\nu_i}h-\frac{h}{r_i}
 .
\ee}
{To compensate for $-h/r_i$ in the flux, put $q_i=(1+k_i)^{-1}$, so $\theta_i=2q_i-1$, and define}
\[
 \cM_i h(x):=h(x)-q_i\int_0^1t^{q_i-1}h(\bm o_i+t(x-\bm o_i))\,\rd t,\qquad
 \cR_i:=\theta_i\cK_i\cM_i,\quad \cT_i:=I+\theta_i\cM_i.
\]

\endgroup
\noindent In a product of reflections, restrict each reflected field to the next ball. We solve the system, reconstruct $u$ and compute the transmission multipliers.

\begin{lemma}[The two-sphere representation]\lb{lem:sphere}
{For harmonic $g_i\in C^m(\overline\cB_i)$, $m\ge1$, there is a unique pair of harmonic fields $h_i\in C^m(\overline\cB_i)$ satisfying}
\be\lb{traces}
h_i=g_i+\cR_jh_j=\sum_{q\ge0}(\cR_j\cR_i)^q(g_i+\cR_jg_j),\qquad i,j\in\{1,2\},\ i\ne j.
\ee
{Convergence is absolute in $C^m(\overline\cB_i)$ for fixed $\varepsilon,k_1,k_2>0$. With $g_i,b_i$ from~\eq{source}, set}
\be\lb{green}
u_0=V_0+\cR_1 h_1+\cR_2 h_2,\qquad u_i={\frac{b_i}{k_i}}+\cT_i h_i{.}
\ee
{{Then $u$ is continuous} across $S_1\cup S_2$ and satisfies $\Div(a_{k_1,k_2}\nabla u)=\Delta V$ in $\mathcal D'(\bR^3)$.
Moreover, $\cR_i h_i(x)=O(|x|^{-2})$ as $|x|\to\infty$, $\cT_i1=1$, and for harmonic $h\in C^m(\overline\cB_i)$,}
\be\lb{transmit}
\|D^m\cT_ih\|_{L^\infty(\cB_i)}\le{\frac{2m+1}{m(1+k_i)}}\|D^mh\|_{L^\infty(\cB_i)}.
\ee
Index modes by the degree $n\ge0$ of their gradient. On degree $n+1$, $\cT_i$ acts by
\be\lb{multiplier}
t_{i,n}:=\frac{2n+3}{(1+k_i)(n+1)+1},\qquad\frac1{1+k_i}\le t_{i,n}\le\frac3{1+k_i}.
\ee
\end{lemma}
\begin{proof}
{On solid harmonics of degree $\ell$, $\cM_i$ acts by $\ell/(\ell+q_i)$ and $\cK_i$ changes the degree to $-\ell-1$. This gives~\eq{multiplier} and, by~\eq{kelvin-boundary},}
\[
 h+\cR_i h=\cT_i h,\qquad
 \pa_{\nu_i}h+\pa_{\nu_i}\cR_i h=k_i\pa_{\nu_i}\cT_i h\qquad {\text{on }S_i.}
\]
{Radial approximation extends these identities to harmonic $h\in C^1(\overline\cB_i)$. Since $\cM_i h(\bm o_i)=0$, $\cR_i h=O(|x|^{-2})$ at infinity. Differentiating under the integral gives~\eq{transmit} since
$1+\theta_i+|\theta_i|q_i/(m+q_i)\le(2+1/m)/(1+k_i)$.}

{{On $\cE_i:=\{h\in H^1(\cB_i):\Delta h=0\}$ define the Kelvin extension and energy norm by}
\[
 \widetilde h_i:=\begin{cases}h&\text{in }\cB_i,\\ \cK_i h&\text{outside }\cB_i,\end{cases}\qquad \|h\|_{\cE_i}^2:=\int_{\bR^3}|\nabla \widetilde h_i|^2
 =2\int_{\cB_i}|\nabla h|^2+\frac1{r_i}\int_{S_i}|h|^2.
\]
{Green's formula and~\eq{kelvin-boundary} give the identity by radial approximation. Trace and Poincar\'e inequalities give equivalence with the $H^1(\cB_i)$ norm. Distinct degrees are orthogonal since $\pa_{\nu_i}h=\ell h/r_i$ on $S_i$ in degree $\ell$. For $j\ne i$, the Dirichlet principle outside $\cB_j$ with competitor $\widetilde h_i$ gives $\|\widetilde h_i|_{\cB_j}\|_{\cE_j}\le\|h\|_{\cE_i}$. Hence $\|\cR_i h\|_{\cE_j}\le|\theta_i|\|\cM_i h\|_{\cE_i}\le|\theta_i|\|h\|_{\cE_i}$.}

{As $I_i(\overline\cB_j)\Subset\cB_i$, Poincar\'e's inequality for $\cM_i h$ of mean zero and interior estimates give $\|\cR_i h\|_{C^m(\overline\cB_j)}\le C_{m,\varepsilon}|\theta_i|\|h\|_{\cE_i}$. For $h_{i,q}:=(\cR_j\cR_i)^q(g_i+\cR_jg_j)$ use this bound on the last reflection and energy contraction on the preceding $2q-1$ to get}
\[
 \|h_{i,q}\|_{C^m(\overline\cB_i)}
 \le C_{m,\varepsilon}|\theta_j|\|\cR_i h_{i,q-1}\|_{\cE_j}
 \le C_{m,\varepsilon}|\theta_1\theta_2|^q\|h_{i,0}\|_{\cE_i},\qquad q\ge1.
\]
{Since $|\theta_1\theta_2|<1$, the series converge absolutely in both norms. Reindexing gives~\eq{traces}, and contraction gives uniqueness. Sections~\ref{sec:reflect} and~\ref{sec:mixed} estimate the sums without using $C_{m,\varepsilon}$.}}

Since $h_i-g_i=\cR_jh_j$ is harmonic across $S_i$, the boundary identities give $u_0=u_i$ and $\pa_{\nu_i}(u_0-V_0)=\pa_{\nu_i}(k_i u_i-V_i)$ on $S_i$. Thus $a_{k_1,k_2}\nabla u-\nabla V$ is divergence free in each phase with matching normal traces, proving the distributional identity.
\end{proof}

{For an entire harmonic field $H$, taking $V=H$ gives $g_i=H|_{\cB_i}$ and $b_i=0$. Thus~\eq{green} solves~\eq{incident}, with uniqueness by the maximum principle.}

\subsection{Flat layers and a single spherical interface}\lb{sec:face}
{Repeated odd reflection in Section~\ref{sec:hard} requires a variable-coefficient estimate independent of the number and thickness of the layers. For flat interfaces see Li and Vogelius~\cite[Proposition~2.1]{LV00} and Li and Nirenberg~\cite[Proposition~1.6]{LN03}.
Write $y=(y_1,y')$, with $\bm e_1$ normal to the layers and $\nabla'$ the gradient in $y'$. For $0<t\le2$ set $Q_t:=(-t,t)\times B'_t$, where $B'_t(y'_0)$ is the disk of radius $t$ centered at $y'_0\in\bR^2$, and $B'_t=B'_t(0)$. Given $-2=a_0<a_1<\cdots<a_N=2$, set $Q_{t,\ell}:=Q_t\cap\{a_{\ell-1}<y_1<a_\ell\}$, $\ell=1,\ldots,N$.}

\begin{lemma}[Flat layers]\lb{lem:layers}
{For $m\ge1$, $0<\gamma<1$ and $0<\nu\le1$, let $\bA=(A_{ab})_{a,b=1}^3$ and suppose $v\in H^1(Q_2)$ solves
\[
 \Div(\bA(y)\nabla v)=\Div\bm g+f\quad\text{in }Q_2,
\]
where $\bA(y)=\bA(y)^T$, $\nu\bI\le\bA(y)\le\nu^{-1}\bI$, and $\max_{1\le\ell\le N}\|\bA\|_{C^{m-1,\gamma}(\overline{Q_{2,\ell}})}\le \Lambda_A$. Then}
{\medmuskip=3mu \thickmuskip=4mu \thinmuskip=2mu
\be\lb{layersd}
{\sum_{j=1}^m\max_\ell\|D^jv\|_{C^\gamma(\overline{Q_{1,\ell}})}
 \le C\big(\|v\|_{L^2(Q_2)}
 +\max_\ell\|\bm g\|_{C^{m-1,\gamma}(\overline{Q_{2,\ell}})}
 +\max_\ell\|f\|_{C^{m-2,\gamma}(\overline{Q_{2,\ell}})}\big),}
\ee}
{where $C=C(m,\gamma,\Lambda_A,\nu)$ is independent of $N$ and the layer thicknesses $a_\ell-a_{\ell-1}$. Empty intersections are omitted. For $m=1$ replace the last term by $\|f\|_{L^\infty(Q_2)}$.}
\end{lemma}
\begin{proof}
\setlength{\abovedisplayskip}{4pt plus 2pt minus 3pt}
\setlength{\belowdisplayskip}{4pt plus 2pt minus 3pt}
\setlength{\belowdisplayshortskip}{3pt plus 1pt minus 2pt}
{Fix $1\le r<R\le2$ and bound the three norms on the right of~\eq{layersd} by $M$, with $Q_R$ in place of $Q_2$. We also prove $D^\beta v\in H^1(Q_r)$ for $\beta_1=0$, $|\beta|<m$. Constants may depend on $R-r$.

For $m=1$ the layer bounds control tangential H\"older norms on almost every slice. Apply~\cite[Corollary~2]{D12} on balls of radius $(R-r)/2$ centered in $Q_r$, with $y_1$ measurable. Supremum bounds for distant pairs then give
\[
 \|\nabla'v\|_{C^\gamma(\overline{Q_r})}
 +\|(\bA\nabla v-\bm g)\cdot\bm e_1\|_{C^\gamma(\overline{Q_r})}\le CM.
\]
Recover $\pa_1v$ in each layer using $A_{11}\ge\nu$.

For $m\ge2$ let $s,t$ trisect $[r,R]$ in increasing order. Induction and layer convexity give $\|\nabla v\|_{C^{m-2,\gamma}(\overline{Q_{t,\ell}})}\le CM$. For $a=2,3$ and $0<|h|<t-s$, $\delta_h v=(v(\cdot+h\bm e_a)-v)/h$ satisfies in $Q_s$}
{\[
 \Div(\bA\nabla\delta_h v)=\Div\bm G_h,\qquad
 \bm G_h:=\delta_h\bm g-(\delta_h\bA)\nabla v(\cdot+h\bm e_a)
 +\bm e_a\int_0^1 f(\cdot+\theta h\bm e_a)\,\rd\theta.
\]}
{Since $\delta_h f=\pa_a\int_0^1 f(\cdot+\theta h\bm e_a)\,\rd\theta$ in distributions and the segments stay in single layers, $\|\delta_hv\|_{L^2(Q_s)}+\max_\ell\|\bm G_h\|_{C^{m-2,\gamma}(\overline{Q_{s,\ell}})}\le CM$. Induction from $Q_s$ to $Q_r$ bounds $\nabla\delta_hv$ in $C^{m-2,\gamma}(\overline{Q_{r,\ell}})$ uniformly in $\ell,h$, hence also $\nabla\pa_av$ by compactness. For $\mu_1=0$, $|\mu|\le m-2$, induction gives $D^\mu\delta_hv\in H^1(Q_r)$ with squared norm at most $CM^2\sum_\ell|Q_{r,\ell}|=CM^2|Q_r|$. Weak compactness gives $D^\mu\pa_av\in H^1(Q_r)$.

Order multi-indices componentwise. Tangential derivatives of layer indicators vanish. For $\beta_1=0$, $1\le|\beta|<m$, choose $a$ with $\beta_a>0$. Then}
\be\lb{tangential}
{\Div(\bA\nabla D^\beta v)=\Div\bm g_\beta,\quad\bm g_\beta:=D^\beta\bm g+\bm e_a D^{\beta-\bm e_a}f-\sum_{0<\eta\le\beta}\binom\beta\eta D^\eta\bA\nabla D^{\beta-\eta}v.}
\ee
In each layer the equation gives
\be\lb{normal}
A_{11}\pa_1^2v=\Div\bm g+f-\sum_{(a,b)\ne(1,1)}A_{ab}\pa_a\pa_bv-\sum_{a,b}(\pa_aA_{ab})\pa_bv.
\ee
Each second derivative on the right has a tangential index. Division by $A_{11}\ge\nu$ controls $\pa_1^2v$ in $C^{m-2,\gamma}(\overline{Q_{r,\ell}})$ uniformly in $\ell$.
\end{proof}

{Write $\langle w\rangle_U=\fint_U w$ for the average with respect to volume or surface measure. In Lemma~\ref{lem:oneinterface}, $B_t=B_t(z)$ with $z\in S_i$, $0<t\le r_i/5$ and $B_{2t}$ meeting only $S_i$. Otherwise $B_t=B_t(0)$. For $t>0$, $m\ge0$, $0<\beta<1$ set
\[
 \|w\|_{C_t^{m,\beta}(\overline U)}:=\sum_{j=0}^m t^j\|D^jw\|_{L^\infty(U)}
 +t^{m+\beta}[D^mw]_{C^\beta(\overline U)}.
\] Equivalently this is $\|w(t\,\cdot)\|_{C^{m,\beta}(t^{-1}\overline U)}$. Use $C_t^\beta=C_t^{0,\beta}$, graph coordinates on surfaces and one-sided traces. Omit empty phases.}

\begin{lemma}[One-interface estimates]\lb{lem:oneinterface}
\postdisplaypenalty=10000
{Let $k_i>0$, $m\ge1$, $0<\beta,\gamma<1$, $c\in\bR$. For $U\in H^1(B_{2t})$ assume
\[
\Delta U_j=0\quad\text{in }B_{2t}\cap\cB_j,\quad j=0,1,2,\qquad
J_i[U]:=k_i\pa_{\nu_i}U_i-\pa_{\nu_i}U_0\quad\text{on }B_{2t}\cap S_i.
\]
If $J_i[U]$, defined by duality, belongs to $C^{m-1,\beta}(\overline{B_{2t}\cap S_i})$, then with $q_i=(1+k_i)^{-1}$,}
{\medmuskip=2mu \thickmuskip=3mu \thinmuskip=2mu
\be\lb{current}
\max_j\|U_j-c\|_{C_t^{m,\beta}(\overline{B_t\cap\cB_j})}\le C_{m,\beta}\bigl(t^{-3/2}\|U-c\|_{L^2(B_{2t})}+tq_i\|J_i[U]\|_{C_t^{m-1,\beta}(\overline{B_{2t}\cap S_i})}\bigr).
\ee}
Let $v\in H^1(B_{2t})$ solve $\Div(a_{k_1,k_2}\nabla v)=\Div\bm f$ in $B_{2t}$. Suppose
\[
\sum_{j=0}^2\|\bm g_j\|_{C_t^{m-1,\gamma}(\overline{B_{2t}\cap\cB_j})}\le M,\qquad \bm g_j:=\frac{\bm f_j}{k_j},\quad j=0,1,2.
\]
Then
\be\lb{sourced}
\max_j\|v_j-c\|_{C_t^{m,\gamma}(\overline{B_t\cap\cB_j})}\le C_{m,\gamma}\bigl(t^{-3/2}\|v-c\|_{L^2(B_{2t})}+tM\bigr).
\ee
\end{lemma}
\begin{proof}
{Subtract $c$ from $U$. We prove~\eq{current} with $B_{3t/2}$ on the right. Set $\Omega_j:=B_{3t/2}\cap\cB_j$, $j=0,1,2$, and $\Sigma:=B_{3t/2}\cap S_i$. Since $t/r_i\le1/5$,
\[
 |I_ix-z|=\frac{r_i|x-z|}{|x-\bm o_i|},\qquad I_i(\Omega_0)\subset\Omega_i,\qquad I_i(B_t\cap\cB_i)\subset B_{5t/4}\cap\cB_0.
\]
To separate a zero trace from a prescribed conormal derivative, set in $\Omega_0$
\[
 \varphi(x):=q_i+(1-q_i)\frac{r_i}{|x-\bm o_i|},\qquad
 Z:=U_0-\cK_iU_i,\qquad P:=\frac{q_iU_0+(1-q_i)\cK_iU_i}{\varphi}.
\]
The functions $Z$, $\varphi$ and $\varphi P$ are harmonic, so $\Div(\varphi^2\nabla P)=\varphi\Delta(\varphi P)-\varphi P\Delta\varphi=0$. On $\Sigma$, $Z=0$, $\varphi=1$, $P=U_i$ and $\pa_{-\nu_i}\varphi=(1-q_i)/r_i$. By~\eq{kelvin-boundary},
\[
 \varphi^2\pa_{-\nu_i}P
 =-q_i\pa_{\nu_i}U_0
 +(1-q_i)\Big(\pa_{\nu_i}U_i+\frac{U_i}{r_i}\Big)-\frac{(1-q_i) U_i}{r_i}
 =q_iJ_i[U].
\]
Radial approximation of $U_i$ and Green's formula give the identity in trace duality. In scaled coordinates $S_i,I_i,\varphi$ are uniformly smooth, $10/13\le\varphi\le1$ and $(10/13)^6\le|\det DI_i|\le1$. Hence $\varphi^2$ is uniformly elliptic and $\|Z\|_{L^2(\Omega_0)}+\|P\|_{L^2(\Omega_0)}\le C\|U\|_{L^2(B_{3t/2})}$.

Flatten $\Sigma$ in fixed charts with $y_1>0$ on the matrix side. Reflect $Z$ oddly. For $P$ write the transformed conormal datum $\psi$ (including the surface Jacobian) as the normal trace of $-\psi(y')\bm e_1$ and reflect evenly. For $S=\diag(-1,1,1)$ the flattened pair $(\bA,\bm g)$ reflects to $(S\bA S,\pm S\bm g)$, with $+$ for $P$ and $-$ for $Z$. Indeed $-\psi(y')\bm e_1$ has zero divergence and outward flux $\psi$, so testing with the even part gives the equation across the plane. For $Z$ the odd part vanishes there. Lemma~\ref{lem:layers} now controls $Z,P$ on $B_{5t/4}\cap\cB_0$ by the preceding bound and the scaled datum $tq_iJ_i[U](z+t\,\cdot)$. Recover $U_0=\varphi P+(1-q_i)Z$ and $U_i=\cK_i(\varphi P-q_iZ)$. Since $\|U(z+t\,\cdot)\|_{L^2(B_{3/2}(0))}=t^{-3/2}\|U\|_{L^2(B_{3t/2})}$, this proves~\eq{current}.

For~\eq{sourced} solve $\Delta w_j=\Div\bm g_j$ with zero boundary values in each $B_{2t}\cap\cB_j$. Extend by zero and sum to obtain $w\in H^1_0(B_{2t})$. Testing by $w_j$ and using Poincar\'e gives $t^{-3/2}\|w\|_{L^2(B_{2t})}\le Ct^{-1/2}\|\nabla w\|_{L^2(B_{2t})}\le CtM$. The local Dirichlet estimate with scaled datum $t\bm g_j(z+t\,\cdot)$ yields $\|w_j\|_{C_t^{m,\gamma}(\overline{\Omega_j})}\le C_{m,\gamma}tM$. For the piecewise harmonic $U=v-w$, continuity of the normal component of $a_{k_1,k_2}\nabla v-\bm f$ gives
\[
 q_iJ_i[U]
 =\big[(1-q_i)(\bm g_i-\nabla w_i)-q_i(\bm g_0-\nabla w_0)\big]\cdot\nu_i,\qquad
 tq_i\|J_i[U]\|_{C_t^{m-1,\gamma}(\overline\Sigma)}\le C_{m,\gamma}tM.
\]
Apply the local form of~\eq{current} to $U=v-w$ with $\beta=\gamma$. The bounds for $w$ and $J_i[U]$ give~\eq{sourced}.\qedhere}
\end{proof}

{In Sections~\ref{sec:local} and~\ref{sec:soft} we use the following bound for harmonic functions in thin patches. Let $G\subset\{r_i-R<|x-\bm o_i|<r_i\}$ be Lipschitz, $0<R\le r_i$. If $w\in H^1(G)$ is harmonic and vanishes on $\pa G\setminus S_i$, extend $w$ by zero to $\cB_i$ and denote its trace on $S_i$ by $\phi$. This extension lies in $H^1(\cB_i)$. Then}
\be\lb{poisson}
\int_G |w|^2\le \frac{r_i}{3}\Biggl[1-\biggl(1-\frac{R}{r_i}\biggr)^3\Biggr]\|\phi\|_{L^2(S_i)}^2\le R\|\phi\|_{L^2(S_i)}^2.
\ee
Let $P$ be the Poisson extension of $|\phi|$. Testing with $(\pm w-P)_+\in H^1_0(G)$ gives $|w|\le P$. Jensen's inequality and rotational invariance give $\fint_{\pa B_s(\bm o_i)}|w|^2\le\fint_{S_i}|\phi|^2$ for $0<s<r_i$. Radial integration gives~\eq{poisson}. If $G$ consists of vertical segments of length $R$ from a cap $\Sigma$ of bounded slope, its radial depth is at most $R$ and $R|\Sigma|\le C|G|$. Hence $\fint_G |w|^2\le C\fint_\Sigma|\phi|^2$.

\subsection{Localization and divergence data}\lb{sec:extend}
{We construct $V$ by extending the matrix data and correcting the source in each ball. For $\Gamma(x)=1/(4\pi|x|)$, $\bm f\in C^{m-1,\gamma}(\overline{B_r(z)})$, set}
\[
V_{\bm f}(x):=\int_{B_r(z)}\nabla_y\Gamma(x-y)\cdot\bm f(y)\,\rd y,\qquad
 \Delta V_{\bm f}=\Div(\mathbf1_{B_r(z)}\bm f).
\]
Then
\be\lb{newton}
\|V_{\bm f}\|_{C^{m,\gamma}(\overline{B_r(z)})}+\|V_{\bm f}\|_{C^{m,\gamma}(\bR^3\setminus B_r(z))}\le C_{m,r,\gamma}\|\bm f\|_{C^{m-1,\gamma}(\overline{B_r(z)})}.
\ee
The kernel estimate and Plancherel give $\|V_{\bm f}\|_{L^\infty(\bR^3)}\le Cr\|\bm f\|_{L^\infty(B_r(z))}$ and $\|\nabla V_{\bm f}\|_{L^2(\bR^3)}\le\|\bm f\|_{L^2(B_r(z))}$. Apply~\eq{sourced} at unit conductivity on $\pa B_r(z)$ at scale $r/5$, interior estimates at distance $\ge r/10$ and supremum bounds for pairs separated by at least $r/20$.

{The only extension that could depend on the gap is that of $\bm f_0$. Fix $D_1\Subset D'\Subset D$. For $f\in C^{p,\gamma}(\overline{D\cap\cB_0})$, $p=0,1,\ldots$, its Taylor polynomial $T_y^pf$ satisfies, for $x,y\in\overline{D'\cap\cB_0}$,}
{\be\lb{whitney}
|D^\beta(f-T_y^pf)(x)|\le C_{p,\gamma,D',D}\|f\|_{C^{p,\gamma}(\overline{D\cap\cB_0})}|x-y|^{p+\gamma-|\beta|},\qquad |\beta|\le p.
\ee}
{Replace each chord through a ball in $[x,y]$ by a shortest spherical arc. This path has length at most $(\pi/2)|x-y|$ and stays in $D$ if $(\pi/2)|x-y|<\dist(D',\pa D)$. The top-order H\"older bound across the gap and successive integration along this path give~\eq{whitney}. Larger distances use the supremum bounds. Whitney's theorem~\cite[p.~5]{F09} thus gives a bounded $C^{p,\gamma}(\bR^3)$ extension from $\overline{D'\cap\cB_0}$ for $p\ge1$. For $p=0$ extend in the metric $|x-y|^\gamma$ and truncate. In particular~\eq{data} holds on $D'$ at lower orders with bound $CM_m$.}

\begin{prop}[Reduction to harmonic incident fields]\lb{prop:reduction}
{If $u$ satisfies~\eq{equation}--\eq{data}, then it admits the representation~\eq{source}--\eq{green} on $D_1$ with}
\be\lb{reduceddata}
{\|V_0\|_{C^{m,\gamma}(\overline{D_1\cap\cB_0})}}+\sum_i\Big({\|g_i\|_{C^{m,\gamma}(\overline\cB_i)}}+\frac{1+k_i}{k_i}\|b_i\|_{C^{m,\gamma}(\overline\cB_i)}\Big)\le C_{m,\gamma}M_m{,}
\ee
{where $M_m$ is from~\eq{data}.} In particular,
\be\lb{reconstructionbound}
\|D^mu_0\|_{L^\infty(D_1\cap\cB_0)}+\sum_i(1+k_i)\|D^mu_i\|_{L^\infty(\cB_i)}
\le C_m\biggl(M_m+\sum_i\sum_{p=1}^m\|D^ph_i\|_{L^\infty(\cB_i)}\biggr).
\ee
\end{prop}
\begin{proof}
{Fix $\eta\in C_c^\infty(D')$ equal to one near $\overline D_1$. Since $a_{k_1,k_2}=1$ on a fixed neighborhood of $\operatorname{supp}\nabla\eta$, extension by zero outside $D$ gives}
\be\lb{cutoff}
\Div(a_{k_1,k_2}\nabla(\eta u))=\Div\bm f_\eta+\hat{f},\qquad \bm f_\eta:=\eta\bm f+u\nabla\eta,\qquad \hat{f}:=(\nabla u-\bm f)\cdot\nabla\eta.
\ee
Extend $\bm f_0$ as above and set $\bm F=\eta\widetilde{\bm f}_0+u\nabla\eta$. Interior estimates near $\operatorname{supp}\nabla\eta$ give $\|\bm F\|_{C^{m-1,\gamma}(\bR^3)}+\|\hat f\|_{L^\infty(\bR^3)}\le C_{m,\gamma}M_m$. Taking $V_{\bm F}$ over a fixed ball containing $\operatorname{supp}\eta$, put
\[
 V:=V_{\bm F}+\sum_i V_{(\bm f_i-\bm F)|_{\cB_i}}-\Gamma*\hat{f},\qquad
 \Delta V=\Div\bm f_\eta+\hat{f}.
\]
{Since $\hat f$ is supported away from $D_1$,~\eq{newton} bounds $V$ on each closed phase in $D_1$, hence $g_i$ by Dirichlet estimates. In $\cB_i$ the two contributions of $\bm F$ cancel, leaving $\Delta b_i=\Div\bm f_i$ with zero trace. Thus
\[
 \frac{1+k_i}{k_i}\|b_i\|_{C^{m,\gamma}(\overline\cB_i)}
 \le C_{m,\gamma}\frac{1+k_i}{k_i}\|\bm f_i\|_{C^{m-1,\gamma}(\overline\cB_i)}
 \le 2C_{m,\gamma}M_m.
\]
By Lemma~\ref{lem:sphere} and~\eq{cutoff}, the difference between~\eq{green} and $\eta u$ solves the homogeneous equation and tends to zero at infinity. The maximum principle gives equality.}

{Since the radial average is bounded on $C^m(\overline\cB_i)$ and $\cM_i1=0$, the chain rule gives
\[
\|\cR_i h\|_{C^m(\bR^3\setminus\cB_i)}
\le C_m\|h-h(\bm o_i)\|_{C^m(\overline\cB_i)}
\le C_m\sum_{p=1}^m\|D^p h\|_{L^\infty(\cB_i)}.
\]
Together with~\eq{transmit} and~\eq{reduceddata}, this gives~\eq{reconstructionbound} by~\eq{green}.\qedhere}
\end{proof}

\setlength{\abovedisplayskip}{3.7pt plus 2pt minus 3.15pt}
\setlength{\belowdisplayskip}{3.7pt plus 2pt minus 3.15pt}
\setlength{\belowdisplayshortskip}{2pt plus 1pt minus 2pt}
\section{Harmonic weights and sharp derivative estimates}\lb{sec:reflect}
{Proposition~\ref{prop:resolv} identifies the degree scale of the moments that control the derivatives.}

\subsection{Spherical harmonics and reflection kernels}\lb{sec:weights}
\leavevmode Let $\nu_i^*=\nu_i(\bm z_i^*)=(-1)^{i-1}\bm e_1$ and take coordinates $\bm y_i$ at $\bm o_i$ in the basis $(\nu_i^*,\bm e_2,(-1)^{i-1}\bm e_3)$. Reflection and axial translation preserve the modes of $x_1$ (axial, $+$) and $x_2$ (transverse, $-$). For gradient degree $n\ge0$ and harmonic degree $\ell=n+1$ set
\[
\cZ_\ell(y):=\fint_0^{2\pi}(y_1+\ri y_2\cos\phi+\ri y_3\sin\phi)^\ell\,\rd\phi,\quad\cP_n^+:=\frac{\cZ_{n+1}}{n+1},\quad\cP_n^-:=-\frac{2\pa_{y_2}\cZ_{n+2}}{(n+1)(n+2)}.
\]
{On the axis $\cZ_\ell(z,0,0)=z^\ell$ and $2\pa_{y_2}^2\cZ_\ell=-\pa_{y_1}^2\cZ_\ell$ by symmetry and harmonicity. Thus
\[
\pa_{y_1}\cP_n^+(z,0,0)=\pa_{y_2}\cP_n^-(z,0,0)=z^n,\qquad
 \|D^m\cP_n^\pm\|_{L^\infty(B_1)}\le C_m(n+1)^{m-1},\quad m\ge0.
\]
Indeed, the integrals for both modes carry a factor $1/\ell$ and each derivative costs at most a factor of $\ell$ on $B_1$. In $\cK_i$ we evaluate $\cP_n^\pm$ in the coordinates $\bm y_i$. For $R=|x-\bm o_i|>0$, inversion gives}
{\[
 \Biggl\|\cK_i\biggl(\frac{\cP_n^\pm}{r_i^n}\biggr)\Biggr\|_{L^\infty(B_{R/(2\ell)}(x))}
 \le\frac{2r_i}{\ell}\Big(\frac{r_i}{R}\Big)^{\ell+1}
 \Big(1-\frac1{2\ell}\Big)^{-\ell-1}\le\frac{8r_i}{\ell}\Big(\frac{r_i}{R}\Big)^{\ell+1}.
\]}
The interior derivative estimate on this ball contributes $C_m(\ell/R)^m$. Hence
\be\lb{kelvin}
\biggl|D^m\cK_i{\biggl(\frac{\cP_n^\pm}{r_i^n}\biggr)}(x)\biggr|\le C_mr_i^{1-m}(n+1)^{m-1}\bigg(\frac{r_i}{|x-\bm o_i|}\bigg)^{n+m+2}.
\ee
For $a=0,1$, harmonicity of $y_2^a\sum_{l\ge0} f_l(y_1)|y^\prime|^{2l}$ gives $4(l+1)(l+1+a)f_{l+1}=-f_l^{\prime\prime}$.
Hence the axial derivative $\pa_1$ on the axis determines the axial field up to a constant, and $\pa_2$ there determines the transverse field. Denote the incident fields in~\eq{traces} for $V=x_1$ and $V=x_2$ by $h_i^+$ and $h_i^-$, respectively. Define $\widehat h_i^\pm=(\widehat h_{i,n}^\pm)_{n\ge0}$ by
\be\lb{incidence}
h_i^+=h_i^+(\bm o_i)+(-1)^{i-1}\sum_{n\ge0}\widehat h_{i,n}^+\frac{\cP_n^+(\bm y_i)}{r_i^n},\qquad h_i^-=\sum_{n\ge0}\widehat h_{i,n}^-\frac{\cP_n^-(\bm y_i)}{r_i^n}.
\ee On $x=\bm o_i+r_i z\nu_i^*$ these are the coefficients of $z^n$ in $\pa_1h_i^+$ and $\pa_2h_i^-$, respectively. {As $g_i$ is affine,~\eq{traces} extends $h_i^\pm$ harmonically to $B_{r_i+\varepsilon}(\bm o_i)$. The Poisson expansion of their derivatives gives $\limsup_{n\to\infty}|\widehat h_{i,n}^\pm|^{1/n}\le r_i/(r_i+\varepsilon)<1$, justifying termwise reflection at fixed gap.}
Let $\mathsf R_{ji}^\pm$ transfer coefficients from $i$ to $j\ne i$, with $+$ for $k_i,k_j\ge1$ and $-$ for $k_i,k_j\le1$. As in Subsection~\ref{sec:background}, $\theta_i=(1-k_i)/(1+k_i)$. With $q_i=(1+k_i)^{-1}$ and $d=r_1+r_2+\varepsilon$, we separate the factors $\theta_{i,n}^\pm$ for degree $n+1$ from the geometric kernel $\Pi_i^\varepsilon$.
\be\lb{transfer}
\begin{aligned}
\Pi_i^\varepsilon(n,n')&:=\binom{n+n'+2}{n'}{\biggl(\frac{r_i}{d}\biggr)^{n+3}\biggl(\frac{r_j}{d}\biggr)^{n'}},\\
(\mathsf R_{ji}^\pm)_{n'n} &:=\theta_{i,n}^\pm\Pi_i^\varepsilon(n,n'),\qquad \theta_{i,n}^-:=\theta_i\frac{n+1}{n+1+q_i},\quad \theta_{i,n}^+:=|\theta_i|\frac{n+2}{n+1+q_i}.
\end{aligned}
\ee
{In~\eq{transfer}, $n$ is the departure index and $n'$ the arrival index. On the axis $x=\bm o_j+r_jz\nu_j^*$,}
\[
\pa_2\cK_i{\biggl(\frac{\cP_n^-}{r_i^n}\biggr)}(x)
 =-\frac{n+1}{n+2}\pa_{\nu_i^*}\cK_i{\biggl(\frac{\cP_n^+}{r_i^n}\biggr)}(x)
 =\left(\frac{r_i}{d-r_jz}\right)^{n+3}.
\]
The coefficient of $z^{n'}$ is $\Pi_i^\varepsilon(n,n')$. The multiplier $\theta_i(n+1)/(n+1+q_i)$ picks up the factor $-(n+2)/(n+1)$ for $+$, giving~\eq{transfer}. {With $\mathsf e_n$ the $n$th coordinate vector,~\eq{traces} gives}
\be\lb{recurrence}
\widehat h_i^\pm=\mathsf e_0+\mathsf R_{ij}^\pm\widehat h_j^\pm.
\ee
Summing over the final index $n'$ in~\eq{transfer} gives
\[
\sum_{n'\ge0}\Pi_i^\varepsilon(n,n')=\left(\frac{r_i}{r_i+\varepsilon}\right)^{n+3},\qquad
 \|\mathsf R_{ji}^-\|_{\ell^1\to\ell^1}\le \theta_i\left(\frac{r_i}{r_i+\varepsilon}\right)^3\le1,\qquad
 \|\mathsf R_{ji}^+\|_{\ell^1\to\ell^1}\le2.
\]

At contact put $p_i=r_i/(r_1+r_2)$ and $\rho_{ji}=r_j/r_i$. {For $a=1,3$ the full chain $(i_t,X_t)$ starts at $(i,X)$ and moves to $(j,Y)$ with probability} $P_i^{(a)}(X,Y)$, $j\ne i$. Write $\bP^{(a)}_{i,X},\bE^{(a)}_{i,X}$ for the law and expectation from $(i,X)$. For $X,Y\in\bZ_{\ge0}$ and $0\le z\le1$,
\[
P_i^{(a)}(X,Y):=\binom{X+Y+a-1}{Y}p_i^{X+a}p_j^Y,\qquad \bE_{i,X}^{(a)}z^{X_1}=\bigg(\frac{p_i}{1-p_jz}\bigg)^{X+a}.
\]
Thus the next coordinate $Y=X_1$ is a sum of $X+a$ independent geometric variables of law $p_ip_j^l$, $l\ge0$. Hence $\bE Y=\rho_{ji}(X+a)$ and $\operatorname{Var}Y=\rho_{ji}(1+\rho_{ji})(X+a)$.

\subsection{Positive harmonic functions at contact}
{The harmonic weights are preserved in expectation, with killed paths contributing zero.}

\textit{Insulators.} At $k_i=0$ the state records the gradient degree $X=n$. Since $\Pi_i^0(n,n')=P_i^{(3)}(n,n')$, the backward operator on harmonic degrees is
\[
 (P_i^- f)(n+1):=\chi_n\bE_{i,n}^{(3)} f(Y+1),\qquad \chi_n:=\frac{n+1}{n+2}.
\]
At degree $\ell=n+1$ the survival probability is $\chi_n$ and the killing probability is $1/(\ell+1)$. Set $\alpha=\sqrt2-1$.

\begin{lemma}[Insulating contact weights]
There exist positive increasing functions $W_i^-$ on $\ell=n+1\ge1$ such that, with the expansion understood as $n\to\infty$,
\be\lb{harmonic1}
P_i^-W_j^-=W_i^-,\quad W_i^-(\ell)=\Bigl(\frac{n}{r_i}\Bigr)^\alpha+O(n^{\alpha-1}),\quad \frac1C\le\frac{W_i^-(\ell)}{\ell^\alpha}\le C.
\ee
\end{lemma}
\begin{proof}
To determine the exponent, take $0<\sigma<1$ and $Y\sim P_i^{(3)}(n,\cdot)$. Set
\[
{\tau_\sigma}=\frac{1-\sigma}{2},\qquad G_i(n+1)={\Bigl(\frac{n+\tau_\sigma}{r_i}\Bigr)^\sigma},\qquad
 {Z=\frac{Y+\tau_\sigma}{\rho_{ji}}-(n+\tau_\sigma).}
\]
Since
$\bE Z=3+{\tau_\sigma}(\rho_{ji}^{-1}-1)$ and $\bE Z^2=(1+\rho_{ji}^{-1})n+O(1)$,
Taylor expansion gives
\[
r_i^\sigma(P_i^- G_j-G_i)(n+1)
=n^{\sigma-1}\Big[\sigma\bE Z+\frac{\sigma(\sigma-1)}2{\Bigl(1+\frac1{\rho_{ji}}\Bigr)}-1\Big]+O(n^{\sigma-2}).
\]
For $z=Z/(n+{\tau_\sigma})\ge-1$, Taylor's formula on $|z|\le1/2$ and direct comparison elsewhere bound the remainder after the cubic term by $C_\sigma|z|^4$. Independence gives $\bE Z^3=O(n)$ and $\bE Z^4=O(n^2)$. The shift $\tau_\sigma$ cancels the $\rho_{ji}^{-1}$ term, leaving $\sigma^2+2\sigma-1$ with positive root $\alpha$.

Set $\eta_i(\ell)=r_i/\ell$. Integrating the generating function over $[0,1]$ gives, at $\ell=n+1$,
$P_i^-\eta_j=\chi_n^2(1-p_i^{n+2})\eta_i$ and $P_i^-\mathbf1=\chi_n$.
{Jensen's inequality for $P_i^-/\chi_n$ yields
\[
P_i^-(\eta_j^{1-\alpha})\le \chi_n^\alpha(P_i^-\eta_j)^{1-\alpha}
\le \chi_n^{2-\alpha}\eta_i^{1-\alpha}\le\eta_i^{1-\alpha}-c(n+1)^{\alpha-2}.
\]}
For $\sigma=\alpha$ we have $|(P_i^-G_j-G_i)(n+1)|\le C_0(n+1)^{\alpha-2}$ for all $n\ge0$. Taking $C\ge C_0/c$ gives
\[
\underline G_i:=(G_i-C\eta_i^{1-\alpha})_+\le P_i^-\underline G_j,\qquad
 P_i^-\overline G_j\le \overline G_i:=G_i+C\eta_i^{1-\alpha}.
\]
Iterating the lower barriers gives an increasing sequence bounded by the upper barriers. Its limit $W_i^-$ is harmonic by monotone convergence. The geometric sum representation and $\chi_n$ preserve monotonicity in $n$. Full support gives strict positivity, and the barriers give~\eq{harmonic1}.
\end{proof}

The drift polynomial also governs the first angular mode of the limiting gap equation (cf.~\cite{DLY25}). In polar coordinates on $\bR^2$, $v=\rho^\sigma\cos\theta$ satisfies $\Div_{x'}(|x'|^2\nabla_{x'}v)=(\sigma^2+2\sigma-1)v$ for $\rho>0$. The second angular derivative supplies the same term $-1$ as killing in the chain.

\textit{Conductors.} Now $X=n+1$ and $Y=n'+1$ are harmonic degrees. At contact with $k_i=\infty$, $q_i=0$ and $\theta_i=-1$. By~\eq{transfer},
\be\lb{contactmarkov}
(\mathsf R_{ji}^+)_{n'n}\frac{r_j X}{r_i Y}=P_i^{(1)}(X,Y),\qquad X,Y\ge1.
\ee
{The missing mass $P_i^{(1)}(X,0)=p_i^{X+1}$ is the one-step killing probability.} We seek
\[
 A_i(0)=0,\qquad A_i(X)=\sum_{Y\ge0}P_i^{(1)}(X,Y)A_j(Y),\quad X\ge1.
\]
{For the full chain the probabilities $\pi_{i,t}(X):=\bP_{i,X}^{(1)}\{X_t=0\}$ satisfy $\pi_{i,t+1}(X)=\bE_{i,X}^{(1)}\pi_{j,t}(Y)$.}
Iterating the generating function from $\pi_{i,0}(X)=\mathbf1_{\{X=0\}}$ gives, for $l\ge0$ with $0^0=1$,
\[
 \pi_{i,2l}(X)=\frac{p_j}{l+p_j}\bigg(\frac{l}{l+p_j}\bigg)^X,\qquad
 \pi_{i,2l+1}(X)=\frac{p_i}{l+1}\bigg(1-\frac{p_j}{l+1}\bigg)^X.
\]

Although $\sum_t\pi_{i,t}(0)=\infty$, we have $0\le\pi_{i,t}(0)-\pi_{i,t}(X)\le C_X(t+1)^{-2}$. Weighting visits by $\omega_{i_t}>0$ gives the potential kernel
\[
 A_i(X):=\sum_{t\ge0}\omega_{i_t}\big(\pi_{i,t}(0)-\pi_{i,t}(X)\big).
\]
Separating even and odd times gives
\be\lb{harmonic2}
A_i(X)=p_j\omega_i\sum_{l\ge0}\frac{1-(l/(l+p_j))^X}{l+p_j}+p_i\omega_j\sum_{l\ge1}\frac{1-(1-p_j/l)^X}{l}.
\ee
In the difference $\bE_{i,X}^{(1)}A_j(Y)-A_i(X)$, truncate both sums at $t<2M$. Since $\bE_{i,X}^{(1)}\pi_{j,t}(Y)=\pi_{i,t+1}(X)$, the $X$-dependent terms telescope to $\omega_i(\pi_{i,0}(X)-\pi_{i,2M}(X))$. The constant terms have sum
\[
 \sum_{l=0}^{M-1}\left[
 \omega_jp_i\left(\frac1{l+p_i}-\frac1{l+1}\right)
 -\omega_ip_j\left(\frac1{l+p_j}-\frac1{l+1}\right)\right].
\]
Choose the weights by
\[
 \frac{r_i}{\omega_i}=\sum_{l\ge0}\left(\frac1{l+p_j}-\frac1{l+1}\right)\in(0,\infty),\qquad i\ne j.
\]
Since $r_jp_i=r_ip_j$, the constant terms cancel as $M\to\infty$. Monotone convergence for the visit differences gives $\bE_{i,X}^{(1)}A_j(Y)-A_i(X)=\omega_i\mathbf1_{\{X=0\}}$, as required.

In~\eq{harmonic2} replace each numerator by $\mathbf1_{\{l\le X\}}$. This costs $O(1)$ since the errors are bounded by $e^{-cX/(l+1)}\le C(l+1)/X$ for $l\le X$ and $CX/l$ otherwise. For the increment, each summand contributes at most $C(l+1)^{-2}e^{-cX/(l+1)}\le C'\min\{X^{-2},(l+1)^{-2}\}$. Thus
\be\lb{drift2}
\begin{aligned}
&A_i(X)=(p_2\omega_1+p_1\omega_2)\log(X+1)+O(1),\\
&0\le A_i(X+1)-A_i(X)\le {\frac{C}{X+1}},
\end{aligned}
\ee
for $X\ge1$. Hence $c\log(1+X)\le A_i(X)\le C\log(1+X)$ by positivity. {Undoing the normalization in~\eq{contactmarkov} gives $W_i^+(\ell)=r_iA_i(\ell)/\ell$ of order $\log(1+\ell)/\ell$. At contact the limiting transfers ($k_1=k_2=\infty$ for $+$, $k_1=k_2=0$ for $-$) thus satisfy
\[
 \sum_{n'\ge0}(\mathsf R_{ji}^\pm)_{n'n}\,W_j^\pm(n'+1)=W_i^\pm(n+1),\qquad n\ge0.
\]}

\subsection{Reflection paths and sharp moment estimates}\lb{sec:reflectionmoments}
\leavevmode Set $s=\sqrt{\varepsilon/(r_1+r_2)}$, $\delta_i=\min\{k_i,k_i^{-1}\}$ (zero at either endpoint) and $\lambda_*=s+\delta_1+\delta_2$. {For same-side conductivities $\lambda_*=\lambda_\pm$ with the corresponding sign. For $p\ge0$ write}
\[
\mathsf R_{ii}^\pm:=\mathsf R_{ij}^\pm\mathsf R_{ji}^\pm,\qquad L(t):=1+\log^+\!\frac1t,\qquad
 \|v\|_{\ell^1_p}:=\sum_{n\ge0}(n+1)^p|v_n|.
\]
Here $\mathsf R_{ii}^\pm$ represents $i\to j\to i$ and $\ell^1_0=\ell^1$. {We estimate the moment of order $m-1$ required by~\eq{kelvin} from~\eq{recurrence}.} The lower bound~\eq{tail} will be used in Sections~\ref{sec:soft} and~\ref{sec:sharpness}.
\begin{prop}[Same-side reflection resolvents]\lb{prop:resolv}
Use $-$ for $0\le k_1,k_2\le1$ and $+$ for $1\le k_1,k_2\le\infty$. If $\lambda_\pm>0$, the Neumann series for $(I-\mathsf R_{ii}^\pm)^{-1}$ converges in operator norm on each $\ell^1_p$, $p\ge0$. For integers $p\ge0$,
\be\lb{resolvent}
\begin{aligned}
\|(I-\mathsf R_{ii}^-)^{-1}v\|_{\ell^1_p}&\le C_p{\biggl(1+\frac{1}{\lambda_-^{p+1-\alpha}}\biggr)}\|v\|_{\ell^1_{\max\{p,\alpha\}}},\\[4pt]
\|(I-\mathsf R_{ii}^+)^{-1}v\|_{\ell^1_p}&\le C_p{\biggl(1+\frac{1}{\lambda_+^{p+2}L(\lambda_+)}\biggr)}\|v\|_{\ell^1_p}.
\end{aligned}
\ee
For each sign, the unique solution of~\eq{recurrence} in $\ell^1\times\ell^1$ satisfies
\be\lb{masses}
{\frac1{C\lambda_-^{1-\alpha}}}\le\|\widehat h_i^-\|_{\ell^1}\le {\frac{C}{\lambda_-^{1-\alpha}}},\qquad {\frac1{C\lambda_+^2L(\lambda_+)}}\le\|\widehat h_i^+\|_{\ell^1}\le {\frac{C}{\lambda_+^2L(\lambda_+)}}.
\ee
For real $p\ge0$ and $0<\lambda_\pm\le r\le r_*$,
\be\lb{tail}
\sum_{r^{-1}\le n\le C/r}(n+1)^p\widehat h_{i,n}^-\ge {\frac{c_p}{r^{p+1-\alpha}}},\qquad
\sum_{r^{-1}\le n\le C/r}(n+1)^p\widehat h_{i,n}^+\ge {\frac{c_p}{r^{p+2}L(r)}}.
\ee
{Here $c,C$ and $r_*\in(0,1/2]$ depend only on $r_1,r_2,\varepsilon_0$, and $c_p,C_p$ also on $p$.}
\end{prop}
\begin{proof}
{\textit{The transformed chains.} A step} $n\to n'$ has $(X,Y,a)=(n,n',3)$ for $-$ and $(n+1,n'+1,1)$ for $+$. The Doob transforms are
\[
\widehat P_i^-(X,Y):=\chi_X P_i^{(3)}(X,Y)\frac{W_j^-(Y+1)}{W_i^-(X+1)},\qquad
\widehat P_i^+(X,Y):=P_i^{(1)}(X,Y)\frac{A_j(Y)}{A_i(X)}.
\]
{Both kernels have unit mass by harmonicity. For $+$ we take $X\ge1$ and $\widehat P_i^+(X,0)=0$.} Denote the transformed laws by $\widehat\bP^\pm_{i,X}$ and expectations by $\widehat\bE^\pm_{i,X}$.

{Put $\mathcal S_t:=\sum_{l=0}^{t-1}(X_l+X_{l+1}+a)$. Starting at degree one ($X=0$ for $-$ and $X=1$ for $+$), we shall prove in~\eq{paths} that
\[
 \widehat\bP^\pm_{i,X}\{q+1\le X_{2q}\le Cq,\ \mathcal S_{2q}\le Cq^2\}\ge\frac18,\qquad q\ge1.
\]
{The terminal degree gives the moment weight, and $\mathcal S_{2q}$ gives the gap factor.} For the limiting transfers at contact, these paths contribute at least $c_p q^p/W_i^\pm(q)$ to $\|(\mathsf R_{ii}^\pm)^q\mathsf e_0\|_{\ell^1_p}$ by telescoping. The upper bound also requires control of small terminal degrees.}

{\textit{Moments at contact.}} The ratio $\Lambda(Y)=\widehat P_i^\pm(X,Y)/P_i^{(a)}(X,Y)$ is nondecreasing, so $\operatorname{Cov}(\Lambda(Y),\mathbf1_{\{Y\ge y\}})\ge0$ under the full law. This law increases stochastically with $X$ by the geometric sum representation. Using a common fresh uniform variable for the two quantiles at each step keeps the transformed chain above the full chain from $(i,0)$.

Write $\bE_*$ for either $\bE^{(a)}_{i,X}$ or $\widehat\bE^\pm_{i,X}$ with the corresponding $a$. We claim
\be\lb{moments}
{\bE_*(X_l+1)^p\le C_p(X+l+1)^p\quad(p\ge0).}
\ee
{Under the full law, for integers $p\ge1$, $\bE[Y(Y-1)\cdots(Y-p+1)]=\rho_{ji}^p\prod_{h=0}^{p-1}(X+a+h)$. Expanding in falling factorials cancels the degree-$2p$ terms in the variance, giving}
\[
\bE(Y+1)^p=\rho_{ji}^p(X+1)^p+O_p((X+1)^{p-1}),\qquad
\operatorname{Var}((Y+1)^p)\le C_p(X+1)^{2p-1}.
\]
{To control the change of law, put $y_0=\lfloor\bE Y\rfloor=\lfloor\rho_{ji}(X+a)\rfloor$. Then $c(X+1)\le y_0+1\le C(X+1)$ and $\Lambda(y_0)\le C$. By~\eq{harmonic1}, $W_j^-(y+2)-W_j^-(y+1)=O((y+1)^{\alpha-1})$. Using~\eq{drift2} and $A_j(0)=0$ for $+$ gives, for $y\ge y_0/2$,
\[
 0\le\Lambda(y+1)-\Lambda(y)\le C
 \begin{cases}
 \dfrac{(y+1)^{\alpha-1}}{(X+1)^\alpha}&(-),\\[10pt]
 \dfrac{1}{(y+1)\log(X+1)}&(+)
 \end{cases}
 \ \le\frac{C'}{X+1}.
\]
For $y<y_0/2$, $|\Lambda(y)-\Lambda(y_0)|\le\Lambda(y_0)$ and $y_0-y\ge c(X+1)$. Hence $|\Lambda(y)-\Lambda(y_0)|\le C|y-y_0|/(X+1)$ for all $y$, and}
\[
 \operatorname{Var}\Lambda(Y)\le\bE|\Lambda(Y)-\Lambda({y_0})|^2
 \le C\frac{1+\operatorname{Var}Y}{(X+1)^2}\le\frac{C'}{X+1}.
\]
{Since $\bE\Lambda(Y)=1$, the change in the moment is $\operatorname{Cov}(\Lambda(Y),(Y+1)^p)$, bounded by $C_p(X+1)^{p-1}$ by Cauchy--Schwarz. As $\rho_{ji}/r_j=1/r_i$, under either law}
\[
 \bE_*\!\left[\left(\frac{X_{l+1}+1}{r_{i_{l+1}}}\right)^p\Bigm|\,X_l\right]
 \le\left(\frac{X_l+1}{r_{i_l}}\right)^p+C_p(X_l+1)^{p-1}.
\]
Take expectations, sum in $l$ and induct from $p=0$, using $\sum_{t<l}(X+t+1)^{p-1}\le(X+l+1)^p$. Jensen's inequality at $\lceil p\rceil$ gives~\eq{moments} for real $p>0$.

{\textit{Gap dependence.} Since $n+n'+3=X+Y+a$ for either sign, the gap factors in~\eq{transfer} multiply to $w_\varepsilon(t):=(1+s^2)^{-\mathcal S_t}$ along a path of length $t$.}
Fix the initial sphere $i$ and put $b(0)=1$, $c(0)=0$. For the full chain from $(i,0)$,
\be\lb{generating}
\bE_{i,0}^{(a)}[w_\varepsilon(t)z^{X_t}]=[b(t)+r_{i_t}c(t)(1-z)]^{-a},
\qquad 0\le z\le1,
\ee
where $c(t+1)=c(t)+b(t)/r_{i_t}$ and $b(t+1)=b(t)+\varepsilon c(t+1)$. Conditioning on $X_t$ gives
\[
\bE_{i,0}^{(a)}[w_\varepsilon(t+1)z^{X_{t+1}}]=\psi^a\bE_{i,0}^{(a)}[w_\varepsilon(t)\psi^{X_t}],\qquad
 \psi:=\frac{r_{i_t}}{d-r_{i_{t+1}}z}.
\]
Substitute~\eq{generating} at $z=\psi$ and use $r_{i_t}(\psi^{-1}-1)=\varepsilon+r_{i_{t+1}}(1-z)$ to obtain the recursion.
Since $r_{i_t}\le r_1+r_2$, we have componentwise
\[
c(t)\ge\frac{t}{r_1+r_2},\qquad
\binom{b(t+1)}{s(r_1+r_2)c(t+1)}
\ge\begin{pmatrix}1&s\\s&1\end{pmatrix}
\binom{b(t)}{s(r_1+r_2)c(t)}.
\]
{Iteration gives $2b(2q)\ge(1+s)^{2q}+(1-s)^{2q}$. The weight $w_\varepsilon(t)$ decreases in each state. Coupling with the full chain from zero and~\eq{generating} at $z=1$ thus give
\[
 \bE_*w_\varepsilon(2q)\le\bE^{(a)}_{i,0}w_\varepsilon(2q)=b(2q)^{-a}\le 2^a(1+s)^{-2aq}\le Ce^{-csq}
\]
for every initial state, using $\log(1+s)\ge s/(1+s)$ and $\varepsilon\le\varepsilon_0$.}

{{\textit{Conductivity endpoints.} For $k_i=0$ ($-$) or $k_i=\infty$ ($+$),~\eq{transfer} and~\eq{contactmarkov} give the entry}
$(1+s^2)^{-(X+Y+a)}\widehat P_i^\pm(X,Y)W_i^\pm(n+1)/W_j^\pm(n'+1)$.
{Telescoping over $q$ round trips gives}}
\be\lb{coupling}
\begin{aligned}
\sum_{n'}(n'+1)^p[(\mathsf R_{ii}^-)^q]_{n'n}&=W_i^-(n+1)\widehat\bE^-_{i,n}\Bigg[w_\varepsilon(2q)\frac{(X_{2q}+1)^p}{W_i^-(X_{2q}+1)}\Bigg],\\
\sum_{n'}(n'+1)^p[(\mathsf R_{ii}^+)^q]_{n'n}&=\frac{A_i(n+1)}{n+1}\widehat\bE^+_{i,n+1}\Bigg[w_\varepsilon(2q)\frac{X_{2q}^{p+1}}{A_i(X_{2q})}\Bigg].
\end{aligned}
\ee
For $p=0$ in the insulating case we need a negative moment. Uniformly in $X\ge0$,
\be\lb{negative}
\widehat\bE^-_{i,X}[w_\varepsilon(t)(X_t+1)^{-\beta}]\le C_\beta(t+1)^{-\beta}b(t)^{\beta-3}\qquad(0\le\beta<3).
\ee
{Indeed, the integrand decreases in each state, so coupling reduces the bound to the full chain from $(i,0)$. In~\eq{generating} with $a=3$ the $z^n$ coefficient is at most $\binom{n+2}{2}(b(t)+r_{i_t}c(t))^{-3}\le C(n+1)^2/(t+1)^3$. Using the total mass $b(t)^{-3}$ above the cutoff gives
\[
 \widehat\bE^-_{i,X}[w_\varepsilon(t)(X_t+1)^{-\beta}]
 \le \frac{C}{(t+1)^3}\sum_{n+1\le(t+1)/b(t)}(n+1)^{2-\beta}
 +\Bigl(\frac{b(t)}{t+1}\Bigr)^\beta b(t)^{-3}
 ,
\]
which proves~\eq{negative} since $2-\beta>-1$.}

{For $p=0$ use~\eq{negative} with $\beta=\alpha$. For $p\ge1$ use Cauchy--Schwarz, $w_\varepsilon(2q)^2\le w_\varepsilon(2q)$ and~\eq{moments} at order $2(p-\alpha)$. By~\eq{harmonic1} the first sum in~\eq{coupling} satisfies
\[
\sum_{n'}(n'+1)^p[(\mathsf R_{ii}^-)^q]_{n'n}
 \le C_p(n+1)^\alpha e^{-csq}
 \begin{cases}
 (q+1)^{-\alpha},&p=0,\\
 (n+q+1)^{p-\alpha},&p\ge1.
 \end{cases}
\]}

{For conductors let $X=n+1$. By~\eq{drift2} and monotonicity of $y/\log(1+y)$, splitting at $y=X+q+1$ gives $y^{p+1}/A_i(y)\le C[(X+q+1)^{p+1}+y^{p+1}]/\log(X+q+2)$ for $y\ge1$. Cauchy--Schwarz in~\eq{coupling} and~\eq{moments} at order $2p+2$ yield
\[
\begin{aligned}
\sum_{n'}(n'+1)^p[(\mathsf R_{ii}^+)^q]_{n'n}
 &\le C_pe^{-csq}\frac{\log(1+X)}{X}\frac{(X+q+1)^{p+1}}{\log(X+q+2)}\\
 &\le C_p'e^{-csq}\bigg(X^p+\frac{(q+1)^{p+1}}{1+\log(q+2)}\bigg),
\end{aligned}
\]
by $(X+q+1)^{p+1}\le2^p(X^{p+1}+(q+1)^{p+1})$ and $\log(1+X)\le X$.}

{\textit{Lower bounds.} At contact $b(2q)=1$ and $r_i c(2q)=q/p_j$. By~\eq{generating}, $X_{2q}$ under the full law from zero is the sum of $a$ independent geometric variables of mean $q/p_j$. One summand and the coupling give $\widehat\bP^\pm_{i,X}\{X_{2q}\ge q+1\}\ge(1+p_j/q)^{-q-1}\ge1/4$ for $q\ge1$. Summing~\eq{moments} at order one gives $\widehat\bE^\pm_{i,X}(X_{2q}+q^{-1}\mathcal S_{2q})\le C_0(X+q+1)$. Markov's inequality excludes at most $1/8$ of the total probability when $C=8C_0$, so}
\be\lb{paths}
\widehat\bP^\pm_{i,X}\{q+1\le X_{2q}\le C(X+q+1),\quad\mathcal S_{2q}\le Cq(X+q+1)\}\ge {\frac18}.
\ee
{From $\mathsf e_0$, $(X,n')=(0,X_{2q})$ for $-$ and $(1,X_{2q}-1)$ for $+$. On the event in~\eq{paths}, $q\le n'\le Cq$ and $\mathcal S_{2q}\le Cq^2$. By~\eq{harmonic1} and~\eq{drift2}, $W_i^\pm(n'+1)\le C W_i^\pm(q)$. Hence these paths contribute at least $c_p (1+s^2)^{-Cq^2}q^p/W_i^\pm(q)$ to~\eq{coupling} for $p\ge0$.}

{\textit{Finite conductivities.} The ratio of $\theta_{i,n}^\pm$ in~\eq{transfer} to its endpoint value $((n+2)/(n+1))^{\pm1}$ satisfies}
\be\lb{ratios}
\frac{1-\delta_i}{1+2\delta_i}
 \le\frac{1-\delta_i}{1+\delta_i\Bigl(\dfrac{n+2}{n+1}\Bigr)^{\pm1}}
 \le 1-\delta_i.
\ee
Let $w_{\bm k}^\pm(t)$ be the product of these ratios for $\bm k=(k_1,k_2)$ over departures $i_l$, $0\le l<t$, with $n=X_l$ for $-$ and $n=X_l-1$ for $+$. Insert $w_{\bm k}^\pm(2q)$ in~\eq{coupling}. Each sphere occurs $q$ times. Since $\log((1+2\delta)/(1-\delta))\le4\delta$ for $0\le\delta\le1/2$,
\[
w_{\bm k}^\pm(2q)\le e^{-q(\delta_1+\delta_2)},\qquad
 w_{\bm k}^\pm(2q)\ge e^{-4q(\delta_1+\delta_2)}\quad\text{if }\max_i\delta_i\le\frac12.
\]
{Since $n+q+1\le(n+1)(q+1)$ and $cs+\delta_1+\delta_2\ge\min\{c,1\}\lambda_\pm$, we obtain for integers $p\ge0$,}
\be\lb{iterates1}
\sum_{n'}(n'+1)^p[(\mathsf R_{ii}^-)^q]_{n'n}\le C_p(n+1)^{\max\{p,\alpha\}}(q+1)^{p-\alpha}e^{-c\lambda_-q},
\ee
\be\lb{iterates2}
\sum_{n'}(n'+1)^p[(\mathsf R_{ii}^+)^q]_{n'n}\le C_p(n+1)^p\frac{(q+1)^{p+1}}{1+\log(q+2)}e^{-c\lambda_+q}.
\ee
Group the terms with $2q$ and $2q+1$ reflections in the iteration of~\eq{recurrence}. By positivity their joint contribution to the moment of order $m-1$ satisfies, for $q\ge1$,
\[
 \|(\mathsf R_{ii}^\pm)^q(\mathsf e_0+\mathsf R_{ij}^\pm\mathsf e_0)\|_{\ell^1_{m-1}}
 \le C_m\frac{q^{m-1}}{W_i^\pm(q)}e^{-cq\lambda_\pm}.
\]
The $n$th column in~\eq{transfer} is bounded by $2P_i^{(3)}(n,\cdot)$. Thus~\eq{moments} gives $\|\mathsf R_{ji}^\pm\|_{\ell^1_p\to\ell^1_p}\le C_p$ for all $p\ge0$. Apply~\eq{iterates1}--\eq{iterates2} with $p=m-1$, using the $\ell^1_\alpha$ input bound for $-$ at $m=1$. If $\max_i\delta_i\le1/2$ and $q\lambda_\pm\le2$, the even term alone contributes at least $c_m q^{m-1}/W_i^\pm(q)$. On the paths in~\eq{paths} from degree one,
$w_\varepsilon(2q)w_{\bm k}^\pm(2q)\ge\exp[-Cs^2q^2-4q(\delta_1+\delta_2)]\ge c$.

\textit{Summation.} For $\delta>0$ and $\mu>-1$, integral comparison gives
$\sum_{q\ge0}(q+1)^\mu e^{-c\delta q}\le C_\mu(1+\delta^{-\mu-1})$. For $p\ge0$ we also have
\be\lb{logarithm}
\sum_{q\ge0}\frac{(q+1)^{p+1}e^{-c\delta q}}{1+\log(q+2)}\le C_p\Bigg(1+{\frac{1}{\delta^{p+2}L(\delta)}}\Bigg).
\ee
It suffices to take $0<\delta\le1$. Since $(q+1)^{p+1}/(1+\log(q+2))$ increases, the sum over $q\le2/\delta$ is at most $C_p\delta^{-p-2}/L(\delta)$. For $q>2/\delta$ the denominator is at least $L(\delta)$, so the power sum with $\mu=p+1$ gives the same bound for the tail.

For $T_{n'n}\ge0$, $\|T\|_{\ell^1_{p'}\to\ell^1_p}=\sup_n(n+1)^{-p'}\sum_{n'}(n'+1)^pT_{n'n}$. At $p=0$,~\eq{iterates1} retains $(n+1)^\alpha$. To obtain convergence on $\ell^1$, drop the survival factors $\chi_{X_l}\le1$ in the original path sum. By~\eq{ratios} and coupling,
\[
 \sum_{n'}[(\mathsf R_{ii}^-)^q]_{n'n}
 \le e^{-q(\delta_1+\delta_2)}\bE^{(3)}_{i,n}w_\varepsilon(2q)
 \le e^{-q(\delta_1+\delta_2)}b(2q)^{-3}\le Ce^{-c\lambda_-q}.
\]
{For all other integer cases,~\eq{iterates1}--\eq{iterates2} give summable operator norms on $\ell^1_p$. For noninteger $p$ interpolate the normalized column sums at adjacent integers by H\"older's inequality. At $p=0$,~\eq{iterates1} gives the sharper bound
$\|(\mathsf R_{ii}^-)^q\|_{\ell^1_\alpha\to\ell^1}\le C(q+1)^{-\alpha}e^{-c\lambda_-q}$.
Summing~\eq{iterates1} with $\mu=p-\alpha>-1$, $\delta=\lambda_-$ and~\eq{iterates2} by~\eq{logarithm} with $\delta=\lambda_+$ yields~\eq{resolvent}.}

{Eliminating $\widehat h_j^\pm$ in~\eq{recurrence} gives the unique $\ell^1$ solution
\[
 \widehat h_i^\pm=\sum_{q\ge0}(\mathsf R_{ii}^\pm)^q(\mathsf e_0+\mathsf R_{ij}^\pm \mathsf e_0).
\]
{The one-step bound controls the input in $\ell^1_\alpha$ even at $p=0$. By positivity it suffices for the lower bound to retain the terms with $2q$ reflections.}

{For $\lambda_\pm\le r\le r_*$ and $1/r\le q\le2/r$, paths in~\eq{paths} from $\mathsf e_0$ end in $1/r\le n'\le C/r$. As $q\lambda_\pm\le2$, both damping factors are bounded below. Each $q$ contributes at least $cr^\alpha$ for $-$ and $c/(rL(r))$ for $+$. Sum over at least $c/r$ such $q$ using $(n'+1)^p\ge r^{-p}$ to get~\eq{tail}. At $r=\lambda_\pm$ this matches~\eq{resolvent} for integral $p$. For~\eq{masses} use $p=0$ and $\|\widehat h_i^\pm\|_{\ell^1}\ge1$ for $\lambda_\pm>r_*$.}}
\end{proof}

{For the transverse field in Section~\ref{sec:soft} we complement~\eq{tail} with}
\be\lb{weights}
\sum_{n\ge0}\frac{\widehat h_{i,n}^-}{1+(n+1)t}\le C(\lambda_-+t)^{\alpha-1}\qquad(t\ge0).
\ee
{Paths of length $l$ start at $(i_0,0)$, with $i_0=i$ for even $l$ and $i_0=j$ for odd $l$. Their weight ratio is $W_{i_0}^-(1)/W_i^-(X_l+1)$. By~\eq{harmonic1} and~\eq{ratios}, for $t>0$ they contribute at most
\[
 C\widehat\bE^-_{i_0,0}\!\left[{\frac{w_\varepsilon(l)}{(X_l+1)^\alpha[1+t(X_l+1)]}}\right]
 \le {\frac{C'}{(l+1)^\alpha}}{\min\Bigl\{1,\frac{1}{(l+1)t}\Bigr\}}
\]
by~\eq{negative} with $\beta=\alpha,\alpha+1$ and $b(l)\ge1$. For $t>\lambda_-$ sum over $l+1\le1/t$ and $l+1>1/t$ to get $Ct^{\alpha-1}$. For $0\le t\le\lambda_-$ use~\eq{masses}.}
{For $\lambda_-\le r\le r_*$ take $t=r$. The denominator is bounded on the band in~\eq{tail}, so the sum of $\widehat h_{i,n}^-$ over this band has order $r^{\alpha-1}$.}

\setlength{\abovedisplayskip}{3.7pt plus 2pt minus 3.15pt}
\setlength{\belowdisplayskip}{3.7pt plus 2pt minus 3.15pt}
\subsection{Derivative bounds for general incident fields}\lb{sec:maximum}
For arbitrary contrasts we compare gradients with the conducting kernels at $1/\delta_i=\max\{k_i,k_i^{-1}\}$.
\begin{theorem}[A maximum bound for arbitrary contrasts]\lb{thm:maximum}
Assume~\eq{equation}--\eq{data}. For all $k_1,k_2>0$,
\[
\max\Big\{\|D^mu_0\|_{L^\infty(D_1\cap\cB_0)},\max_{i=1,2}(1+k_i)\|D^mu_i\|_{L^\infty(\cB_i)}\Big\}\le C_mM_m\Bigl(1+\frac{1}{\lambda_*^{m+1}L(\lambda_*)}\Bigr).
\]
\end{theorem}

\begin{proof}
{\textit{Gradient domination.} Take $\bm o_i=0$, $R=|x|>r_i$, $\bm e=x/R$ and $\bS_e=\bI-2\bm e\otimes\bm e$. Differentiate using $D(I_ix)=(r_i/R)^2\bS_e$ and integrate by parts to write $\cM_i h(y)=\int_0^1t^{q_i}y\cdot\nabla h(ty)\,\rd t$. Thus}
\be\lb{gradient}
\nabla\cR_i h(x)=\theta_i\Big(\frac{r_i}R\Big)^3\bigg[\bS_e\nabla h(I_ix)-\int_0^1t^{q_i}({q_i}\bS_e+\bm e\otimes\bm e)\nabla h(tI_ix)\,\rd t\bigg].
\ee
{The first matrix is orthogonal and the second has eigenvalues $1-q_i,q_i,q_i$.}
Restoring the centers, put $\Psi_{i,t}(x)=\bm o_i+t(I_ix-\bm o_i)$.
Since $\max\{q_i,1-q_i\}=1/(1+\delta_i)$, define
\[
\mathscr P_i f(x):=|\theta_i|\Big(\frac{r_i}{|x-\bm o_i|}\Big)^3
\Big(f(\Psi_{i,1}(x))+\frac{1}{1+\delta_i}\int_0^1t^{q_i} f(\Psi_{i,t}(x))\,\rd t\Big).
\]
{Thus $|\nabla\cR_i h|\le\mathscr P_i|\nabla h|$. For $f(y)=(|y-\bm o_i|/r_i)^n$, use $q_i\ge\delta_i/(1+\delta_i)$ and $|\theta_i|=(1-\delta_i)/(1+\delta_i)$ to obtain}
\[
\mathscr P_i f(x)=|\theta_i|\Big(1+\frac{1}{(1+\delta_i)(n+1+q_i)}\Big)\Big(\frac{r_i}{|x-\bm o_i|}\Big)^{n+3}
\le\frac{(1-\delta_i)(n+2)}{n+1+(n+2)\delta_i}\Big(\frac{r_i}{|x-\bm o_i|}\Big)^{n+3}.
\]
{Only in the comparison matrices $\mathsf R^+$ do we replace $k_i$ by $1/\delta_i$, making the last coefficient $\theta_{i,n}^+$. In $\overline\cB_j$ put $z=|x-\bm o_j|/r_j$. Since $|x-\bm o_i|\ge d-r_jz$ for $j\ne i$, the binomial expansion gives $\mathscr P_i f(x)\le\sum_{n'\ge0}(\mathsf R_{ji}^+)_{n'n}z^{n'}$.}

{\textit{Higher derivatives.} Let $R=|x-\bm o_i|$, $\bm e=(x-\bm o_i)/R$ and $Q$ be either matrix in~\eq{gradient}. Since $\|Q\|_{\rm op}\ge1/2$, homogeneity gives for $a\ge1$,
\[
 \Big|D^a\Big[\Big(\frac{r_i}{R}\Big)^3 Q\Big]\Big|\le C_a\|Q\|_{\rm op}\Big(\frac{r_i}{R}\Big)^3 R^{-a},\qquad |D^a\Psi_{i,t}|\le C_a t\Big(\frac{r_i}{R}\Big)^2 R^{1-a}.
\]
In $p-1$ derivatives of~\eq{gradient}, the term with $D^ph$ retains the bound $(r_i/R)^3\|Q\|_{\rm op}$ since $\|D\Psi_{i,t}\|_{\rm op}=t(r_i/R)^2\le1$. For $1\le u<p$, a term with $D^uh$ contains $u-1$ factors $D^{a_j}\Psi_{i,t}$ and $a_0$ derivatives on the prefactor. Since $\sum_{j=0}^{u-1}a_j=p-1$, the additional factor is at most $C_pR^{u-p}$. Thus for $\bm F_\ell(h)=(|D^p h|)_{p=1}^\ell$,}
\[
{ \bm F_\ell(\cR_i h)\le (I+N)\mathscr P_i\bm F_\ell(h),\qquad
 N_{pu}=C_\ell\mathbf1_{\{u<p\}}\max_{i=1,2}r_i^{u-p}.}
\]

Since $N^\ell=0$ and $N$ commutes with $\mathscr P_i$, $\|(I+N)^j\|_{\rm op}\le C_\ell(j+1)^{\ell-1}$. For alternating indices put $\mathscr P^{(j)}=\mathscr P_{i_1}\cdots\mathscr P_{i_j}$. Iteration gives
\be\lb{branches}
|D^\ell(\cR_{i_1}\cdots\cR_{i_j}h)(x)|\le C_\ell(j+1)^{\ell-1}(\mathscr P^{(j)}\mathbf1)(x)\max_{1\le p\le\ell}\|D^ph\|_{L^\infty(\cB_{i_j})},
\ee
for $h$ harmonic in $\cB_{i_j}$ and $x$ exterior to $S_{i_1}$, up to $S_{i_1}$ if $h\in C^\ell(\overline{\cB_{i_j}})$ or $j\ge2$.

{Put $q=\lfloor(j-1)/2\rfloor$. Apply the radial majorant from $i_j$ back to $i_1$, then use $\mathscr P_{i_1}\mathbf1\le2$ and the column bounds after~\eq{recurrence}. Thus
\[
 \|\mathscr P^{(j)}\mathbf1\|_{L^\infty(\bR^3\setminus\cB_{i_1})}
 \le 2\|\mathsf R_{i_1i_2}^+\cdots\mathsf R_{i_{j-1}i_j}^+\mathsf e_0\|_{\ell^1}
 \le 4\|(\mathsf R_{i_j i_j}^+)^q\mathsf e_0\|_{\ell^1}
 \le C\frac{(j+1)e^{-c\lambda_*j}}{1+\log(j+2)}.
\]
The last bound follows from~\eq{iterates2} with $p=n=0$, $j\le2q+2$ and $s+\delta_1+\delta_2=\lambda_*\le C$. By~\eq{logarithm},}
\be\lb{words}
\sum_{j\ge1}(j+1)^{\ell-1}\|\mathscr P^{(j)}\mathbf1\|_{L^\infty(\bR^3\setminus\cB_{i_1})}\le C_\ell\Bigl(1+\frac{1}{\lambda_*^{\ell+1}L(\lambda_*)}\Bigr).
\ee
{Each reflection has zero surface mean since $\cM_i h(\bm o_i)=0$. Its tangential gradient controls its exterior supremum by decay and the maximum principle. Thus for fixed $s>0$,~\eq{branches}--\eq{words} give absolute convergence in $C^\ell(\overline\cB_i)$ in~\eq{traces} even at the endpoints, with $\cM_i h=h-h(\bm o_i)$ at $k_i=\infty$. Each series has one term of each length, so~\eq{reduceddata}, \eq{branches} and~\eq{words} give
\[
 \max_i\|D^\ell h_i\|_{L^\infty(\cB_i)}
 \le C_m M_m\Bigl(1+\frac{1}{\lambda_*^{\ell+1}L(\lambda_*)}\Bigr),\qquad 1\le\ell\le m.
\]
Since $\lambda_*^{-(\ell+1)}\le1+\lambda_*^{-(m+1)}$, the result follows from~\eq{reconstructionbound}.}
\end{proof}

\subsection{Affine fields and uniform normalization}
\begin{corollary}[Affine fields]\lb{cor:midpoint}
Let $u_+,u_-$ solve~\eq{incident} with $H=x_1$ for $k_i\ge1$ and $H=x_2$ for $0<k_i\le1$, respectively. For every $m\ge1$ and $j=0,1,2$,
\be\lb{affine}
\begin{aligned}
(1+k_j)\|D^mu_{j,+}\|_{L^\infty(\cB_j)}&\le C_m\biggl(1+\frac{1}{\lambda_+^{m+1}L(\lambda_+)}\biggr),\\ (1+k_j)\|D^mu_{j,-}\|_{L^\infty(\cB_j)}&\le C_m(1+\lambda_-^{\alpha-m}).
\end{aligned}
\ee
On the closed gap segment, with matrix traces at the endpoints,
\[
{\frac1C}\le\frac{\pa_1u_{0,+}(x)}{1+\lambda_+^{-2}L(\lambda_+)^{-1}}\le C,\qquad {\frac1C}\le\frac{\pa_2u_{0,-}(x)}{1+\lambda_-^{\alpha-1}}\le C.
\]
The constants depend only on $r_1,r_2,\varepsilon_0$ and, in~\eq{affine}, on $m$.
\end{corollary}
\begin{proof}
{For $V=H$, \eq{recurrence} gives $\widehat h_i^\pm=(I-\mathsf R_{ii}^\pm)^{-1}(\mathsf e_0+\mathsf R_{ij}^\pm \mathsf e_0)$. By~\eq{transfer}, $(\mathsf R_{ij}^\pm \mathsf e_0)_n\le2\binom{n+2}{2}(r_i/d)^n$ and $r_i/d\le p_i<1$. The mode bounds, \eq{kelvin} and~\eq{multiplier} give}
\[
 (1+k_i)\|D^mu_{i,\pm}\|_{L^\infty(\cB_i)}
 +\|D^m\cR_i h_i^\pm\|_{L^\infty(\bR^3\setminus\cB_i)}
 \le C_m r_i^{1-m}\|\widehat h_i^\pm\|_{\ell^1_{m-1}}.
\]
{Apply~\eq{resolvent} with $p=m-1$, using the $\ell^1_\alpha$ bound on $\mathsf e_0+\mathsf R_{ij}^-\mathsf e_0$ when $m=1$. Adding $D^mH$ in the matrix gives~\eq{affine}.}

{Write $\pa_{\nabla H}=\nabla H\cdot\nabla$. By~\eq{multiplier} and~\eq{transfer}, at the poles and along the gap segment,}
\be\lb{affine1}
\pa_{\nabla H}u_{i,\pm}(\bm z_i^*)=\sum_n t_{i,n}\widehat h_{i,n}^\pm,\qquad
\pa_{\nabla H}\cR_i h_i^\pm(x)=\sum_n \theta_{i,n}^\pm \widehat h_{i,n}^\pm\Big(\frac{r_i}{|x-\bm o_i|}\Big)^{n+3}.
\ee
{On the segment $|x-\bm o_i|\le r_i+\varepsilon=|\bm z_j^*-\bm o_i|$. Since $\sum_{n'\ge0}\Pi_i^\varepsilon(n,n')=(r_i/(r_i+\varepsilon))^{n+3}$, positivity and~\eq{recurrence} give
\[
 \pa_{\nabla H}u_{0,\pm}(x)\ge 1+\pa_{\nabla H}\cR_i h_i^\pm(\bm z_j^*)
 =1+\|\mathsf R_{ji}^\pm\widehat h_i^\pm\|_{\ell^1}=\|\widehat h_j^\pm\|_{\ell^1}\ge1.
\]
The lower bounds follow from~\eq{masses} and the upper bounds from~\eq{affine} with $m=1$.

{By~\eq{ratios} each path weight is bounded by its limit ($k_i=\infty$ for $+$, $k_i=0$ for $-$). At fixed gap these bounds, summed by terminal degree, lie in every $\ell^1_p$ by~\eq{resolvent} with $\lambda_\pm=s>0$. Dominated convergence and the mode bounds give $C^m$ convergence up to each sphere. Recover the constants from $u_{i,\pm}(\bm o_i)=H(\bm o_i)+\cR_j h_j^\pm(\bm o_i)$.}\qedhere}
\end{proof}

We normalize the linear applied fields by localizing the source in the matrix.
\begin{prop}[Uniform normalization]\lb{prop:loading}
Let $H$ be linear with $H(0)=0$, $u$ solve~\eq{incident} and $w=u-H$. For any bounded region containing the balls there is a cutoff $\chi$ equal to one there such that $u_\chi=w+\chi H$ satisfies
\be\lb{loading}
\Div(a_{k_1,k_2}\nabla u_\chi)=\Div\bm f,\quad\|\bm f\|_{C^m(\bR^3)}\le C_m|\nabla H|,\quad\|u_\chi\|_{L^\infty(\bR^3)}+\|w\|_{L^\infty(\cB_0)}\le C|\nabla H|.
\ee
Here $\bm f$ is smooth and supported in a fixed matrix annulus. Also $\|u_\chi\|_{L^2(\bR^3)}\le C|\nabla H|$ and $\|u\|_{L^2(D)}\le C_D|\nabla H|$ for bounded $D$. Constants may depend on the region.
\end{prop}
\begin{proof}
{{Fix $R$ and $\chi$ independently of $\varepsilon,k_1,k_2$, with $B_{R/2}$ containing the prescribed region and $\chi\in C_c^\infty(B_{3R})$ equal to one on $B_{2R}$.} Since $\operatorname{curl}(\nabla H\times x)=2\nabla H$, set
\[
 \bm f:=\nabla(\chi H)-\operatorname{curl}\Big(\frac{\chi}{2}\nabla H\times x\Big)
 =H\nabla\chi-\frac12\nabla\chi\times(\nabla H\times x).
\]
This gives the support and norm bounds. Since $u_\chi=u+(\chi-1)H$, we have $\Div(a_{k_1,k_2}\nabla u_\chi)=\Delta(\chi H)=\Div\bm f$. By~\eq{incident} and interior estimates $u_\chi=O(|x|^{-2})$, $\nabla u_\chi=O(|x|^{-3})$ at infinity, so $u_\chi\in H^1(\bR^3)$. Test with $u_\chi$ and use $a_{k_1,k_2}=1$ on $\operatorname{supp}\bm f$. For $r\ge R/2$, radial integration and Cauchy--Schwarz give
\[
 r\int_{S^2}|u_\chi(r\omega)|^2\,\rd\omega\le\int_{\bR^3\setminus B_r}|\nabla u_\chi|^2
 \le\int_{\bR^3}a_{k_1,k_2}|\nabla u_\chi|^2\le\|\bm f\|_{L^2(\bR^3)}^2.
\]
Since $u_\chi$ is harmonic for $R/2<|x|<3R/2$, the mean value inequality gives $\sup_{\pa B_R}|u_\chi|\le C_R|\nabla H|$. The Kelvin transform $\widehat w(y)=(R/|y|)w(R^2y/|y|^2)$ is harmonic in $B_R$ with $\widehat w(0)=0$ by~\eq{incident}. Apply the maximum principle to $u_\chi,\widehat w$ in $B_R$ and the interior gradient bound to $\widehat w$ in $B_{R/2}$. Thus $\sup_{B_R}|u_\chi|\le C_R|\nabla H|$ and $|w(x)|\le C_R|\nabla H|(R/|x|)^2$ for $|x|\ge R$. {This gives~\eq{loading} and the $L^2$ bound for $u_\chi$. Choosing $R$ with $D\subset B_{R/2}$ gives $u=u_\chi$ on $D$, hence $\|u\|_{L^2(D)}\le |D|^{1/2}\|u_\chi\|_{L^\infty(B_R)}\le C_D|\nabla H|$.}\qedhere}
\end{proof}

\linespread{0.985}\selectfont
\setlength{\lineskiplimit}{0.5pt}
\setlength{\lineskip}{0.5pt}
\setlength{\abovedisplayskip}{3.0pt plus 2pt minus 2.35pt}
\setlength{\belowdisplayskip}{3.0pt plus 2pt minus 2.35pt}
\section{Spatial decay at high conductivities}\lb{sec:hard}
{Theorem~\ref{thm:maximum} gives~\eq{upperh} in the balls and near the axis. Away from the axis the logarithmic gain follows from the energy cost of a unit difference of surface means.}

\subsection{Neck coordinates}\lb{sec:neck}

Set $x=(r_1+r_2)y$, $\widetilde u(y)=u(x)$ and $\widetilde{\bm f}(y)=(r_1+r_2)\bm f(x)$. Then
\be\lb{scaling}
\Div_y\big(a_{k_1,k_2}((r_1+r_2)y)\nabla_y\widetilde u\big)=\Div_y\widetilde{\bm f},\qquad
D_y^m\widetilde u(y)=(r_1+r_2)^m D_x^mu(x).
\ee
{Since $\|\widetilde u\|_{L^2((r_1+r_2)^{-1}D)}=(r_1+r_2)^{-3/2}\|u\|_{L^2(D)}$,~\eq{data} changes by at most a fixed factor. In Sections~\ref{sec:hard}--\ref{sec:soft} we keep the notation, with $r_1+r_2=1$, $\rho=|x'|$ and $\nabla'=\nabla_{x'}$. Set $d_i(x):=(|x-\bm o_i|^2-r_i^2)/(2r_i)$, so $d_i=0$ and $\nabla d_i=\nu_i$ on $S_i$. The facing graphs $x_1=\zeta_i(x')$ satisfy}
\[
 (-1)^i\zeta_i=\frac{\varepsilon}{2}+r_i-\sqrt{r_i^2-\rho^2}
 =\frac{\varepsilon}{2}+\frac{\rho^2}{2r_i}+O(\rho^4).
\]
Thus the width $h=\zeta_2-\zeta_1$ and mid-surface $\mathfrak m=(\zeta_1+\zeta_2)/2$ satisfy
\[
 h=\varepsilon+\frac{\rho^2}{2r_1r_2}+O(\rho^4),\qquad
 \mathfrak m=\frac{r_1-r_2}{4r_1r_2}\rho^2+O(\rho^4).
\]
Concavity of the square root gives $h\ge\varepsilon+2\rho^2$ and $|\nabla'\zeta_i|\le C\rho$. Fix $C_0\ge1$ and a center $x'_0\in\bR^2$ with $\varepsilon+|x'_0|^2$ small. Take
$\varepsilon+|x'_0|^2\le R\le C_0\sqrt{\varepsilon+|x'_0|^2}$ and set $\delta=(\varepsilon+|x'_0|^2)/R$.
For $c_0\le c/C_0$ we have $c\delta R\le h\le C\delta R$ on $|x'-x'_0|<c_0R$. Define $x=\Phi(y)$ by
\[
x'=x'_0+Ry',\quad x_1=\begin{cases}
\mathfrak m(x')+{\dfrac{y_1}{\delta}h(x')},&|y_1|\le{\dfrac\delta2},\\[9pt]
\zeta_1(x')+R\Bigl(y_1+{\dfrac\delta2}\Bigr),&y_1<-{\dfrac\delta2},\\[9pt]
\zeta_2(x')+R\Bigl(y_1-{\dfrac\delta2}\Bigr),&y_1>{\dfrac\delta2}.
\end{cases}
\]
Over $B'_{c_0}$ the flattened domain $\widetilde\Omega$ consists of the gap $|y_1|<\delta/2$ and strips $0<(-1)^iy_1-\delta/2<1$ in the balls. On $\widetilde\Omega^\ell=\widetilde\Omega\cap\Phi^{-1}(\cB_\ell)$ set
$D\Phi=R\bJ_\ell$ and $\widetilde a(y_1):=a_{k_1,k_2}(\Phi(y))$.
{The only entries with a small denominator are in the first row of $\bJ_0$,
\[
 [\bJ_0]_{11}=\frac{h}{\delta R},\qquad
 [\bJ_0]_{1a}=\pa_a\mathfrak m+\frac{y_1}{\delta}\pa_a h,\qquad a=2,3.
\]
{Here $\pa_a=\pa_{x_a}$. Using $|\nabla'h|\le C\sqrt{\delta R}$, bounded higher derivatives of $h$ and $R^2\le C_0^2\delta R$, we get for $j\ge1$}
\[
 |D_{y'}^{j-1}\pa_{y_1}[\bJ_0]_{1a}|
 \le \frac{R^j|D_{x'}^j h|}{\delta R}\le C_j .
\]
{The same holds for $D_{y'}^j[\bJ_0]_{11}$ and higher normal derivatives vanish. Since $\det\bJ_0=h/(\delta R)$ and $\det\bJ_i=1$, $\bJ_\ell^{\pm1}$ are uniformly smooth. The triangular map $\Phi/R$ is uniformly bi-Lipschitz since $\pa_{y_1}\Phi_1\ge cR$ and $|\nabla_{y'}\Phi_1|\le CR$. By the chain rule, the $C_R^{m,\beta}(\overline{\Phi(\widetilde\Omega^\ell)})$ and $C^{m,\beta}(\overline{\widetilde\Omega^\ell})$ norms are uniformly equivalent under pullback.}}
For $V=u\circ\Phi$ the energy becomes
\[
 R\sum_{\ell=0}^2 k_\ell\int_{\widetilde\Omega^\ell}\bA_\ell\nabla V\cdot\nabla V\,\rd y,\qquad
 \bA_\ell:=(\tdet\bJ_\ell)\bJ_\ell^{-1}\bJ_\ell^{-T}.
\]
{Uniform ellipticity and all bounds persist for any comparable height, e.g., $h(x'_0)$.}

\subsection{Dirichlet lifts}\lb{sec:lifts}
{For $t,\delta>0$ put $I_\delta=(-\delta/2,\delta/2)$ and $\mathcal T_t=I_\delta\times B'_t(y'_0)$. Let $Z\in H^1(\mathcal T_{2t})\cap L^\infty(\mathcal T_{2t})$ vanish on both flat faces and solve
\[
 \Div(\bA\nabla Z)=\Div\bm g+F\quad\text{in }\mathcal T_{2t}.
\]
{Let $m\ge1$, $0<\beta<1$, $\bA=\bA^T$, $\nu\bI\le\bA\le\nu^{-1}\bI$ and $\|\bA\|_{C_t^{m-1,\beta}(\overline{\mathcal T_{2t}})}\le \Lambda_A$. For $n\in\bZ$ put $\bS_n=\diag((-1)^n,1,1)$, $\Psi_n y=(n\delta+(-1)^n y_1,y')$ and extend as in Figure~\ref{fig:neck-reflection} by}
\[
 (\widehat Z,\widehat{\bA},\widehat{\bm g},\widehat F)\circ \Psi_n
 =((-1)^n Z,\bS_n\bA\bS_n,(-1)^n\bS_n\bm g,(-1)^n F).
\]
The zero traces give $\widehat Z\in H^1_{\rm loc}(\bR\times B'_{2t}(y'_0))$. For $\psi\in C_c^\infty(\bR\times B'_{2t}(y'_0))$ the finite sum $\psi_*=\sum_n(-1)^n\psi\circ\Psi_n$ vanishes on both faces by cancellation. Thus $D\Psi_n=\bS_n$ gives
\[
 \int_{\bR\times B'_{2t}(y'_0)}\!\big[(\widehat{\bA}\nabla\widehat Z-\widehat{\bm g})\cdot\nabla\psi+\widehat F\psi\big]
 =\int_{\mathcal T_{2t}}\!\big[(\bA\nabla Z-\bm g)\cdot\nabla\psi_*+F\psi_*\big]=0.
\]

Apply Lemma~\ref{lem:layers} on $z+tQ_2$, $z=(z_1,y'_0)$, $z_1\in\overline I_\delta$. Reflection preserves ellipticity and layer norms. Scaling gives data $t\widehat{\bm g},t^2\widehat F$ at $z+t\,\cdot$ and $\|\widehat Z(z+t\,\cdot)\|_{L^2(Q_2)}\le |Q_2|^{1/2}\|Z\|_{L^\infty(\mathcal T_{2t})}$. Hence
\[
 \|Z\|_{C_t^{m,\beta}(\overline{\mathcal T_t})}
 \le C\big(\|Z\|_{L^\infty(\mathcal T_{2t})}+t\|\bm g\|_{C_t^{m-1,\beta}(\overline{\mathcal T_{2t}})}+t^2\|F\|_{C_t^{m-2,\beta}(\overline{\mathcal T_{2t}})}\big),
\]
with $C=C(m,\beta,\nu,\Lambda_A)$ independent of $\delta/t$. For $m=1$ the last term is $t^2\|F\|_{L^\infty(\mathcal T_{2t})}$. Pairs in $\mathcal T_t$ within distance $t$ share a layer of some $z+tQ_1$. Otherwise use suprema.}

\begin{figure}[!t]
\centering
\begin{tikzpicture}[x=1cm,y=1cm,>=latex,font=\small,
    every node/.style={inner sep=1.1pt},
    face/.style={line width=.72pt},
    aux/.style={black!55,thin,densely dashed},
    markpt/.style={circle,fill=black,inner sep=1.25pt},
    refarrow/.style={->,line width=.6pt,shorten >=2pt,shorten <=2pt}]
  \def\hh{1.05}
  \def\ww{1.14}
  \begin{scope}
    \clip (-1.62,-\hh) rectangle (1.62,\hh);
    \fill[black!10] (-1.62,-\hh) rectangle (1.62,\hh);
    \draw[face,fill=black!2] (-2.01,0) circle[radius=1.58];
    \draw[face,fill=black!2] (2.22,0) circle[radius=1.79];
  \end{scope}
  \node at (-1.03,.54) {$S_1$};
  \node at ( 1.03,.54) {$S_2$};
  \node[markpt,label=above:$x$] at (.155,.30) {};
  \draw[<->,thin] (-.459,-.30) -- (.455,-.30)
        node[midway,below=2pt] {$h(x')$};
  \draw[thin,->] (-1.45,-1.32) -- (1.40,-1.32) node[right] {$x_1$};
  \draw[refarrow] (1.74,0) -- (3.05,0) node[midway,above=2pt] {$\Phi^{-1}$};
  \begin{scope}[xshift=4.05cm]
    \fill[black!10] (-.57,-\hh) rectangle (.57,\hh);
    \draw[face] (-.57,-\hh) -- (-.57,\hh) (.57,-\hh) -- (.57,\hh);
    \node[markpt,label=above:$y$] at (.19,.30) {};
    \draw[<->,thin] (-.57,-.30) -- (.57,-.30) node[midway,below=2pt] {$\delta$};
    \draw[thin,->] (-1.00,-1.32) -- (1.00,-1.32) node[right] {$y_1$};
    \foreach \x/\sign in {-.57/-,.57/{}} {
      \draw[thin] (\x,-1.25) -- (\x,-1.39) node[below] {$\sign\delta/2$};
    }
  \end{scope}
  \draw[refarrow] (5.00,0) -- (6.80,0)
       node[midway,above=1pt,font=\footnotesize] {odd}
       node[midway,below=1pt,font=\footnotesize] {reflection};
  \begin{scope}[xshift=9.92cm]
    \foreach \n in {-2,-1,0,1,2}{
      \pgfmathsetmacro{\xc}{\n*\ww}
      \pgfmathsetmacro{\xm}{\xc+(-1)^(\n)*.19}
      \ifodd\n
        \fill[black!3] (\xc-.57,-\hh) rectangle (\xc+.57,\hh);
        \node[font=\footnotesize] at (\xc,.745) {$-Z(y)$};
      \else
        \fill[black!10] (\xc-.57,-\hh) rectangle (\xc+.57,\hh);
        \node[font=\footnotesize] at (\xc,.745) {$Z(y)$};
      \fi
      \node[markpt] (im\n) at (\xm,.30) {};
      \node[font=\footnotesize] at (\xc,-.655) {$\ifnum\n=0 n=\fi\n$};
    }
    \foreach \x in {-2.85,-1.71,1.71,2.85}
      \draw[aux] (\x,-\hh) -- (\x,\hh);
    \draw[face] (-.57,-\hh) -- (-.57,\hh) (.57,-\hh) -- (.57,\hh);
    \foreach \n/\m/\bend in {0/1/-49,1/2/-49,0/-1/49,-1/-2/49}
      \draw[refarrow] (im\n) to[bend left=\bend] (im\m);
    \draw[thin,->] (-2.85,-1.32) -- (2.97,-1.32) node[right] {$y_1$};
    \foreach \x/\sign in {-.57/-,.57/{}} {
      \draw[thin] (\x,-1.25) -- (\x,-1.39) node[below] {$\sign\delta/2$};
    }
  \end{scope}
\end{tikzpicture}
\caption{Flattening and odd reflection. For $y=\Phi^{-1}(x)$ the reflected value at $\Psi_n y=(n\delta+(-1)^ny_1,y')$ is $(-1)^n Z(y)$.}
\lb{fig:neck-reflection}
\end{figure}
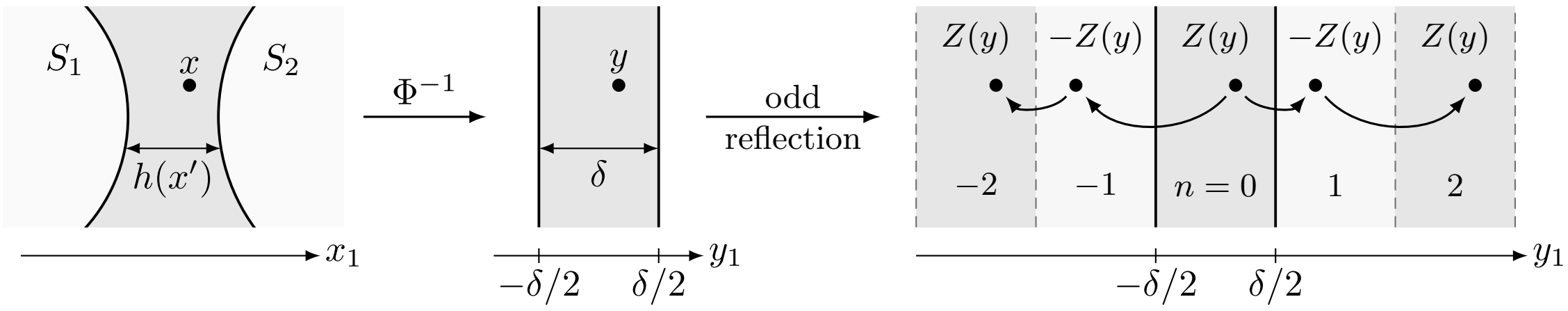

\begin{lemma}[Dirichlet lift]\lb{lem:dir}
{{Write $G_r(x'_0)$ for the gap over $B'_r(x'_0)$ and $G_r=G_r(0)$. For small $a>0$ let $v\in H^1(G_a)$ vanish on both faces, with $\|v\|_{L^\infty(G_a)}\le M$. Assume in $G_a$ that}
\[
\begin{cases}
 \Delta v=\Div\bm f,\quad\|\bm f\|_{C^\gamma(\overline G_a)}\le M,&m=1,\\
 \Delta v=f,\quad\|f\|_{C^{m-2,\gamma}(\overline G_a)}\le M,&m\ge2.
\end{cases}
\]
Then, with $C_m$ depending only on $m,\gamma,a$ and the radii,}
\be\lb{dirichlet}
\sum_{j=1}^{m}\|D^jv\|_{L^\infty(G_{a/2})}+[D^mv]_{C^\gamma(\overline G_{a/2})}\le C_mM.
\ee
\end{lemma}

\begin{proof}
It suffices to treat small gaps. Take $\widetilde P=0$ for $m=1$. For $m\ge2$ cancel the source jet without changing either trace by choosing
\[
\widetilde P=d_1d_2P,\qquad \deg P\le m-2,\qquad D^\beta(f-\Delta \widetilde P)(0)=0\quad(|\beta|\le m-2).
\]
{At contact $d_1d_2=-x_1^2+O(|x|^3)$. Order monomials by degree, then by the power $l$ of $x_1$. The map sending $P$ to the Taylor polynomial of $\Delta(d_1d_2P)$ at zero through degree $m-2$ is triangular with diagonal $-(l+1)(l+2)$ since $-x_1^2\Delta'$ raises $l$ by two. By continuity its inverse stays bounded for small $\varepsilon$, giving coefficients $O_m(M)$.

Set $U=v-\widetilde P$ and take $\sqrt\varepsilon\le r\le r_0<a/2$. Integrating from zero along the mid-surface and then vertically, a distance $O(r)$, gives
\[
 r\|\bm f-\bm f(0)\|_{C_r^\gamma(\overline{G_r})}\le CMr^{1+\gamma}\;(m=1),\qquad
 r^2\|f-\Delta \widetilde P\|_{C_r^{m-2,\gamma}(\overline{G_r})}\le C_mMr^{m+\gamma}\;(m\ge2).
\]
Convolving the zero extensions of the residuals with $-\nabla\Gamma$ or $-\Gamma$, respectively, gives a potential $N$ with $\Delta N=\Delta U$ in $G_r$. Since the kernels have $L^1(B_{Cr})$ norms $O(r)$ and $O(r^2)$, $\|N\|_{L^\infty(G_r)}\le C_mMr^{m+\gamma}$.

Choose $C_{\rm g}$ with $|x_1|\le C_{\rm g}r^2$ in $G_r$. For $|x'_0|\le r/2$ the harmonic polynomial $\psi=4r^{-2}(|x'-x'_0|^2+2C_{\rm g}^2r^4-2x_1^2)$ is nonnegative and at least one on $|x'|=r$. As $U$ vanishes on both faces, $|U-N|\le \|U\|_{L^\infty(G_r)}\psi+\|N\|_{L^\infty(G_r)}$ by comparison. Take $x'_0=x'$ to get
\[
 \|U\|_{L^\infty(G_{r/2})}\le 8C_{\rm g}^2 r^2 \|U\|_{L^\infty(G_r)}+C_mMr^{m+\gamma}.
\]
Choose $8C_{\rm g}^2r_0^2\,2^{m+\gamma}\le1/2$. Dividing by $(r/2)^{m+\gamma}$ and iterating from $2^jr\in(r_0/2,r_0]$ gives $\|U\|_{L^\infty(G_r)}\le C_mMr^{m+\gamma}$. See~\cite[Theorem~1.1]{LLBY14} for homogeneous systems and~\cite[proof of Proposition~3.2]{BLL15} for a related energy iteration.

Fix $R=\sqrt{\varepsilon+|x'_0|^2}\le r_0/2$. In the chart of Subsection~\ref{sec:neck} take $\delta=R$, $y'_0=0$ and $2t=c_0$, so $\Phi(\mathcal T_{2t})\subset G_{2R}$. For $Z=U\circ\Phi$ the coefficient is $\bA_0$ and the only nonzero datum is
\[
 \begin{cases}
 \bm g=R(\det\bJ_0)\bJ_0^{-1}((\bm f-\bm f(0))\circ\Phi),&m=1,\\
 F=R^2(\det\bJ_0)((f-\Delta \widetilde P)\circ\Phi),&m\ge2.
 \end{cases}
\]
The residual estimates at $2R$ bound the corresponding data norm by $C_mMR^{m+\gamma}$. Since $\|Z\|_{L^\infty(\mathcal T_{2t})}\le \|U\|_{L^\infty(G_{2R})}$, the strip estimate gives on $G_{tR}(x'_0)=\Phi(\mathcal T_t)$, for $1\le j\le m$,
\[
 \|D^jU\|_{L^\infty(G_{tR}(x'_0))}+R^\gamma[D^jU]_{C^\gamma(\overline{G_{tR}(x'_0)})}\le C_mMR^{m+\gamma-j}.
\]
For $x,y$ of scales at most $r_0/2$, center the patch at the point of larger scale $R$. If $|x-y|<tR$ use the patch estimate. Otherwise $|D^mU(x)-D^mU(y)|\le C_mMR^\gamma\le C_m' M|x-y|^\gamma$. The same $\widetilde P$ works on all patches. Standard estimates for $\sqrt{\varepsilon+|x'|^2}>r_0/4$ complete~\eq{dirichlet}.\qedhere}
\end{proof}

\subsection{Prescribed surface means and the harmonic remainder}
Assume $k_{\min}:=\min\{k_1,k_2\}\ge1$ for the rest of this section. Then $L(\lambda_+)\le 1+\log k_{\min}\le k_{\min}$.
Choose a smooth domain $\overline D_1\subset D_*\Subset D$ and write
\[
E(v,w):=\int_{D_*}a_{k_1,k_2}\nabla v\cdot\nabla w,\qquad
E_{\rm in}(v):=\sum_i k_i\int_{\cB_i}|\nabla v|^2.
\]
For prescribed means $\mu=(\mu_1,\mu_2)$ let $Q(\mu)$ minimize $E(v,v)$ over $v\in H^1_0(D_*)$ with $\langle v\rangle_{S_i}=\mu_i$. Disjoint cutoffs realize the means at fixed gap. The unique minimizer $Q$ satisfies $E(Q,w)=0$ for $w\in H^1_0(D_*)$ with both means zero.

\begin{lemma}[The prescribed-mean energy]\lb{lem:means}
Uniformly for $k_i\ge1$,
\[
|\mu|^2\le CE(Q,Q),\qquad
E_{\rm in}(Q)+\big|E(Q,Q)-4\pi r_1r_2 L(\lambda_+)\,(\mu_1-\mu_2)^2\big|\le C|\mu|^2.
\]
For the minimizer with unit mean difference,
\[
Q_d:={Q\Bigl(\frac12,-\frac12\Bigr)},\qquad E(Q_d,Q_d)\ge cL(\lambda_+),\qquad E_{\rm in}(Q_d)\le C.
\]
\end{lemma}

\begin{proof}
{Normalize $|\mu|=1$. The trace and Poincar\'e inequalities give the first bound since $a_{k_1,k_2}\ge1$. Fix small $R_0$ with $B_{2R_0}\subset D_*$. For $\sqrt\varepsilon\ge R_0/4$, $L(\lambda_+)$ is bounded and disjoint cutoffs constant on the balls with fixed collar widths give $E(Q,Q)\le C$.} Otherwise set the cutoff radius $b=\min\{\max\{\sqrt\varepsilon,k_{\min}^{-1}\},R_0/4\}$ and $A_b=\{x'\in\bR^2:3b<|x'|<R_0\}$. Then $\sqrt\varepsilon\le b\le\lambda_+\le Cb$. Since $h^{-1}-(\varepsilon+\rho^2/(2r_1r_2))^{-1}=O(1)$,
\[
T_b:=\int_{A_b}\frac{\rd x'}h
=4\pi r_1r_2\int_{3b}^{R_0}\frac{\rho\,\rd\rho}{2r_1r_2\varepsilon+\rho^2}+O(1)
=4\pi r_1r_2 L(\lambda_+)+O(1).
\]

{\textit{Upper bound.} Start with $\widetilde Q=\mu_i$ in each ball. If $k_{\min}^{-1}>\sqrt\varepsilon$, change the trace in a ball of conductivity $k_{\min}$ to the other mean on the facing cap $\rho\le2b$, cutting off at $3b$ and depth $b$. The gradient is $O(b^{-1})$ on volume $O(b^3)$. A fixed bump of amplitude $O(b^2)$ on the far side restores the mean, so $E_{\rm in}(\widetilde Q)\le Ck_{\min}(b+b^4)\le C$. Interpolate linearly in $G_{R_0}$ and join to disjoint collar extensions in $R_0<\rho<2R_0$, where separation is uniform. The extensions have bounded energy and zero outer trace. Tangential energy in $G_{R_0}$ is at most}
\[
 C\int_0^{R_0}\frac{\rho^3}{h}\,\rd\rho+{\frac{C}{b^2}}\int_0^{3b}h\rho\,\rd\rho\le C.
\]
{For $\rho<3b$ the vertical energy is $O(1)$. Indeed, $h\ge b^2$ if $b=\sqrt\varepsilon$. Otherwise the traces agree for $\rho\le2b$ and $\int_{2b}^{3b}\rho/h\,\rd\rho\le C$. Over $A_b$ it equals $(\mu_1-\mu_2)^2T_b$, so $E(Q,Q)\le(\mu_1-\mu_2)^2T_b+C$.}

\textit{Lower bound.} On $A_b$ write $\phi_i(x')=Q(\zeta_i(x'),x')$. Since $Q-\mu_i$ has zero mean on $S_i$, the trace embedding $H^1(\cB_i)\hookrightarrow L^4(S_i)$, Poincar\'e's inequality and $h\ge2\rho^2$ give
\[
\|\phi_i-\mu_i\|_{L^4(A_b)}\le C\sqrt{\frac{E_{\rm in}(Q)}{k_{\min}}},\qquad
 \|h^{-1}\|_{L^{4/3}(A_b)}\le Cb^{-1/2}.
\]
Since $k_{\min}b\ge R_0/4$, H\"older's inequality gives
$\left|\int_{A_b}\frac{\phi_i-\mu_i}{h}\,\rd x'\right|\le C\sqrt{E_{\rm in}(Q)}$.
Apply Cauchy--Schwarz on each vertical segment and expand about $\mu_1-\mu_2$ to get
\[
E(Q,Q)\ge E_{\rm in}(Q)+\int_{A_b}\frac{(\phi_1-\phi_2)^2}h\,\rd x'
\ge\frac12 E_{\rm in}(Q)+(\mu_1-\mu_2)^2T_b-C.
\]
The terms $(\mu_1-\mu_2)^2T_b$ cancel, giving $E_{\rm in}(Q)\le C$ and the energy expansion. For bounded $L(\lambda_+)$ use the trace bound for $Q_d$.
\end{proof}

To isolate the difference of surface means, let $W\in H^1_0(D_*)$ be the capacitary potential, equal to one on both balls and harmonic outside them.
\begin{prop}[Potential difference and harmonic remainder]\lb{prop:conductingdecomposition}
Under~\eq{equation}--\eq{data} with $k_i\ge1$, let $P^{\mathrm D}$ solve $k_j\Delta P_j^{\mathrm D}=\Div\bm f_j$ in $D_*\cap\cB_j$, $j=0,1,2$, with zero traces on both spheres and trace $u$ on $\pa D_*$.
For $0<\beta\le\gamma$,
\be\lb{lift}
\|P_0^{\mathrm D}\|_{C^{m,\beta}(\overline{D_1\cap\cB_0})}
 +\sum_i k_i\|P_i^{\mathrm D}\|_{C^{m,\beta}(\overline\cB_i)}\le C_mM_m,\qquad 
 {\max_{0\le j\le2}\|W\|_{C^{m,\beta}(\overline{D_1\cap\cB_j})}}\le C_m.
\ee
Moreover, $|\langle u\rangle_{S_i}|\le C_mM_m$ for $i=1,2$, and
\be\lb{decomposition}
u=P^{\mathrm D}+\frac{\langle u\rangle_{S_1}+\langle u\rangle_{S_2}}{2}W+v,\qquad |\langle u\rangle_{S_1}-\langle u\rangle_{S_2}|+\|v\|_{L^\infty(D_*)}\le\frac{C_mM_m}{L(\lambda_+)},
\ee
where $v\in H^1_0(D_*)$ is continuous and phasewise harmonic with
\be\lb{conductingsource}
J_i[v]=k_i\pa_{\nu_i}v_i-\pa_{\nu_i}v_0,\qquad \|J_i[v]\|_{C^{m-1,\beta}(S_i)}\le C_mM_m.
\ee
\end{prop}

\begin{proof}
Interior estimates give $|u|\le CM_m$ in a fixed collar of $\pa D_*$. Subtract the bounded potential $-\nabla\Gamma*(\mathbf1_{D_*\cap\cB_0}\bm f_0)$ from $P_0^{\mathrm D}$. The maximum principle gives $\|P_0^{\mathrm D}\|_{L^\infty(D_*\cap\cB_0)}\le CM_m$ and $0\le W\le1$. For small gaps apply Lemma~\ref{lem:dir} to $P_0^{\mathrm D}$ and $1-W$ in a fixed $G_a$, taking $f=\Div\bm f_0$ for $m\ge2$. Elsewhere fixed charts meet at most one sphere. Dirichlet estimates for $k_iP_i^{\mathrm D}$ in the balls complete~\eq{lift}.

Since $u_i-P_i^{\mathrm D}$ is harmonic with trace $u$ on $S_i$, the mean value property gives $\langle u\rangle_{S_i}=\langle u_i-P_i^{\mathrm D}\rangle_{\cB_i}$. Thus $|\langle u\rangle_{S_i}|\le C_mM_m$ by~\eq{data} and~\eq{lift}. The remainder $v$ in~\eq{decomposition} belongs to $H^1_0(D_*)$ and is phasewise harmonic. By~\eq{transmission},
\[
J_i[v]=\Bigl(\bm f_i-k_i\nabla P_i^{\mathrm D}-\bm f_0+\nabla P_0^{\mathrm D}+\frac{\langle u\rangle_{S_1}+\langle u\rangle_{S_2}}{2}\nabla W_0\Bigr)\cdot\nu_i.
\]
This proves~\eq{conductingsource}. Since $2\langle v\rangle_{S_1}=-2\langle v\rangle_{S_2}=\langle u\rangle_{S_1}-\langle u\rangle_{S_2}$, the function $v-2\langle v\rangle_{S_1}Q_d$ has zero mean on each sphere. The minimality of $Q_d$ and integration by parts give
\[
(\langle u\rangle_{S_1}-\langle u\rangle_{S_2})E(Q_d,Q_d)=E(v,Q_d)=\sum_i\int_{S_i}J_i[v]Q_d\,\rd S.
\]
By Lemma~\ref{lem:means}, $E(Q_d,Q_d)\ge cL(\lambda_+)$ and $\|Q_d\|_{L^1(S_i)}\le C(1+\sqrt{E_{\rm in}(Q_d)/k_i})\le C$. Hence $|\langle u\rangle_{S_1}-\langle u\rangle_{S_2}|\le C_mM_m/L(\lambda_+)$.

If $v$ has a positive maximum, it is attained at some $x\in S_i$. At $x-s\nu_i(x)$, $0<s<r_i$, the Poisson kernel for normalized surface measure is at least $r_is/(2r_i-s)^2\ge s/(4r_i)$. Thus $v(x)-v_i(x-s\nu_i(x))\ge s(v(x)-\langle v\rangle_{S_i})/(4r_i)$. Dividing by $s$ and letting $s\to0$ gives
\[
 \frac{v(x)-\langle v\rangle_{S_i}}{4r_i}\le\pa_{\nu_i}v_i(x)\le\frac{J_i[v](x)}{k_i},
\]
since $\pa_{\nu_i}v_0(x)\le0$. Lemma~\ref{lem:oneinterface} justifies both traces. Applying the same argument to $-v$ yields $\|v\|_{L^\infty(D_*)}\le\max_i|\langle v\rangle_{S_i}|+C_mM_m/k_{\min}$. Since $L(\lambda_+)\le k_{\min}$, this proves~\eq{decomposition}.
\end{proof}

\subsection{Transverse patches and matrix decay}\lb{sec:conducting-proof}
The factor $k_{\min}^{-1}$ on the flux jumps below preserves the logarithmic gain in~\eq{decomposition}.

\begin{lemma}\lb{lem:hard}
In Subsection~\ref{sec:neck} take $R=|x'_0|$ small and $\varepsilon\le R^2$. Put $\Omega=\Phi(\widetilde\Omega)$, $\Sigma_i=S_i\cap\Omega$ and let $\Omega'\Subset\Omega$ meet both faces with fixed relative aperture and depth. For $m\ge1$, $0<\beta<1$, $c_v\in\bR$ and $v\in H^1_{\rm loc}(\Omega)$ assume
\[
\Delta v_j=0\quad\text{in }\Omega\cap\cB_j,\qquad
 \|v-c_v\|_{L^\infty(\Omega)}\le A,\qquad
 \|J_i[v]\|_{C_R^{m-1,\beta}(\overline{\Sigma_i})}\le M_J.
\]
Here $J_i[v]$ is as in~\eq{conductingsource}. If $k_{\min}R\ge C_+$, then
\be\lb{transverse}
\|v_0-c_v\|_{C_R^{m,\beta}(\overline{\Omega'\cap\cB_0})}\le C_{m,\beta}\Big(\frac{A}{R}+\frac{M_J}{k_{\min}}\Big)
\ee
up to both faces, with $C_+$ depending only on $m,\beta$, the radii and patch factors.
\end{lemma}

\begin{proof}
{Since $R^2\le\varepsilon+|x'_0|^2\le2R^2$, choose the comparable height $R^2$ in Subsection~\ref{sec:neck}, so $\delta=R$. Put $V_\ell=(v_\ell-c_v)\circ\Phi$. In each strip $\Div(\bA_\ell\nabla V_\ell)=0$. On face $i$ the identity $\nabla_y V_\ell=R\bJ_\ell^T(\nabla_x v_\ell)\circ\Phi$ and the common cofactor vector $(\det\bJ_\ell)\bJ_\ell^{-T}\bm e_1=(1,-\nabla'\zeta_i)$ give
\[
 (k_i\bA_i\nabla V_i-\bA_0\nabla V_0)\cdot\bm e_1
 =(-1)^{i-1}R\sqrt{1+|\nabla'\zeta_i|^2}\,J_i[v]\circ\Phi.
\]

{Fix $U\Subset B'_{c_0}$ containing the projection of $\Phi^{-1}(\overline{\Omega'})$ with fixed margin. For $B'_{8t}(y'_0)\subset U$, $t\le1/8$, set}
\[
 \mathcal T_s=I_R\times B'_s(y'_0),\qquad
 \phi_i(y')=V_0((-1)^iR/2,y').
\]}
On either face the gap flux satisfies
\[
 t\|(\bA_0\nabla V_0)\cdot\bm e_1\|_{C_t^{m-1,\beta}(\overline{B'_{4t}(y'_0)})}
 \le C\|V_0\|_{C_t^{m,\beta}(\overline{\mathcal T_{4t}})}.
\]
{Divide the flux identity by $k_i$ and rescale the half-cylinder of radius $4t$ in the ball.
This multiplies the conormal datum by $4t$.
The boundary Schauder estimate gives}
\be\lb{traceh}
\|\phi_i\|_{C_t^{m,\beta}(\overline{B'_{2t}(y'_0)})}\le C_{m,\beta}\Big(A+\frac{\|V_0\|_{C_t^{m,\beta}(\overline{\mathcal T_{4t}})}}{k_i}+\frac{tRM_J}{k_i}\Big).
\ee

{Set $\phi=(\tfrac12+y_1/R)\phi_2+(\tfrac12-y_1/R)\phi_1$. {The weights have scaled H\"older seminorm $(t/R)^\beta\le1+t/R$ and constant scaled normal derivatives $\pm t/R$. Thus}
\[
 \|\phi\|_{C_t^{m,\beta}(\overline{\mathcal T_{2t}})}
 +t\|\bA_0\nabla\phi\|_{C_t^{m-1,\beta}(\overline{\mathcal T_{2t}})}
 \le C\biggl(1+\frac{t}{R}\biggr)\sum_i\|\phi_i\|_{C_t^{m,\beta}(\overline{B'_{2t}(y'_0)})}.
\]
Apply the strip estimate of Subsection~\ref{sec:lifts} to $Z=V_0-\phi$ with $\delta=R$, $\bm g=-\bA_0\nabla\phi$ and $\|Z\|_{L^\infty(\mathcal T_{2t})}\le2A$. {Since $(1+t/R)tR\le C$, adding $\phi$ and using~\eq{traceh} gives}
\[
 \|V_0\|_{C_t^{m,\beta}(\overline{\mathcal T_t})}\le C\bigg[\frac A R+\frac{M_J}{k_{\min}}
+\frac{1}{k_{\min}R}\|V_0\|_{C_t^{m,\beta}(\overline{\mathcal T_{4t}})}\bigg].
\]
{Lemma~\ref{lem:oneinterface} ensures that the supremum of the left side over admissible $(y'_0,t)$ is finite for each fixed gap. It controls the last norm up to a fixed factor, since $(z',t/2)$ is admissible for $z'\in B'_{4t}(y'_0)$. Center at the first projection for pairs within $t/2$ and use suprema otherwise. Taking the supremum, we absorb the last term since $C/(k_{\min}R)\le C/C_+\le1/2$ for $C_+$ large.} A fixed $t$ over $\Omega'$ and the norm equivalence in Subsection~\ref{sec:neck} give~\eq{transverse}.\qedhere}
\end{proof}

\begin{proof}[Proof of Theorem~\ref{thm:general}\textup{(i)}]
Theorem~\ref{thm:maximum} suffices in the balls and for $\rho<C_+\lambda_+$. Elsewhere in the neck $R=\rho\ge C_+\lambda_+$ gives $k_{\min}R\ge C_+$ and $\varepsilon\le R^2$. Applying Lemma~\ref{lem:hard} with $\beta=\gamma$ to the bounds of Proposition~\ref{prop:conductingdecomposition} and using $L(\lambda_+)\le k_{\min}$ gives
\[
 |D^mv_0|\le {\frac{C_mM_m}{R^m}}\left(\frac1{RL(\lambda_+)}+\frac1{k_{\min}}\right)
 \le\frac{C_mM_m}{R^{m+1}L(\lambda_+)}.
\]
Since $\lambda_++\rho\le(1+1/C_+)R$, adding the lifts proves~\eq{upperh} in the neck. For fixed small $d_*>0$ let $K=\{x\in D_1\cap\cB_0:\min_i|x-\bm z_i^*|\ge d_*\}$. Charts of fixed size on $K$ meet at most one sphere. Thus~\eq{current}, interior estimates and~\eq{lift} give $\|u_0\|_{C^{m,\gamma}(\overline K)}\le C_{m,d_*}M_m$.

\textit{Balls away from the poles.} To retain the factor $k_i$ set
\[
F_i=k_i(x-\bm o_i)\cdot\nabla v_i,\qquad
 \Delta F_i=0\quad\text{in }\cB_i,\qquad
 F_i=r_i(\pa_{\nu_i}v_0+{J_i[v]})\quad\text{on }S_i.
\]
{Enlarge $D_1$ inside $D$ and use~\eq{whitney} to apply the first-order matrix estimate near both spheres. Subtracting the lifts by~\eq{lift} and using~\eq{conductingsource} gives}
\[
 |F_i|\le C_mM_m\left(1+\frac{1}{(\lambda_+^2+\rho^2)L(\lambda_+)}\right)\quad\text{on }S_i.
\]
{On the cap $S_i\cap B_{d_*/4}(\bm z_i^*)$ with $d_*$ small, $\rd S\le C\,\rd x'$ and $\int_0^{r_i}\rho/(\lambda_+^2+\rho^2)\,\rd\rho\le CL(\lambda_+)$. On its complement use the matrix estimate away from the poles with distance $d_*/4$. Hence}
\[
\|F_i\|_{L^1(S_i)}\le C_mM_m,\qquad
 \|F_i\|_{C^{m-1,\gamma}(S_i\setminus B_{d_*/4}(\bm z_i^*))}\le C_{m,d_*}M_m.
\]

For $x\in\cB_i$ with $|x-\bm z_i^*|\ge d_*/2$ set $x_t=\bm o_i+t(x-\bm o_i)$. On the cap $|x_t-\zeta|\ge|x-\zeta|/2\ge d_*/8$ as $|x-x_t|\le\dist(x_t,S_i)$. Poisson's formula uses the $L^1$ bound there and suprema elsewhere. Since $F_i(\bm o_i)=0$, interior estimates gain a factor $t$ for $t\le1/2$. Thus
\[
k_i|v_i(x)-v_i(\bm o_i)|=\Big|\int_0^1 F_i(x_t)\,\frac{\rd t}{t}\Big|\le C_{m,d_*}M_m.
\]
Since $k_i\pa_{\nu_i}v_i=F_i/r_i$ on $S_i$, local Neumann and interior estimates together with~\eq{lift} give $k_i|D^mu_i|\le C_{m,d_*}M_m$ at distance $\ge d_*$ from $\bm z_i^*$.
\end{proof}

\section{From oscillation to derivatives at low conductivities}\lb{sec:local}
In Sections~\ref{sec:local}--\ref{sec:soft} let $0<k_i\le1$, $\kappa=k_1+k_2$ and write $\bm g_j=\bm f_j/k_j$ for the normalized vector data, $j=0,1,2$. {We bound derivatives by oscillation at the geometric scale $\sqrt{\varepsilon+|x'_0|^2}$ and at the conductivity scale $\lambda_-=\sqrt\varepsilon+\kappa$.}

\begin{remark}[A limitation of independent incident-field estimates]\lb{rem:independentinc}
{Choose the scalar harmonic data $g_i$ in~\eq{traces} independently. Take} $N\ge2$, $0<\gamma<\alpha$, $\varepsilon=k_1=k_2=N^{-2}$ and $g_i=N^{-\gamma}r_i^{-N}\cP_N^-(\bm y_i)$, $g_j=0$ for $j\ne i$. The bounds before~\eq{kelvin} give $\|D^l g_i\|_{L^\infty(\cB_i)}\le CN^{l-1-\gamma}$ for $l=0,1,2$, hence $\|g_i\|_{C^{1,\gamma}(\overline\cB_i)}\le C$. For $N\le q\le2N$,~\eq{paths} under $\widehat\bP^-_{i,N}$ gives $N\le X_{2q}\le CN$, $\mathcal S_{2q}\le CN^2$ on an event of probability at least $1/8$. There the weight ratio is bounded below by~\eq{harmonic1}, as are both damping factors since $\varepsilon\mathcal S_{2q}+q\kappa\le C$. Thus~\eq{coupling} and~\eq{ratios} give $\|(\mathsf R_{ii}^-)^q\mathsf e_N\|_{\ell^1}\ge c$. At the pole each normalized transverse mode has $\pa_2$ derivative one. Thus by positivity,
\[
 \pa_2 h_i(\bm z_i^*)=N^{-\gamma}\|(I-\mathsf R_{ii}^-)^{-1}\mathsf e_N\|_{\ell^1}
 \ge cN^{1-\gamma},\qquad \lambda_-^{\alpha-1}\le N^{1-\alpha}.
\]
Thus separate $C^{1,\gamma}$ bounds lose at least a factor $N^{\alpha-\gamma}$.
\end{remark}

\subsection{Geometric-scale transmission and replacement errors}\lb{sec:geometric}
For $|x'_0|,R\le2R_0$ small and fixed $0<c_0\le1$ put $B'=B'_{c_0R}(x'_0)$ and \[ \Omega=\Omega_R(x'_0):=\{x:x'\in B',\ \zeta_1(x')-R<x_1<\zeta_2(x')+R\},\quad \Omega^j=\Omega_R^j(x'_0):=\Omega\cap\cB_j. \] We omit the center when $x'_0=0$. The phase volumes are $|\Omega^0|=|B'|\langle h\rangle_{B'}$ and $|\Omega^i|=R|B'|$. Since $\langle|x'|^2\rangle_{B'}=|x'_0|^2+c_0^2R^2/2$, $\langle h\rangle_{B'}$ is comparable to $\varepsilon+|x'_0|^2+R^2$ and to $\sup_{B'}h$. We subtract the same constant in each phase and set
\be\lb{oscillation}
\operatorname{osc}_2(v;\Omega):=\inf_{c\in\bR}\sum_{j=0}^2
\left(\fint_{\Omega^j}|v-c|^2\right)^{1/2}.
\ee
{Since $|\Omega_{tR}^j(x'_0)|\ge ct^4|\Omega_R^j(x'_0)|$ for $0<t\le1$, each root mean square grows by at most $Ct^{-2}$.}
\begin{theorem}[Geometric-scale transmission]\lb{thm:joined}
Let $m\ge1$, $0<\gamma<1$, $C_0\ge1$ and $u\in H^1(\Omega)$ satisfy
\[
\Div(a_{k_1,k_2}\nabla u)=0\quad\text{in }\Omega_R(x'_0),\qquad
 \varepsilon+|x'_0|^2\le R\le C_0\sqrt{\varepsilon+|x'_0|^2},\quad c_0\le\frac c{C_0}.
\]
Then for every $c_u\in\bR$,
\be\lb{joined}
{\max_{0\le j\le2}\|u_j-c_u\|_{C_R^{m,\gamma}(\overline{\Omega_{R/2}^j(x'_0)})}}\le C_m\sum_{j=0}^2\langle|u-c_u|^2\rangle_{\Omega^j}^{1/2}.
\ee
The constant depends only on $m,\gamma,C_0$, the radii and the fixed patch factors.
\end{theorem}

\begin{proof}
By homogeneity assume $\sum_j\langle|u-c_u|^2\rangle_{\Omega^j}^{1/2}\le1$. Fix $0<\tau<1$, allowing constants to depend on $\tau$. With $\Phi$ as in Subsection~\ref{sec:neck}, set $V=(u-c_u)\circ\Phi$, $\widetilde\Omega_t=\Phi^{-1}(\Omega_{tR}(x'_0))$ and $\widetilde\Omega_t^\ell=\widetilde\Omega_t\cap\widetilde\Omega^\ell$ for $0<t\le1$. Put
\[
 \bm j=(j_1,\bm j')=k_\ell\bA_\ell\nabla V\ \text{in phase }\ell,\qquad
 E_y=\int_{\widetilde\Omega_{(1+\tau)/2}}\widetilde a|\nabla V|^2.
\] Use a cutoff equal to one on $\widetilde\Omega_{(1+\tau)/2}$ with uniformly bounded gradient and vertical derivative supported in the balls. {By Caccioppoli and $\det D\Phi\ge cR^3$,
\[
 E_y\le C\sum_{\ell=0}^2 k_\ell\int_{\widetilde\Omega^\ell}|V|^2\,\rd y
 \le \frac C{R^3}\sum_{\ell=0}^2 k_\ell\|u-c_u\|_{L^2(\Omega^\ell)}^2
 \le C(\delta+\kappa),
\]
since $|\Omega^0|\le C\delta R^3$ and $|\Omega^i|\le CR^3$.}
{For $\beta_1=0$ we use Lemma~\ref{lem:layers} only to justify $D^\beta V\in H^1_{\rm loc}(\widetilde\Omega)$. Each term in~\eq{tangential} retains $k_\ell$ in phase $\ell$. Testing with} $\chi^2D^\beta V$ for $|\beta|\ge1$, $\chi\in C_c^\infty(\widetilde\Omega_{(1+\tau)/2})$, gives
\[
 {\int\chi^2\widetilde a|\nabla D^\beta V|^2
 \le C_\beta\int_{\operatorname{supp}\chi}\widetilde a
 \left(|\nabla\chi|^2|D^\beta V|^2+
 \chi^2\sum_{\eta<\beta}|\nabla D^\eta V|^2\right).}
\]
Here $\eta<\beta$ means $\eta\le\beta$, $\eta\ne\beta$. As $D^\beta V$ is a lower-order gradient component, nested cutoffs give inductively on $\widetilde\Omega_\tau$
\be\lb{tangentn}
{\int \widetilde a\big(|\nabla D^\beta V|^2+|D^\beta V|^2\big)\le C_\beta E_y\le C_\beta'(\delta+\kappa)\quad(\beta_1=0,\ |\beta|\ge1).}
\ee
As in Subsection~\ref{sec:lifts}, $I_\delta=(-\delta/2,\delta/2)$. On $\widetilde\Omega_\tau=I_{\delta+2\tau}\times B'_{c_0\tau}$, $\pa_1D^\eta j_1=-\Div_{y'}D^\eta\bm j'$ across both faces for tangential $\eta$. The right side retains the factor $\widetilde a(y_1)$. By~\eq{tangentn} and the energy bound, for tangential $\beta$ with $|\beta|\ge1$,
\[
\int_{\widetilde\Omega_\tau}\Big[\widetilde a\big(|D^\beta V|^2+|\pa_1D^\beta V|^2\big)
+\widetilde a^{-1}\big(|D^\eta j_1|^2+|\pa_1D^\eta j_1|^2\big)\Big]\,\rd y
\le C_{\beta,\eta}E_y.
\]
{{Both fields lie in $H^1(I_{\delta+2\tau};L^2(B'_{c_0\tau}))$ at fixed conductivities. Between $s\in I_\delta$ and a.e.~$t\in I_{\delta+2\tau}$ we have $\widetilde a\ge\widetilde a(t)$, so}}
\[
 \widetilde a(t)\|D^\beta V(s)-D^\beta V(t)\|_{L^2(B'_{c_0\tau})}^2\le (\delta+2\tau)\int_{I_{\delta+2\tau}} \widetilde a\|\pa_1 D^\beta V\|_{L^2(B'_{c_0\tau})}^2\,\rd y_1.
\]
{Integrate in $t$ and use $\delta+\tau\kappa\ge\tau(\delta+\kappa)$.} For $D^\eta j_1$, weighted Cauchy--Schwarz with $\int_{I_{\delta+2\tau}}\widetilde a=\delta+\tau\kappa$ gives a bound $C_\eta\sqrt{(\delta+\tau\kappa)E_y}$ in $W^{1,1}(I_{\delta+2\tau};L^2(B'_{c_0\tau}))$. Thus by embedding,
\be\lb{fluxn}
(\delta+\kappa)\|D^\beta V(s)\|_{L^2(B'_{c_0\tau})}^2+\frac{\sup_{t\in I_{\delta+2\tau}}\|D^\eta j_1(t)\|_{L^2(B'_{c_0\tau})}^2}{\delta+\kappa}\le C_{\beta,\eta} E_y.
\ee
With two more tangential derivatives, Sobolev embedding on $B'_{c_0\tau}$ and $E_y\le C(\delta+\kappa)$ give $|D^\beta V|\le C_\beta$ in the gap and $|D^\eta j_1|\le C_\eta(\delta+\kappa)$ throughout. In the gap
\[
 \pa_1 V=\frac{j_1-\sum_{a=2}^3(\bA_0)_{1a}\pa_aV}{(\bA_0)_{11}},\qquad (\bA_0)_{11}\ge c.
\]
Tangential differentiation and~\eq{normal} through order $m+1$ give the H\"older bound on the convex gap strip. The gradient bound and the mean square control $V$. Take $\tau=3/4$ and use boundary Dirichlet estimates in the balls with these traces and the unweighted averages. Rescaling gives~\eq{joined}.
\end{proof}

For $v\in H^1(\Omega)$ with $\Omega=\Omega_R(x'_0)$, define the energy, face traces and gap average by
\[
E(v;\Omega)=\int_{\Omega}a_{k_1,k_2}|\nabla v|^2,\quad
 \phi_i(x')=v(\zeta_i(x'),x'),\quad
 v_{\rm gap}(x')=\frac1h\int_{\zeta_1}^{\zeta_2}v(x_1,x')\,\rd x_1.
\]
Vertical integration and Cauchy--Schwarz give
\be\lb{averages}
\int_{B'}h|\nabla'v_{\rm gap}|^2\le C\int_{\Omega_R^0(x'_0)}|\nabla v|^2,\quad|\phi_i-v_{\rm gap}|^2\le h\int_{\zeta_1}^{\zeta_2}|\pa_1v|^2,\quad i=1,2.
\ee
Indeed, $|\nabla'\zeta_i|^2\le Ch$ and
\[
 h\nabla'v_{\rm gap}=\int_{\zeta_1}^{\zeta_2}\nabla'v\,\rd x_1+(\phi_2-v_{\rm gap})\nabla'\zeta_2-(\phi_1-v_{\rm gap})\nabla'\zeta_1.
\]
\begin{lemma}[Gap averages and replacement errors]\lb{lem:source}
Let $R\le R_0$, $\varepsilon+|x'_0|^2+R^2\le C_0R$ and $v\in H^1(\Omega)$. For $c=\langle v_{\rm gap}\rangle_{B'}$, or $c=0$ if $v\in H^1_0(\Omega)$, we have
\be\lb{poincare}
{\langle |v_{\rm gap}-c|^2\rangle_{B'}+\langle |v-c|^2\rangle_{\Omega^0}+\sum_i\langle |\phi_i-c|^2\rangle_{B'}}\le C\frac{E(v;\Omega)}{\langle h\rangle_{B'}+\kappa R}.
\ee
If $v\in H^1_0(\Omega)$ solves $\Div(a_{k_1,k_2}\nabla v)=\Div\bm f$, then
\be\lb{remainder}
\begin{gathered}
E(v;\Omega)\le C R^2\Big(\langle h\rangle_{B'}\|\bm g_0\|_{L^\infty(\Omega^0)}^2+R\sum_i k_i\|\bm g_i\|_{L^\infty(\Omega^i)}^2\Big),\\
\sum_{j=0}^2\langle |v|^2\rangle_{\Omega^j}^{1/2}+\sum_i\langle |\phi_i|^2\rangle_{B'}^{1/2}
\le C\Big(\frac{E(v;\Omega)}{\langle h\rangle_{B'}+\kappa R}\Big)^{1/2}+CR\sum_i\|\bm g_i\|_{L^\infty(\Omega^i)}.
\end{gathered}
\ee
Thus the last bound is at most $CR\max_j\|\bm g_j\|_{L^\infty(\Omega^j)}$. {Here $C=C(C_0,c_0,r_1,r_2)$.}
\end{lemma}
\begin{proof}
Since $\langle h\rangle_{B'}\le C(\inf_{B'}h+R^2)$, start with the disk term in~\eq{poincare}. Poincar\'e and~\eq{averages} give $(\inf_{B'}h)\langle |v_{\rm gap}-c|^2\rangle_{B'}\le CE(v;\Omega)$. For $R^2$, since $h\ge2|x'|^2$, it suffices to show
$\int_{B'}|v_{\rm gap}-c|^2\le C\int_{B'}|x'|^2|\nabla'v_{\rm gap}|^2$.
{For $v\in H^1_0(\Omega)$ the average $v_{\rm gap}$ has zero trace on $\pa B'$ by approximation at fixed gap. Integration by parts gives $\int_{B'} v_{\rm gap}^2=-\int_{B'} v_{\rm gap}\,x'\cdot\nabla'v_{\rm gap}$.}

{For the mean, rotate and scale by $x'=c_0R(s+s_0,t)$, where $s_0=|x'_0|/(c_0R)$. For $y'=(s,t)\in B'_1$ and $w(y')=v_{\rm gap}(x')$,~\eq{averages} gives
\[
 \int_{B'_1}\big((s+s_0)^2+t^2\big)|\nabla w|^2\,\rd y'
 =\frac{1}{(c_0R)^2}\int_{B'}|x'|^2|\nabla'v_{\rm gap}|^2\,\rd x'
 \le\frac{C E(v;\Omega)}{(c_0R)^2}.
\]
The weight is at least $1/16$ on the connected Lipschitz set $U'=B'_1\cap(\{s>1/4\}\cup\{|t|>1/4\})$. Set $v_*=w-\langle w\rangle_{U'}$. The field $\bm X=t((0,1)-ty')$ is tangent to $\pa B'_1$, with $|\bm X|\le |t|$ and $\Div\bm X=1-4t^2$. Integration by parts, Young's inequality and Poincar\'e's inequality on $U'$ yield
\[
 \frac34\int_{B'_1}v_*^2
 \le -2\int_{B'_1}v_*\bm X\cdot\nabla w+4\int_{U'}v_*^2
 \le \frac14\int_{B'_1}v_*^2+C\int_{B'_1}\big((s+s_0)^2+t^2\big)|\nabla w|^2.
\]
Minimizing over constants and scaling back proves the weighted inequality uniformly in $s_0$.}

{For the term with $\kappa R$ put $\bar\phi_i=\langle\phi_i\rangle_{B'}$ in the mean case and $\bar\phi_i=0$ for zero boundary values. Scaled trace and Poincar\'e inequalities in $\Omega^i$ in the first case and integration from depth $R$ in the second give $\int_{B'}|\phi_i-\bar\phi_i|^2\le CR\int_{\Omega^i}|\nabla v|^2$. By~\eq{averages} and $\sup_{B'}h\le C\langle h\rangle_{B'}\le CR$,
\[
 \int_{B'}|v_{\rm gap}-c|^2\le\int_{B'}|v_{\rm gap}-\bar\phi_i|^2
 \le CR\bigg(\int_{\Omega^0}|\nabla v|^2+\int_{\Omega^i}|\nabla v|^2\bigg).
\]}
{Multiplying by $k_i/R$ and summing gives $\kappa R\langle |v_{\rm gap}-c|^2\rangle_{B'}\le CE(v;\Omega)$. Since $h\le C\langle h\rangle_{B'}$, the disk bound also controls $\langle |v_{\rm gap}-c|^2\rangle_{\Omega^0}$. Vertical Poincar\'e and~\eq{averages} give
\[
\langle |v-v_{\rm gap}|^2\rangle_{\Omega^0}+\sum_i\langle |\phi_i-v_{\rm gap}|^2\rangle_{B'}\le \frac{C\langle h\rangle_{B'}}{R^2}E(v;\Omega).
\]
Since $\langle h\rangle_{B'}+\kappa R\le CR$, this proves~\eq{poincare}.}

{Testing with $v$ gives $E(v;\Omega)\le\sum_j k_j\int_{\Omega^j}|\bm g_j|^2$, hence the first bound in~\eq{remainder}. Solve $\Delta w_i=\Div\bm g_i$ in $\Omega^i$ with zero boundary values. Energy and Poincar\'e give $\langle |w_i|^2\rangle_{\Omega^i}^{1/2}\le CR\|\bm g_i\|_{L^\infty(\Omega^i)}$. Since $v-w_i$ is harmonic and vanishes off the cap on the boundary,~\eq{poisson} gives $\langle |v-w_i|^2\rangle_{\Omega^i}^{1/2}\le C\langle |\phi_i|^2\rangle_{B'}^{1/2}$. Use~\eq{poincare} with $c=0$ to conclude.\qedhere}
\end{proof}

\subsection{Unweighted estimates at the conductivity scale}
For $\varepsilon+|x'_0|^2\le R^2$, the mean width in~\eq{poincare} is of order $R^2$ and balances $\kappa R$ when $R$ is of order $\kappa$. If $\sqrt\varepsilon\ll\kappa$, Theorem~\ref{thm:joined} cannot reach this scale near the axis. Both $h/R^2$ and $\min_i k_i/\kappa$ may approach zero.
\begin{theorem}[Conductivity-scale transmission]\lb{thm:material}
Let $m\ge1$, $C_0>0$ and $h(x'_0)\le R\le\min\{R_0,C_0\lambda_-\}$. There exists $c_m\in(0,1)$ such that every weak solution $w\in H^1(\Omega_R(x'_0))$ of the homogeneous transmission problem satisfies
\be\lb{material}
R^m\max_{0\le j\le2}\|D^mw_j\|_{L^\infty(\Omega_{c_mR}^j(x'_0))}\le C_m\operatorname{osc}_2(w;\Omega_R(x'_0)).
\ee
Derivatives are taken phasewise up to the interfaces. The constants $c_m,C_m$ depend only on $m,C_0$, the radii and patch factors.
\end{theorem}
\begin{proof}
Constant solutions are immediate. Subtract a minimizing constant in~\eq{oscillation} and normalize $\sum_j\langle |w|^2\rangle_{\Omega^j}^{1/2}=1$. Fix $C_1\ge\max\{1,2C_0,4/c_0\}$. For $R\le C_1\sqrt{\varepsilon+|x'_0|^2}$ use Theorem~\ref{thm:joined} with $C_1$ in place of $C_0$, aperture $\min\{c_0,c/C_1\}$ and exponent $1/2$. Indeed $\varepsilon+|x'_0|^2\le h(x'_0)\le R$ and the phase volumes change by bounded factors. Otherwise
$|x'_0|,\sqrt\varepsilon<R/C_1$ and $R\le C_0(\sqrt\varepsilon+\kappa)\le R/2+C_0\kappa$.
{Thus $R/\kappa\le2C_0$. We use Lemma~\ref{lem:oneinterface} at fixed gap only to justify differentiation up to the faces.}

\smallskip\textit{Potential and normal current.}
In the gap use coordinates $(y',\xi)$ with $y'\in B'_{c_0}$ and $\xi\in I=(-1/2,1/2)$. Set
\[
x'=x'_0+Ry',\quad x_1=\mathfrak m(x')+\xi h(x'),\quad \widetilde h(y')=\frac{h(x')}{R^2},\quad R\bm b=\nabla'(\mathfrak m+\xi h)(x').
\]
{Define the potential, scaled normal current and weighted gradient by}
\[
U=w_0(x),\quad J=\frac R\kappa(\pa_{x_1}w_0-R\bm b\cdot\nabla'w_0),\quad
\bm Y=(\bm Y_{\rm tan},Y_{\rm nor})^{\mathsf T}=R\sqrt{\frac R\kappa}\, \widetilde h(\nabla'w_0,\pa_{x_1}w_0)^{\mathsf T}.
\]
Since $\nabla_{y'}=R\nabla'+R^2\bm b\,\pa_{x_1}$, $\pa_\xi=R^2 \widetilde h\pa_{x_1}$ and $\pa_\xi\bm b=\nabla_{y'} \widetilde h$, the mixed derivatives and slope terms in $\pa_\xi J+\sqrt{R/\kappa}\,\Div_{y'}\bm Y_{\rm tan}$ cancel, leaving $(R^3\widetilde h/\kappa)\Delta w_0=0$. Thus
\be\lb{currents}
\pa_\xi U=\sqrt{R\kappa}\,Y_{\rm nor},\qquad \pa_\xi J=-\sqrt{\frac R\kappa}\,\Div_{y'}\bm Y_{\rm tan}.
\ee
For $\bm F=(\sqrt{R/\kappa}\,\nabla_{y'} U,\sqrt{R\kappa}\,J)^{\mathsf T}$ the chain rule gives
\be\lb{coefficients}
\bm Y=B\bm F,\qquad B:=\widetilde h\begin{pmatrix}\bI&R\bm b\\-R\bm b^{\mathsf T}&1\end{pmatrix}^{-1},\qquad
\bm F\cdot B\bm F\ge c\widetilde h|\bm F|^2.
\ee
The matrix being inverted has symmetric part $\bI$ and bounded norm, proving coercivity. Since $|x'_0|+\sqrt\varepsilon\le2R/C_1$, $\widetilde h,\bm b$ are uniformly smooth. Using $|\nabla'h|\le C\sqrt h$ gives
\[
0<\widetilde h\le C,\quad |\nabla_{y'} \widetilde h|\le C\sqrt{\widetilde h},\quad
|B|\le C\widetilde h,\quad |D_{y'}B|\le C\sqrt{\widetilde h},\quad |D_{y'}^lB|\le C_l\ (l\ge2).
\]

{In ball $i$ set $s=(x_1-\zeta_i(x'))/R$, $v_i(y',s)=w_i(x)$ and $\widehat k_i=k_i/\kappa$. Then
\[
 \Div_{y',s}(\bG_i\nabla v_i)=0,\qquad
\bG_i=\begin{pmatrix}\bI&-\nabla'\zeta_i\\-(\nabla'\zeta_i)^{\mathsf T}&1+|\nabla'\zeta_i|^2\end{pmatrix}.
\]
These matrices are uniformly elliptic and smooth. Write $U(\xi)=U(\cdot,\xi)$ and similarly for $J,\bm F,\bm Y$. At $\xi_i=(-1)^i/2$, $R\bm b=\nabla'\zeta_i$. With $\bm e_s$ the unit vector in the $s$-direction, put $\cN_i v_i=(-1)^{i-1}(\bG_i\nabla_{y',s}v_i)\cdot\bm e_s$ at $s=0$. Transmission gives
\[
 U(\xi_i)=v_i(\cdot,0),\qquad
 J(\xi_i)=(-1)^{i-1}\widehat k_i\cN_i v_i,\qquad
 \cN_i v_i=(-1)^{i-1}R(\pa_{x_1}w_i-\nabla'\zeta_i\cdot\nabla'w_i).
\]

\smallskip\textit{Lateral boundary estimates.}
Set $\mathcal C_0=B'_{c_0/2}\times I$, $\mathcal C_i=B'_{c_0/2}\times\{0<(-1)^is<1/2\}$. On $|y'|=c_0/2$ put $z'=x'_0+Ry'$. Since $|z'|\ge c_0R/4$, $cR^2\le\varepsilon+|z'|^2\le CR^2$. For small $R$ take $r$ a fixed small multiple of $R$ with $\varepsilon+|z'|^2\le r\le\sqrt{\varepsilon+|z'|^2}$. {Apply Theorem~\ref{thm:joined} on $\Omega_r(z')\subset\Omega$ with small fixed aperture. Both patches have phase volumes of orders $R^4,R^3,R^3$, so the averages stay bounded.}

{In this chart $\widetilde y'=(x'-z')/r$, $\widetilde y_1=(\varepsilon+|z'|^2)\xi/r$, so $D_{y'}=(R/r)D_{\widetilde y'}$ at fixed $\xi$. Since $j_1=r(\pa_{x_1}w_0-R\bm b\cdot\nabla'w_0)=(r\kappa/R)J$,~\eq{fluxn} through order $q+2$ and Sobolev embedding in $\widetilde y'$ give}
\[
 |D_{y'}^q J|\le C_q\Bigl(\frac Rr\Bigr)^q\frac{R}{r\kappa}\biggl(\frac{\varepsilon+|z'|^2}{r}+\kappa\biggr)
 \le C'_q\biggl(1+\frac{R}{\kappa}\biggr)\le C''_q.
\]
For every $q\ge0$, these patches also control $D_{y'}^qU$ and $D_{y',s}^qv_i$ near the rims. Interior estimates cover the remaining sides and bottoms of $\mathcal C_i$. Thus~\eq{coefficients} and $R/\kappa\le2C_0$, $R\kappa\le2R$ give $|D_{y'}^q\bm F|+|D_{y'}^q\bm Y|\le C_q$ on $\pa B'_{c_0/2}\times I$.}

\smallskip\textit{Tangential energy.}
Write $D^\mu=D_{y'}^\mu$. For $q\ge0$ define the weighted energy
\[
E_q:=\sum_{|\mu|\le q}\int_{\mathcal C_0}\widetilde h|D^\mu\bm F|^2+\sum_i\widehat k_i\|v_i\|_{H^{q+1}(\mathcal C_i)}^2.
\]
{For $q\ge1$ we bound $E_q$ together with the unweighted norm of $\bm F$ through tangential order $q-1$. Applying $D^\mu$ to~\eq{currents} with $|\mu|=q\ge0$ gives}
\[
\pa_\xi(D^\mu J\,D^\mu U)+\sqrt{\frac R\kappa}\,\Div_{y'}(D^\mu U\,D^\mu \bm Y_{\rm tan})=D^\mu \bm F\cdot D^\mu(B\bm F).
\]
At $\xi_i$ the outward sign is $(-1)^i$, giving the face term
\[
 (-1)^iD^\mu J(\xi_i)D^\mu U(\xi_i)
 =-\widehat k_iD^\mu(\cN_i v_i)D^\mu v_i|_{s=0} .
\]
Test $\Div D^\mu(\bG_i\nabla v_i)=0$ with $\widehat k_iD^\mu v_i$ on $\mathcal C_i$. The face terms cancel before expanding either product. The lateral and bottom bounds give
\[
\int_{\mathcal C_0}D^\mu \bm F\cdot D^\mu(B\bm F)
+\sum_i\widehat k_i\int_{\mathcal C_i}\nabla D^\mu v_i\cdot D^\mu(\bG_i\nabla v_i)=O_q(1).
\]
For $q=0$ the left side equals $E(w;\Omega_{R/2}(x'_0))/(R\kappa)$, since $\bm F\cdot\bm Y=(R^3/\kappa)\widetilde h|\nabla_x w_0|^2$ and the Jacobians are $R^4\widetilde h$ and $R^3$. Also $\|v_i\|_{L^2(\mathcal C_i)}^2\le R^{-3}\int_{\Omega^i}|w_i|^2\le C$ by~\eq{oscillation}. Thus~\eq{coefficients} and ball ellipticity give $E_0\le C$.

{For $q\ge1$ solve for $\pa_s^2v_i$ as in~\eq{normal} and differentiate $q-1$ times. Every term of order $q+1$ on the right has fewer normal indices. Induction on their number gives}
\[
 \sum_i\widehat k_i\|v_i\|_{H^{q+1}(\mathcal C_i)}^2
 \le C_q\bigg(E_{q-1}+\sum_i\widehat k_i\sum_{|\mu|=q}
 \|\nabla D^\mu v_i\|_{L^2(\mathcal C_i)}^2\bigg).
\]
{The commutator $D^\mu(\bG_i\nabla v_i)-\bG_i\nabla D^\mu v_i$ contains at most $q$ derivatives of $v_i$. Young's inequality with respect to $\widehat k_i\,\rd y'\,\rd s$ bounds its contribution by $\eta E_q+C_{q,\eta}E_{q-1}$.}

In the gap, one derivative on $B$ leaves a factor $\sqrt{\widetilde h}$. Thus for $\beta\le\mu$ with $|\beta|=1$,
\[
\left|\int_{\mathcal C_0}D^\mu \bm F\cdot(D^\beta B)D^{\mu-\beta}\bm F\right|
\le\eta E_q+C_{q,\eta}\|\bm F\|_{L^2(I;H^{q-1}(B'_{c_0/2}))}^2.
\]
{For $\beta\le\mu$, $|\beta|\ge2$, write $D^\mu=\pa_{y_a}D^{\widehat\mu}$, $a\in\{2,3\}$, $|\widehat\mu|=q-1$, and integrate by parts to get}
\[
 \int_{\mathcal C_0}D^\mu \bm F\cdot(D^\beta B)D^{\mu-\beta}\bm F
 =-\int_{\mathcal C_0}D^{\widehat\mu}\bm F\cdot
 \pa_{y_a}\big((D^\beta B)D^{\mu-\beta}\bm F\big)+O_q(1).
\]
{The boundary term is bounded. Both factors $\bm F$ now have at most $q-1$ derivatives. Summing over $|\mu|=q$, using the ball estimate and absorbing $\eta E_q$ for small $\eta$ gives}
\be\lb{energym}
E_q\le C_q\Big(1+E_{q-1}+\|\bm F\|_{L^2(I;H^{q-1}(B'_{c_0/2}))}^2\Big).
\ee

\smallskip\textit{Removing the weight.}
{{Start with $E_0\le C$. For $1\le q\le m+2$ assume that $E_{q-1}$ and, when $q\ge2$, $\|\bm F\|_{L^2(I;H^{q-2}(B'_{c_0/2}))}$ are bounded. The norm of order $q-1$ in~\eq{energym} is still unknown.} Take $j$ with $\widehat k_j\ge1/2$, so $\|v_j\|_{H^{l+1}(\mathcal C_j)}^2\le2E_l$ for $l=q-1,q$. Apply $|g(0)|^2\le C\|g\|_{L^2(0,1/2)}\|g\|_{H^1(0,1/2)}$ along $s=(-1)^jt$ to all derivatives of $v_j$ through order $q$, including those in $D^\mu(\cN_jv_j)$ for $|\mu|<q$. Transmission and Cauchy--Schwarz in $y'$ give
\be\lb{tracesm}
 \|U(\xi_j)\|_{H^q(B'_{c_0/2})}^2+\|J(\xi_j)\|_{H^{q-1}(B'_{c_0/2})}^2
 \le C_q\|v_j\|_{H^q(\mathcal C_j)}\|v_j\|_{H^{q+1}(\mathcal C_j)}
 \le C'_q\sqrt{E_{q-1}E_q}.
\ee
Since $R/\kappa\le2C_0$ and $R\kappa\le2R$, we obtain $\|\bm F(\xi_j)\|_{H^{q-1}(B'_{c_0/2})}^2\le C_q\sqrt{E_q}$.

In $D^\mu(B\bm F)$, $|\mu|\le q$, terms with at most one derivative on $B$ are controlled in $L^2(\mathcal C_0)$ by $C_q\sqrt{E_q}$ since $|B|^2+|D_{y'}B|^2\le C\widetilde h$. {This suffices for $q=1$. For $q\ge2$ the unweighted bound through order $q-2$ controls all remaining terms. Thus}
\[
 \|\bm Y\|_{L^2(I;H^q(B'_{c_0/2}))}^2\le C_q(E_q+1).
\]
{In $\pa_\xi\bm F$ both equations in~\eq{currents} yield the factor $\sqrt{R/\kappa}\sqrt{R\kappa}=R$. Hence}
\[
 \pa_\xi\bm F
=R\binom{\nabla_{y'}Y_{\rm nor}}{-\Div_{y'}\bm Y_{\rm tan}}.
\]
Integrate from $\xi_j$. In $H^{q-1}(B'_{c_0/2})$ the squared increment is at most $C_qR^2\|\bm Y\|_{L^2(I;H^q(B'_{c_0/2}))}^2$ by Cauchy--Schwarz. Together with~\eq{tracesm} this gives
\be\lb{fluxm}
 \|\bm F\|_{L^2(I;H^{q-1}(B'_{c_0/2}))}^2
 \le C_q\big(\sqrt{E_q}+R^2(E_q+1)\big).
\ee
By~\eq{energym},~\eq{fluxm} and Young's inequality, $E_q\le C_q(1+\sqrt{E_q}+R^2E_q)\le C'_q+(\tfrac14+C_qR^2)E_q$.
Choose $R_*$ so the lateral bounds hold and $C_qR_*^2\le1/4$ for $1\le q\le m+2$. For $R\le R_*$ we obtain $E_q\le2C'_q$ and then the unweighted bound by~\eq{fluxm}. This closes the induction independently of $\inf\widetilde h$ and $\min_i\widehat k_i$.

{We recover $U,J$ without dividing by the scale factors in $\bm F$. For $1\le q\le m+2$ the system~\eq{currents} bounds} $\|\pa_\xi U\|_{L^2(I;H^q(B'_{c_0/2}))}$ and $\|\pa_\xi J\|_{L^2(I;H^{q-1}(B'_{c_0/2}))}$ by $C_m$ since $R/\kappa\le2C_0$ and $R\kappa\le2R$. Integration from $\xi_j$ and~\eq{tracesm} give
\be\lb{induction}
 E_q+\|\bm F\|_{L^2(I;H^{q-1}(B'_{c_0/2}))}^2+\|U\|_{H^1(I;H^q(B'_{c_0/2}))}^2+\|J\|_{H^1(I;H^{q-1}(B'_{c_0/2}))}^2\le C_m.
\ee
For $q=m+2$, Sobolev embedding first in $\xi$ and then in $y'\in\bR^2$ gives
\[
 \sup_{\xi\in\overline I}\big(\|U(\xi)\|_{C^{m,1/2}(\overline{B'_{c_0/2}})}
 +\|J(\xi)\|_{C^{m-1,1/2}(\overline{B'_{c_0/2}})}\big)\le C_m.
\]

\textit{Normal derivatives.} Fix $\xi$ and write the gap potential as $\widetilde w_0(y',t)=w_0(x)$ in the coordinates $x'=x'_0+Ry'$, $t=(x_1-\mathfrak m(x')-\xi h(x'))/R$. Then
\[
 \widetilde w_0(y',0)=U(y',\xi),\qquad
 \pa_t \widetilde w_0(y',0)=R\pa_{x_1}w_0=\frac{\kappa J+{R\bm b}\cdot\nabla_{y'}U}{1+R^2{|\bm b|}^2}.
\]
Here $\kappa\le2$. The transformed coefficients are independent of $t$, so for $2\le l\le m$,
\[
 (1+R^2{|\bm b|}^2)\pa_t^l \widetilde w_0
 =2{R\bm b}\cdot\nabla_{y'}\pa_t^{l-1}\widetilde w_0-\Delta_{y'}\pa_t^{l-2}\widetilde w_0+R({\Div_{y'}\bm b})\pa_t^{l-1}\widetilde w_0.
\]
Thus $\|\pa_t^l \widetilde w_0(\cdot,0)\|_{C^{m-l,1/2}(\overline{B'_{c_0/2}})}\le C_m$, first by the traces for $l=0,1$, then by induction since $\pa_t^a\widetilde w_0$ carries at most $l-a$ tangential derivatives. Neither $R\pa_{x_1}=\pa_t$ nor $R\nabla'=\nabla_{y'}-R\bm b\pa_t$ involves division by $\widetilde h$.

In each ball $\bG_i$ is independent of $k_i$. The boundary Schauder estimate with trace $U(\xi_i)$ gives on $\mathcal C_i'=B'_{c_0/4}\times\{0<(-1)^i s<1/4\}$
\[
 \|v_i\|_{C^{m,1/2}(\overline{\mathcal C_i'})}
 \le C_m\big(\|v_i\|_{L^2(\mathcal C_i)}+\|U(\xi_i)\|_{C^{m,1/2}(\overline{B'_{c_0/2}})}\big)\le C_m'.
\]
{The normalization bounds $\|v_i\|_{L^2(\mathcal C_i)}$ independently of $k_i$, proving~\eq{material} for $R\le R_*$.}

Fix $0<\zeta<1$ with $\zeta R_0\le R_*$. For $R>R_*$ and $h(x'_0)\le\zeta R$ use the estimate at $\zeta R$ with $\operatorname{osc}_2(w;\Omega_{\zeta R}(x'_0))\le C\zeta^{-2}\operatorname{osc}_2(w;\Omega)$. Otherwise, if $h(x'_0)>\zeta R$, then $h\ge\zeta R/2$ on a patch of radius $c_\zeta R$, so interior estimates,~\eq{current} and volume comparison suffice.\qedhere}
\end{proof}

\subsection{Polynomial cancellation of the divergence data}
One correction suffices at all scales. For $|x'_0|\le2R_0$ set $z_0=(\mathfrak m(x'_0),x'_0)$ and $z_i=(\zeta_i(x'_0),x'_0)$, $i=1,2$.

\begin{lemma}[A fixed transmission correction]\lb{lem:jets}
Let $N\ge0$ be an integer, $0<\gamma<1$ and $0<R\le1$. If $N\ge1$, assume $\max\{\sqrt\varepsilon,|x'_0|\}\le R$. On a neighborhood $U$ of $[z_1,z_2]$ suppose
\[
\sum_{j=0}^2\|\bm g_j\|_{C_R^{N,\gamma}(\overline{U\cap\cB_j})}\le M.
\] There exist a continuous piecewise polynomial $P$ and divergence-free polynomials $\bm q_j$ tangent to $\pa\cB_j$ such that, for $0\le j\le2$,
$\widehat{\bm g}_j:=\bm g_j-\nabla P_j-\bm q_j$ vanishes through order $N$ at $z_j$.
If $\Omega_r(x'_0)\subset U$ and $h(x'_0)\le r\le\min\{R,R_0\}$, then $|D^lP_j|\le C_NMR^{1-l}$ for $1\le l\le N+1$ and
\[
\sum_{j=0}^2\|\widehat{\bm g}_j\|_{C_r^{N,\gamma}(\overline{\Omega_r^j(x'_0)})}\le C_N M\Bigl(\frac rR\Bigr)^{N+\gamma}.
\]
For $N=0$ we may take $P$ piecewise quadratic with $|D^2P_j|+|\nabla\bm q_j|\le CM$. The constants depend only on $N,\gamma$ and the geometry.
\end{lemma}
\begin{proof}
Since $\Div(\sum_j k_j\mathbf1_{\cB_j}\bm q_j)=0$ by tangency and zero divergence, $u-P$ has data $k_j\widehat{\bm g}_j$ in~\eq{equation}. {For $N=0$ write $\bm g_i(z_i)-\bm g_0(z_0)=g_i^{\rm nor}\nu_i(z_i)+\bm g_i^{\rm tan}$ with $\bm g_i^{\rm tan}\perp\nu_i(z_i)$. Set}
\[
P_0={\bm g_0(z_0)}\cdot(x-z_0),\quad P_i=P_0+g_i^{\rm nor}d_i,\quad \bm q_0=0,\quad
\bm q_i={\frac{(\nu_i(z_i)\times\bm g_i^{\rm tan})\times(x-\bm o_i)}{r_i}}.
\]
Then $\bm q_i$ is a rotation field with $\bm q_i(z_i)=\bm g_i^{\rm tan}$. Subtracting the values at $z_j$ bounds the residual norm by $CM((r/R)^\gamma+r)\le C'M(r/R)^\gamma$.

{\textit{Polynomial decomposition.} Let $\bm G=(G_1,\bm G')$ be homogeneous of degree $l$. For any homogeneous trace $\pi_0(y')$ of degree $l+1$, there is a homogeneous $\pi$ of degree $l+1$ with $\Delta\pi=\Div\bm G$, $\pi=\pi_0$ and $\pa_1\pi=G_1$ on $y_1=0$. Indeed, $\pa_1^2\pi=\Div\bm G-\Delta'\pi$ determines the higher coefficients in $y_1$ recursively. Since $\bm v:=\bm G-\nabla\pi$ is solenoidal with $v_1(0,y')=0$,}
\[
\bm G=\nabla\pi+\operatorname{curl}\bm A,\qquad
\bm A(y)=\int_0^{y_1}(0,v_3,-v_2)(s,y')\,\rd s.
\]
Thus $y_1$ divides $\bm A$, and $y_1^2$ divides it if $\bm G'=\nabla'\pi_0$ on the plane.

\textit{The matrix jet.} Let $N\ge1$, $y=x/R$, $\tau=\varepsilon/R^2$ and $d_{i,R}(y)=d_i(Ry)/R$. Write $P_j(x)=R\widetilde P_j(y)$, $\bm q_j(x)=\widetilde{\bm q}_j(y)$. The Taylor coefficients of $\bm g_j(R\,\cdot)$ at $z_j/R$ through degree $N$ are bounded by $M$.
For polynomials $\widetilde P_0,\bm a,\psi$ of degree at most $N+1$ set
\[
\widetilde{\bm q}_0=\operatorname{curl}(d_{1,R}d_{2,R}\bm a)+\bm Q_R[\psi],\qquad
\bm Q_R[\psi]=\frac1{2R}\operatorname{curl}\big(\psi(d_{1,R}\nabla d_{2,R}-d_{2,R}\nabla d_{1,R})\big).
\]
{Both curls are tangent since their potentials have zero tangential trace. Let $T$ send the monomial coefficients of the triple to the Taylor coefficients of $\nabla\widetilde P_0+\widetilde{\bm q}_0$ through order $N$ at $z_0/R$.} {If $d_{1,R}d_{2,R}\ne0$ there, decompose the target degree by degree about $z_0/R$ as $\nabla\pi+\operatorname{curl}\bm A$. Take $(\widetilde P_0,\psi)=(\pi,0)$ and truncate $\bm A/(d_{1,R}d_{2,R})$ at degree $N+1$ to obtain $\bm a$. This proves surjectivity without estimating the quotient.}

Since $d_{i,R}=(-1)^{i-1}y_1+R(\tau/2+|y-(-1)^iR\tau\bm e_1/2|^2/(2r_i))$, the numerator in $\bm Q_R$ is divisible by $R$. At $R=0$ we have $d_{1,0}d_{2,0}=-y_1^2$ and, since $r_1+r_2=1$,
\[
\bm Q_0[\psi]=\bm Q[\psi]-\frac{\tau}{2}\operatorname{curl}(\psi\bm e_1),\qquad
\bm Q[\psi]=\frac1{2r_1r_2}\operatorname{curl}\Big(\psi\Big(y_1y-\frac{|y|^2}{2}\bm e_1\Big)\Big).
\]
For homogeneous $\psi(y')$ of degree $n$, $\bm Q[\psi]$ has degree $n+1$. Direct differentiation gives
\be\lb{jets}
(\bm e_1\cdot\operatorname{curl}\bm Q[\psi])|_{y_1=0}=\frac{1}{r_1r_2}\biggl[\Bigl(2+\frac{3n}{2}\Bigr)\psi+\frac{|y'|^2}{4}\Delta'\psi\biggr].
\ee
On angular mode $s$, $|s|\le n$, the multiplier of $|y'|^2\Delta'$ is $n^2-s^2\ge0$. Given $\bm G$ homogeneous of degree $l\ge1$, solve~\eq{jets} for $\psi$ of degree $l-1$ with left side $\bm e_1\cdot\operatorname{curl}\bm G$ on the plane. Then $\bm H=(\bm G-\bm Q[\psi])'(0,y')$ is curl-free, so $\pi_0=y'\cdot\bm H/(l+1)$ satisfies $\nabla'\pi_0=\bm H$. Decomposing $\bm G-\bm Q[\psi]$ gives
{$\bm G=\nabla\pi+\operatorname{curl}(y_1^2\bm a_l)+\bm Q[\psi]$ with $\bm a_l$ homogeneous of degree $l-1$. At $R=0$ the triple $(\pi,-\bm a_l,\psi)$ adds only $-(\tau/2)\operatorname{curl}(\psi\bm e_1)$ of degree $l-2$ (zero for $l=1$). Since constants are gradients, descending in degree gives all polynomials of degree $\le N$, hence all $N$-jets at any center.}

{For $R>0$, $d_{1,R}d_{2,R}$ vanishes at $z_0/R$ only if $\tau=0$ and $x'_0=0$. Then $\bm Q_R=\bm Q$ and $d_{1,R}d_{2,R}=-y_1^2+O(|y|^3)$. The error is $O(|y|^{l+1})$, so we proceed in ascending degree.

Since $\tau,|x'_0|/R\le1$, the triples $(R,\tau,x'_0/R)$ have compact closure. There $T$ is continuous by the polynomial extension of $\bm Q_R$ and $z_0/R=(O(R),x'_0/R)$. The cases above give full row rank throughout, so $\lambda_{\min}(TT^{\mathsf T})\ge c_N>0$ and the right inverse $T^{\mathsf T}(TT^{\mathsf T})^{-1}$ has norm at most $c_N^{-1/2}$.}

\textit{The ball jets.}
Start with $(\widetilde P_i,\widetilde{\bm q}_i)=(\widetilde P_0,0)$. At $z_i/R$ take oriented orthonormal coordinates with first coordinate $s$ along $\nu_i(z_i)$. For $l=0,\ldots,N$ decompose degree $l$ of the remaining datum $\bm g_i(R\,\cdot)-\nabla\widetilde P_i-\widetilde{\bm q}_i$ with $\pi_0=0$. In both $\pi$ and $\bm A$ replace one factor $s$ by $d_{i,R}=s+R|y-z_i/R|^2/(2r_i)$. Adding the modified $\pi$ and $\operatorname{curl}\bm A$ preserves continuity and tangency and cancels degree $l$, since the potentials change only at order $l+2$. These finitely many linear operations have bounded coefficients since $|z_i|/R\le C$.
The scaled polynomials have bounded degree and coefficients $O_N(M)$. Since $|x'_0|,r\le R$, the rescaled patches are uniformly bounded. Scaling back gives the bounds on $P$ and $R^{N+\gamma}[D^N\widehat{\bm g}_j]_{C^\gamma(\overline{\Omega_r^j(x'_0)})}\le C_NM$. From $z_j$ follow the mid-surface or face and then a vertical segment, of total length $O(r)$ since $h(x'_0)\le r$. The vanishing jet then gives by integration $r^l|D^l\widehat{\bm g}_j|\le C_NM(r/R)^{N+\gamma}$ for $0\le l\le N$.
\end{proof}

\subsection{Higher-order estimates by homogeneous replacement}\lb{sec:replacements}
Fix $P$ from Lemma~\ref{lem:jets} with $N=m-1$ and $\Omega_{\ell_0}(x'_0)\subset U$. Following Wang~\cite[Section~1]{W06}, for $h(x'_0)\le r\le\ell_0\le\min\{R,R_0\}$ solve
\[
\Div(a_{k_1,k_2}\nabla v_r)=\Div\big(a_{k_1,k_2}\nabla(u-P)\big)\quad\text{in }\Omega_r(x'_0),\qquad
v_r=0\quad\text{on }\pa \Omega_r(x'_0).
\] By tangency the source is $\Div(a_{k_1,k_2}\widehat{\bm g})$ with $\widehat{\bm g}|_{\cB_j}=\widehat{\bm g}_j$. Since $\varepsilon+|x'_0|^2+r^2\le2r$,~\eq{remainder} applies. Cancelling $\langle h\rangle_{B'_{c_0r}(x'_0)}+\kappa r$ and using Lemma~\ref{lem:jets} gives
\be\lb{perturbation}
r\sum_{j=0}^2\|\widehat{\bm g}_j\|_{C_r^{m-1,\gamma}(\overline{\Omega_r^j(x'_0)})} +\sum_{j=0}^2\langle |v_r|^2\rangle_{\Omega_r^j(x'_0)}^{1/2}\le C_mRM\Bigl(\frac rR\Bigr)^{m+\gamma}.
\ee
Assume $\ell_0\le C_0\sqrt{\varepsilon+|x'_0|^2}$ with $c_0\le c/C_0$, or $\ell_0\le C_0\lambda_-$. Put
\[
\ell_n=2^{-n}\ell_0\ge h(x'_0),\qquad
 w_{\ell_n}=u-P-v_{\ell_n}.
\] The difference $w_{\ell_n}-w_{\ell_{n-1}}=v_{\ell_{n-1}}-v_{\ell_n}$ solves the homogeneous equation on $\Omega_{\ell_n}(x'_0)$. By~\eq{perturbation} and volume comparison its oscillation is at most $C_mRM(\ell_n/R)^{m+\gamma}$. Theorem~\ref{thm:joined} or~\ref{thm:material} gives on the reduced patches, for $j\ge1$,
\[
|D^jw_{\ell_0}|\le C_j \ell_0^{-j}\operatorname{osc}_2(w_{\ell_0};\Omega_{\ell_0}(x'_0)),\qquad |D^j(w_{\ell_n}-w_{\ell_{n-1}})|\le C_{m,j}MR^{1-j}\Bigl(\frac{\ell_n}{R}\Bigr)^{m+\gamma-j}.
\]

{At $x=(x_1,x'_0)$ let $d\le\ell_0/2$ be the vertical depth, zero in the gap. Put $s=\max\{h(x'_0),d\}$. Fix $\Lambda_m$ so that for $\ell_n\ge \Lambda_ms$ the reduced patches through order $m+1$ contain $B_{cs}(x)$. If $\ell_0\ge \Lambda_ms$, stop at the last such $\ell_J$, so $\Lambda_ms\le\ell_J<2\Lambda_ms$.

Take $t$ comparable to $s$ with $x\in B_{t/2}(z)$ and $B_{2t}(z)\subset\Omega_{\ell_J}(x'_0)$. At depth $d>h(x'_0)$ use an interior ball. Otherwise $h\ge s/2$ for $|x'-x'_0|\le cs$, so one may use an interior ball or center at a face without meeting the other.

Since $|\Omega_{\ell_J}^j(x'_0)|\le C_ms^3$ and $t\le\ell_J<2\Lambda_ms$,~\eq{perturbation} bounds $t^{-3/2}\|v_{\ell_J}\|_{L^2(B_{2t}(z))}$ and $t$ times the scaled data norm there by $C_mRM(s/R)^{m+\gamma}$. Interior estimates or~\eq{sourced} yield
\[
 \max_{0\le j\le2}\|v_{\ell_J}\|_{C_s^{m,\gamma}(\overline{B_{cs}(x)\cap\cB_j})}
\le C_mRM\Bigl(\frac sR\Bigr)^{m+\gamma}.
\]
Differentiate $u-P=w_{\ell_0}+\sum_{n=1}^J(w_{\ell_n}-w_{\ell_{n-1}})+v_{\ell_J}$ to order $m$. Since $s\le\ell_0$ and $\sum_{n=1}^J(\ell_n/R)^\gamma\le C_\gamma(\ell_0/R)^\gamma$, we obtain}
\be\lb{summation}
\ell_0^m|D^m(u-P)|\le C_m\bigg[\operatorname{osc}_2(w_{\ell_0};\Omega_{\ell_0}(x'_0))+RM\Bigl(\frac{\ell_0}{R}\Bigr)^{m+\gamma}\bigg].
\ee
If $\ell_0<\Lambda_ms$, then $s$ is comparable to $\ell_0$. Use the same chart for $u-P$, subtracting a minimizing constant for $w_{\ell_0}$ and using~\eq{perturbation} for $v_{\ell_0}$.

\begin{theorem}[Geometric-scale estimates with data]\lb{thm:source}
Under the geometric assumptions of Theorem~\ref{thm:joined}, let $m\ge1$, $0<\gamma<1$ and $c_u\in\bR$. If $u\in H^1(\Omega)$ solves~\eq{equation} with $\sum_{j=0}^2\|\bm g_j\|_{C_R^{m-1,\gamma}(\overline{\Omega_R^j(x'_0)})}\le M$, then
\[
{\max_{0\le j\le2}\|u_j-c_u\|_{C_R^{m,\gamma}(\overline{\Omega_{R/2}^j(x'_0)})}}\le C_m\bigg(\sum_{j=0}^2\langle|u-c_u|^2\rangle_{\Omega^j}^{1/2}+RM\bigg).
\]
The constant depends only on $m,\gamma,C_0$, the radii and the fixed patch factors.
\end{theorem}

\begin{proof}
Normalize $\sum_j\langle|u-c_u|^2\rangle_{\Omega^j}^{1/2}+RM\le1$. Take $x\in\Omega_{\tau R}(x'_0)$ with $0<\tau<1$ fixed. If $R\le C(\varepsilon+|x'_0|^2)$, the faces are separated by at least $cR$. Use~\eq{sourced} or interior estimates at scale $c'R$ and suprema for distant pairs. {Otherwise we first bound the gradient for $m=1$, recentering at $x'$.} Choose $c$ small, then $C$ large, so
$\Omega_{\ell_0}(x')\subset\Omega$ and $h(x')\le\ell_0=cR\le C_0\sqrt{\varepsilon+|x'|^2}$. At depth $\ge\ell_0/2$ use interior estimates. Elsewhere Lemma~\ref{lem:jets} with $N=0$, $U=\Omega$ gives $|\nabla P|+|D^2P|\le CM$. Since $ch(x'_0)\le h\le Ch(x'_0)$, phasewise volume comparison, $RM\le1$ and~\eq{perturbation} give $\operatorname{osc}_2(w_{\ell_0};\Omega_{\ell_0}(x'))\le C$. Thus~\eq{summation} gives $R|\nabla u|\le C$. Integrating on a slightly larger patch along paths of length $O(R)$ in each phase gives $|u-c_u|\le C$.

For $x,y$ in phase $j$ put $d_*=|x-y|$. Let $x$ have the larger depth $d$, set $s=\max\{h(x'),d\}$ and correct at $x'$ for both points. Fix $K_\tau$ large and $c_\tau$ small. For $d_*\ge c_\tau\ell_0/K_\tau$ use the gradient bound. For smaller $d_*$ with $s>\ell_0/K_\tau$ a single interior or interface estimate suffices. Otherwise stop at the last $\ell_J\ge K_\tau\max\{s,d_*\}$. Both points lie in $\Omega_{\ell_J/2}(x')$. In each retained patch the flattened segment pulls back to a path of length $\le Cd_*$ by Subsection~\ref{sec:neck}. Integrating the homogeneous Hessian bounds gives
\[
\frac{Cd_*}{\ell_0^2}+\frac{CMd_*}{R^\gamma}\sum_{n=1}^J\ell_n^{\gamma-1}\le C'\biggl(\frac{1}{\ell_0^{1+\gamma}}+\frac{M}{R^\gamma}\biggr)d_*^\gamma\le\frac{C''}R\Bigl(\frac{d_*}R\Bigr)^\gamma.
\]
If $d_*\le c_\tau s$, then $K_\tau s\le\ell_J<2K_\tau s$. The local estimate used in~\eq{summation} gives on $U=B_{cs}(x)\cap\cB_j$ containing both points
\[
s\|\nabla v_{\ell_J}\|_{L^\infty(U)}+s^{1+\gamma}[\nabla v_{\ell_J}]_{C^\gamma(\overline U)}\le CMs\Bigl(\frac sR\Bigr)^\gamma.
\]
{Otherwise $\ell_J\le C_\tau d_*$. Apply the preceding gradient bound to $v_{\ell_J}$ with $c_u=0$. Dividing~\eq{perturbation} at $m=1$, $r=\ell_J$ by $\ell_J$ gives $|\nabla v_{\ell_J}|\le CM(\ell_J/R)^\gamma\le C_\tau M(d_*/R)^\gamma$ at both points.} The correction costs at most $CMd_*\le CM(d_*/R)^\gamma$.

\textit{Higher derivatives.} Use the chart and sets $\widetilde\Omega_t,\widetilde\Omega_t^\ell$ of Theorem~\ref{thm:joined} at scale $R\ge2(\varepsilon+|x'_0|^2)$. Its geometric assumptions hold at $t_qR$, $t_q=1-q/(2m)$, $0\le q\le m$. For $V=(u-c_u)\circ\Phi$ the coefficients and data are $k_\ell\bA_\ell$ and $k_\ell\widetilde{\bm g}_\ell$ with
\[
\widetilde{\bm g}_\ell=R(\tdet\bJ_\ell)\bJ_\ell^{-1}(\bm g_\ell\circ\Phi),\qquad
\|\widetilde{\bm g}_\ell\|_{C^{m-1,\gamma}(\overline{\widetilde\Omega^\ell})}\le C_mRM.
\]
For $2\le q\le m$ take $t=t_{q-1}$, $\beta_1=0$ and $|\beta|=q-1$. {We use Lemma~\ref{lem:layers} only to justify $D^\beta V\in H^1(\widetilde\Omega_t)$. In~\eq{tangential} the factor $k_\ell$ is common to all terms of the datum $k_\ell\widetilde{\bm g}_{\ell,\beta}$, so}
\[
\|\widetilde{\bm g}_{\ell,\beta}\|_{C^\gamma(\overline{\widetilde\Omega_t^\ell})}\le C_m\big(RM+{\max_{0\le j\le2}\|V\|_{C^{q-1,\gamma}(\overline{\widetilde\Omega_t^j})}}\big).
\]
Returning to physical variables gives normalized data $[\bJ_\ell\widetilde{\bm g}_{\ell,\beta}/(R\det\bJ_\ell)]\circ\Phi^{-1}$. By induction and the Jacobian bounds, their $C_{tR}^\gamma(\overline{\Omega_{tR}^\ell(x'_0)})$ norms times $tR$ and $\|D^\beta V\|_{L^\infty(\widetilde\Omega_t)}$ are bounded by $C_m$. The first-order estimate for $(D^\beta V)\circ\Phi^{-1}$ with $\tau=t_q/t$ controls order $q$ with at most one normal index. Cancel $k_\ell$ in each strip and differentiate~\eq{normal} $q-2$ times. The terms of order $q$ on the right have fewer normal indices.\qedhere
\end{proof}

\begin{theorem}[Conductivity-scale estimates with data]\lb{thm:matdata}
Let $m\ge1$, $0<\gamma<1$, $C_0\ge1$, $0<k_i\le1$ and $\sqrt\varepsilon\le R\le\min\{R_0,C_0\lambda_-\}$. If $u\in H^1(\Omega_R)$ solves~\eq{equation} with $\sum_{j=0}^2\|\bm g_j\|_{C_R^{m-1,\gamma}(\overline{\Omega_R^j})}\le M$, then
\be\lb{materiald}
R^m\max_{0\le j\le2}\|D^m u_j\|_{L^\infty(\Omega_{R/2}^j)}\le C_m(\operatorname{osc}_2(u;\Omega_R)+RM).
\ee
The constants depend only on $m,\gamma,C_0$, the radii and patch factors.
\end{theorem}
\begin{proof}
Fix $x\in\Omega_{R/2}$ and take $x'_0=x'$, $\ell_0=R/2$. Then $\Omega_{\ell_0}(x')\subset\Omega_R$ and $|\Omega_R^j|\le C|\Omega_{\ell_0}^j(x')|$ since $\varepsilon\le R^2$ and the mean gap on both disks is comparable to $R^2$. At depth $\ge R/4$ or if $h(x')>R/2$, use interior estimates or~\eq{sourced} at scale $cR$. Such a chart meets at most one face and $|\Omega_R^j|\le CR^3$ controls the local averages.
Otherwise apply Lemma~\ref{lem:jets} with $N=m-1$, $U=\Omega_R$ and $\max\{\sqrt\varepsilon,|x'|\}\le R$. Then $R^m|D^mP_j|\le C_mRM$. Continuity and $|\nabla P_j|\le C_mM$ along paths of length $O(R)$ across the faces give $\operatorname{osc}_2(P;\Omega_{\ell_0}(x'))\le C_mRM$. By volume comparison and~\eq{perturbation}, $\operatorname{osc}_2(w_{\ell_0};\Omega_{\ell_0}(x'))\le C_m(\operatorname{osc}_2(u;\Omega_R)+RM)$. Since $h(x')\le\ell_n\le C_0\lambda_-$, Theorem~\ref{thm:material} applies throughout. Use~\eq{summation} with $\ell_0=R/2$ and add back $P$.
\end{proof}

\section{Oscillation decay at low conductivities}\lb{sec:soft}
Keep $0<k_i\le1$, $r_1+r_2=1$ and write $a=a_{k_1,k_2}$. {We prove oscillation decay with the growth exponent $\alpha$ of $W_i^-$ in~\eq{harmonic1} and then apply Theorems~\ref{thm:source} and~\ref{thm:matdata}.}

\subsection{Comparison with the first angular mode}
Write $x'=\rho(\cos\theta,\sin\theta)$, $u_{\rm av}=\langle u\rangle_{S^1}$ and $u_\perp=u-u_{\rm av}$. At fixed $(x_1,\rho)$ use $\rd\theta/(2\pi)$ and $\|v\|_{H^\ell(S^1)}^2=\sum_{j=0}^\ell\|\pa_\theta^jv\|_{L^2(S^1)}^2$. In the next lemma $\cP$ denotes the meridian section of a rotationally invariant domain, locally Lipschitz off the axis. There $\nabla=\nabla_{x_1,\rho}$ and $\mathscr L_1v=\rho^{-1}\Div(\rho a\nabla v)-a\rho^{-2}v$.
\begin{lemma}[Comparison of angular modes]\lb{lem:angular}
{Let $u$ solve the homogeneous transmission problem. For an integer $\ell\ge0$ suppose $U=(\pa_\theta^ju_\perp)_{j=0}^\ell$ has finite three-dimensional Dirichlet energy, including the angular term $\int_\cP a\rho^{-1}\|\pa_\theta U\|_{L^2(S^1)}^2$. Then $\cQ_\ell:=\|u_\perp\|_{H^\ell(S^1)}$ satisfies $\mathscr L_1\cQ_\ell\ge0$ up to the axis. For smooth $\eta\ge0$ compactly supported away from the artificial boundary,
\[
 \int_\cP a\biggl(\rho\nabla\cQ_\ell\cdot\nabla\eta+\frac{\cQ_\ell\eta}{\rho}\biggr)\le0.
\] Let $\varphi>0$ off the axis satisfy $\mathscr L_1\varphi=0$ and $\int_\cP a(\rho|\nabla\varphi|^2+\varphi^2/\rho)<\infty$. If $\cQ_\ell\le\varphi$ in trace on the artificial boundary, then
\be\lb{comparison}
\|u_\perp\|_{H^\ell(S^1)}\le \varphi,\qquad |u_\perp|\le C\varphi\quad\text{if }\ell\ge1.
\ee}
\end{lemma}
\begin{proof}
{{Rotations preserve $a$, so each component of $U$ solves the weak equation across the interfaces. For $0\le\eta\in C_c^\infty(\cP)$ off the axis put $\cQ_{\ell,\delta}=(\|U\|_{L^2(S^1)}^2+\delta^2)^{1/2}$. The test $\eta U/\cQ_{\ell,\delta}$ is admissible by the Sobolev chain rule. Angular integration gives}
\[
 -\int_\cP \rho a\nabla \cQ_{\ell,\delta}\cdot\nabla\eta
 =\int_\cP\frac{a\eta}{\cQ_{\ell,\delta}}
 \Bigl[\rho\big(\|\nabla U\|_{L^2(S^1)}^2-|\nabla \cQ_{\ell,\delta}|^2\big)
 +\frac{\|\pa_\theta U\|_{L^2(S^1)}^2}{\rho}\Bigr]
 \ge\int_\cP\frac{a\eta\cQ_\ell^2}{\rho \cQ_{\ell,\delta}}.
\]
Cauchy--Schwarz gives $|\nabla\cQ_{\ell,\delta}|\le\|\nabla U\|_{L^2(S^1)}$. Since $\langle U\rangle_{S^1}=0$, Poincar\'e gives $\cQ_\ell\le\|\pa_\theta U\|_{L^2(S^1)}$. Hence $\cQ_\ell$ has finite energy. Let $\delta\to0$ by dominated convergence on the left and monotone convergence on the right.

{Take smooth $0\le\chi_s\le1$ equal to one for $\rho\ge2s$, $|x|\le1/s$, zero for $\rho\le s$ or $|x|\ge2/s$, with $\rho|\nabla\chi_s|\le C$. Testing with $\chi_s\eta$ gives an error $O_\eta((\int_{s<\rho<2s}\rho a|\nabla\cQ_\ell|^2)^{1/2})=o(1)$ since $\int_s^{2s}\rd\rho/\rho=\log2$. Apply Fatou's lemma at the axis.

Set $v=(\cQ_\ell-\varphi)_+$. Its zero trace allows us to test the difference with $\chi_s^2v$ by density off the axis. Young's inequality gives
\[
 \int_\cP a\chi_s^2\bigl(\rho|\nabla v|^2+v^2/\rho\bigr)
 \le 4\int_\cP a\rho v^2|\nabla\chi_s|^2\longrightarrow0,
\]
since $av^2/\rho\in L^1(\cP)$. Thus $v=0$. Apply $H^1(S^1)\hookrightarrow L^\infty(S^1)$.}\qedhere}
\end{proof}

\subsection{The transverse comparison field}
Use the unit field $H=x_2$ in the rescaled variables. By~\eq{green} and~\eq{incidence}, $u_-=x_2V_-(x_1,\rho)=\rho V_-\cos\theta$. Write $V_{j,-}=V_-|_{\cB_j}$, $s_i=|x-\bm o_i|$ and $\cos\psi_i=(x-\bm o_i)\cdot\nu_i^*/s_i$ for $s_i>0$. For Legendre polynomials $P_n$ with $P_n(1)=1$ put $P_n^\perp=2P^\prime_{n+1}/((n+1)(n+2))$ (cf.~\cite[Section~7.33]{S75}). Then
\be\lb{gegenbauer}
{\frac{\cP_n^-(\bm y_i)}{r_i^n}=x_2\Bigl(\frac{s_i}{r_i}\Bigr)^n} P_n^\perp(\cos\psi_i),\qquad
|P_n^\perp(\cos\psi)|\le C[1+(n+1)\sin\psi]^{-3/2}.
\ee
{At $s_i=0$ take $s_i^nP_n^\perp(\cos\psi_i)$ by continuity. With $\zeta=\cos\psi+\ri\sin\psi\cos\phi$, differentiating $\cZ_{n+2}$ in $y_2$ and integrating by parts gives}
\[
 P_n^\perp(\cos\psi)=2\fint_0^{2\pi}\sin^2\phi\,\zeta^n\,\rd\phi,\qquad
 \sin\psi\,P_n^\perp(\cos\psi)=-\frac{2\ri}{n+1}\fint_0^{2\pi}\cos\phi\,\zeta^{n+1}\,\rd\phi.
\]
{The first formula gives $|P_n^\perp|\le1$. If $(n+1)\sin\psi\ge4$, remove the arcs $|\sin\phi|\le[(n+1)\sin\psi]^{-1/2}$. Their contribution to the last average is $O([(n+1)\sin\psi]^{-1/2})$. On the remaining arcs integrate by parts using $\pa_\phi\zeta^{n+2}=-\ri(n+2)\sin\psi\sin\phi\,\zeta^{n+1}$. {The endpoint values and total variation of $\cot\phi$ are $O(\sqrt{(n+1)\sin\psi})$, proving~\eq{gegenbauer}.}}

{Lift the balls and $a$ to $\bR^5$ with unchanged centers and radii. For $\rho=|z|$, $z\in\bR^4$,}
\be\lb{laplacian}
\Delta_{\bR^3}(x_2 V_-)=x_2\Bigl(\pa_1^2+\pa_\rho^2+\frac3\rho\pa_\rho\Bigr)V_-=x_2\Delta_{\bR^5}V_-.
\ee
{By~\eq{laplacian}, the polynomial $\cP_n^-(\bm y_i)/(r_i^nx_2)$ in $x_1,\rho^2$ is harmonic in $\bR^5$. Inversion scales $x_2$ by $(r_i/s_i)^2$, giving the five-dimensional Kelvin factor $(r_i/s_i)^3$. By~\eq{gegenbauer} both profiles are bounded on $|s_i-r_i|\le r_i/(2n+2)$. Interior estimates give derivative bounds $C_j(n+1)^j$ on $S_i$, so~\eq{resolvent} justifies termwise traces at fixed gap. Divide the transmission conditions by $x_2\ne0$, using $\pa_{\nu_i}x_2=x_2/r_i$ and $\nu_0=-\nu_i$. By continuity $V_-$ has a common trace up to the poles and satisfies}
\be\lb{normals}
\pa_{\nu_0}V_{0,-}+k_i\pa_{\nu_i}V_{i,-}={\frac{(1-k_i)V_-}{r_i}}\qquad\text{on }S_i.
\ee
\begin{theorem}[The transverse comparison field]\lb{thm:transversecomparison}
In the matrix neck and in each ball near its facing pole, including the interfaces,
\be\lb{quotient}
{\frac{1}{C}}(\lambda_-+|x|)^{\alpha-1}\le V_-(x_1,\rho)\le C(\lambda_-+|x|)^{\alpha-1}.
\ee
{Here $C$ is independent of $\varepsilon,k_1,k_2$. Since $\lambda_-\ge\sqrt\varepsilon$, $|x|$ may be replaced by $|x-\bm z_i^*|$ in ball $i$ or by $\rho$ in the gap, where $|x_1|\le C(\varepsilon+\rho^2)$.}
\end{theorem}
\begin{proof}
For $x_2>0$, $\Div(a\nabla x_2)=\sum_i(1-k_i)(x_2/r_i)\delta_{S_i}\ge0$, where $\delta_{S_i}$ is surface measure. Oddness,~\eq{incident} and comparison on expanding half-balls give $u_-\ge x_2$, hence $V_-\ge1$. By~\eq{normals}, $-\Div(a\nabla V_-)$ in $\bR^5$ has nonnegative density $(1-k_i)V_-/r_i$ on each lifted sphere.

{\textit{Upper bound.} With $\theta_{i,n}^-$ from~\eq{transfer} and $t_{i,n}$ from~\eq{multiplier},~\eq{green} and~\eq{incidence} give}
\[
V_{0,-}=1+\sum_{i,n}\theta_{i,n}^-\widehat h_{i,n}^-{\Bigl(\frac{r_i}{s_i}\Bigr)}^{n+3}P_n^\perp(\cos\psi_i),\qquad
V_{i,-}=\sum_nt_{i,n}\widehat h_{i,n}^-{\Bigl(\frac{s_i}{r_i}\Bigr)}^nP_n^\perp(\cos\psi_i).
\]
{For $0\le\xi\le1$,~\eq{gegenbauer}, $\sin\psi_i\ge c\rho$ and $\xi^n(1+n(1-\xi))\le1$ give $\xi^n|P_n^\perp|\le C/[1+(n+1)(1-\xi+\rho)]$. Since $0\le\theta_{i,n}^-\le1$ and $1\le t_{i,n}\le2$, apply~\eq{weights} with $t=\rho$ in the gap and $t=1-s_i/r_i+\rho\ge c|x-\bm z_i^*|$ near the pole inside $\cB_i$.}

{\textit{From the axis to the sphere.} Put $\bm x(r)=\bm z_1^*-r\bm e_1$. For $\lambda_-\le r\le r_*\le r_1/2$, $(1-r/r_1)^n\ge e^{-2C/r_1}$ on $1/r\le n\le C/r$. Since $P_n^\perp(1)=1$, positivity and~\eq{tail} at $p=0$ give
\be\lb{radiald}
V_-(\bm x(r))=\sum_nt_{1,n}\widehat h_{1,n}^-{\biggl(1-\frac{r}{r_1}\biggr)}^n\ge cr^{\alpha-1}.
\ee
On the first lifted sphere set $t=|y-\bm z_1^*|$. As $|y-\bm x(s)|^2=s^2+(1-s/r_1)t^2$, the Poisson kernel $K_s$ at $\bm x(s)$ satisfies $cs\le(s+t)^5K_s(y)\le Cs$ for $0<s\le r_1/2$. For $A\ge2$ and $Ar$ small, $K_r\le CA^{-4}K_{r/A}$ on $t<r/A$ and $K_r\le CA^{-1}K_{Ar}$ on $t>Ar$. Since $V_-(\bm x(s))\le Cs^{\alpha-1}$ even for $s<\lambda_-$, positivity and Poisson's formula give
\be\lb{barrier}
\int_{t\notin[r/A,Ar]}\! V_-K_r\,\rd S
\le C\biggl[A^{-4}\Bigl(\frac rA\Bigr)^{\alpha-1}+A^{-1}(Ar)^{\alpha-1}\biggr]
=C(A^{-3-\alpha}+A^{\alpha-2})r^{\alpha-1}.
\ee
Fix $A$ large, then $r_*$ small, so~\eq{barrier} is at most $V_-(\bm x(r))/2$ by~\eq{radiald}. On $r/A\le t\le Ar$, $\rho=t\sqrt{1-t^2/(4r_1^2)}\ge t/2$. Since $\int K_r\,\rd S=1$, some $\rho=s$ there satisfies
\be\lb{barrier1}
cr\le s\le Cr,\qquad V_-(\zeta_1(s,0),s)\ge cr^{\alpha-1}.
\ee

\textit{Across the gap.} At $x'_0=(s,0)$ set $R=\sqrt{\varepsilon+s^2}$, so $cr\le s\le R\le Cr$. The upper bound gives $|u_-|\le C\rho^\alpha\le Cr^\alpha$ on $\Omega_R(x'_0)$. Theorem~\ref{thm:joined} with $c_u=0$, $C_0=1$ gives $|\pa_1V_-|=|\pa_1u_-|/s\le Cr^{\alpha-2}$ along $x'=x'_0$ for $|x_1|\le R/2$. Fix $0<2\tau<c$ small, then reduce $r_*$ so $|\zeta_i(x'_0)|\le Cr^2\le\tau r$. For $|x_1|\le\tau r$ the loss is at most $2C\tau r^{\alpha-1}$, less than half the bound in~\eq{barrier1}. By rotation $V_-\ge cr^{\alpha-1}$ on the side of $\mathcal C_r=\{(x_1,z):|x_1|<\tau r,\ |z|<s\}$.

For $p$ on the end disk $x_1=(-1)^i\tau r$ and $q$ on its rim, $|p-\bm o_i|\le|q-\bm o_i|=r_i-\tau r+O(r^2)\le r_i-\tau r/2$ since $\varepsilon+s^2\le Cr^2$. For $y$ on the lifted $S_i$, $|p-y|\le|q-y|+2s\le (1+4s/(\tau r))|q-y|$. Hence by Poisson's formula $V_-(p)\ge(1+4s/(\tau r))^{-5}V_-(q)\ge c_\tau r^{\alpha-1}$. Testing the lifted inequality with $\eta=(cr^{\alpha-1}-V_-)_+\in H^1_0(\mathcal C_r)$ for small $c$ gives $0\le-\int_{\mathcal C_r}a|\nabla\eta|^2$. Since $a>0$, $\eta=0$ and
\be\lb{barrier4}
 V_-\ge cr^{\alpha-1}\quad\text{in }\mathcal C_r\supset B_{\tau r}(0).
\ee
Use~\eq{barrier4} with $r=(\lambda_-+|x|)/\tau$ if $r\le r_*$ and $V_-\ge1$ otherwise.}
\end{proof}

\subsection{Decay of the angular components}
\leavevmode {Fix $0<c_0\le1$ and take $R_0$ small enough for~\eq{quotient} on $\Omega_{2R_0}$ when $\varepsilon\le R_0^2$. For $\sqrt\varepsilon\le r\le R_0$,
\[
 c r(\lambda_-+r)^{\alpha-1}\le\operatorname{osc}_2(u_-;\Omega_r)\le C r(\lambda_-+r)^{\alpha-1}.
\]
Since $u_-=x_2V_-$ is odd in $x_2$, it has mean zero on each $\Omega_r^j$ and zero minimizes~\eq{oscillation}. By~\eq{quotient}, $|u_-|\le C\rho(\lambda_-+\rho)^{\alpha-1}\le Cr(\lambda_-+r)^{\alpha-1}$. On $\Omega_r^1$, $|x|\le Cr$ since $\varepsilon\le r^2$, so $V_-\ge c(\lambda_-+r)^{\alpha-1}$. The lower bound follows from $\langle x_2^2\rangle_{\Omega_r^1}=\langle x_2^2\rangle_{B'_{c_0r}}=c_0^2r^2/4$, as each vertical fiber has length $r$.}

\begin{theorem}[Nonzero angular modes]\lb{thm:angular}
Let $u$ solve the homogeneous transmission problem on $\Omega_{2R}$, $C_{\mathrm{ang}}\lambda_-\le R\le R_0$, with $C_{\mathrm{ang}}$ fixed and large. For every integer $\ell\ge0$,
\be\lb{tracea}
\|u_\perp\|_{H^\ell(S^1)}\le C_\ell{\frac{\rho}{R}}\operatorname{osc}_2(u;\Omega_{2R})\quad\text{on the artificial boundary of }\Omega_R,
\ee
\be\lb{angulare}
|u_\perp|+\|u_\perp\|_{H^\ell(S^1)}\le C_\ell R^{-\alpha}\operatorname{osc}_2(u;\Omega_{2R})\,\rho(\lambda_-+|x|)^{\alpha-1}\quad\text{in }\Omega_R.
\ee
\end{theorem}
\begin{proof}
{For nonconstant $u$, normalize $\operatorname{osc}_2(u;\Omega_{2R})=1$ with minimizer zero. At $\rho=c_0R$ take $\eta=c_0/4$, so $\varepsilon+\rho^2\le\eta R\le\sqrt{\varepsilon+\rho^2}$ for small $R$. Use Theorem~\ref{thm:joined} at scale $\eta R$ with fixed small aperture. As in $\Omega_{2R}$, volumes scale as $R^4$ in the gap and $R^3$ in the balls. At depth $\ge\eta R/2$ use interior balls of radius $c\eta R$. Thus $|D^ju|\le C_jR^{-j}$ on $\pa\Omega_R$. Since $\pa_\theta=x_2\pa_3-x_3\pa_2$, $|\pa_\theta^ju|\le C_j\rho/R$ for $j\ge1$. Circle Poincar\'e gives~\eq{tracea}.

At fixed gap we use Lemma~\ref{lem:oneinterface} and matching tangential traces only to infer $\pa_\theta^ju_\perp\in H^1(\Omega_R)$. Testing the equation for $u_-=\rho V_-\cos\theta$ with $\psi(x_1,\rho)\cos\theta$ off the axis gives $\mathscr L_1(\rho V_-)=0$ across both faces. The energy of $\rho V_-$ in Lemma~\ref{lem:angular} equals $\pi^{-1}\int_{\Omega_R}a|\nabla u_-|^2$. Since $\lambda_-+|x|\le CR$ on $\pa\Omega_R$ and $\alpha<1$,~\eq{tracea} and the lower bound in~\eq{quotient} give
\[
 \cQ_{\max\{\ell,1\}}\le C_\ell\frac{\rho}{R}\le C'_\ell R^{-\alpha}\rho V_-\qquad\text{on }\pa\Omega_R.
\]
By~\eq{comparison} this controls both terms in~\eq{angulare} throughout $\Omega_R$, even for $\ell=0$. Use the upper bound in~\eq{quotient} and restore the oscillation. Only $\ell,c_0$ and the radii enter $C_\ell$.}\qedhere
\end{proof}

\begin{lemma}[Axisymmetric energy decay]\lb{lem:axenergy}
{For an axisymmetric solution of $\Div(a\nabla u)=0$ in $B_R(0)$, set $E(r):=\int_{B_r}a|\nabla u|^2$. Then, for $0<r<R$,}
\be\lb{energya}
E(r)\le\Big(\frac{r}{R}\Big)^{2\sqrt2}E(R)=\Big(\frac{r}{R}\Big)^{2+2\alpha}E(R).
\ee
\end{lemma}
\begin{proof}
{On each hemisphere $\pa B_r\cap\{(-1)^ix_1>0\}$, $a$ is nonincreasing in $t=|x_1|/r$ since $|x-\bm o_i|^2=r^2+|\bm o_i|^2-2r|\bm o_i|t$ and $k_i\le1$. For $f\in AC_{\rm loc}([0,1))$ with $f(0)=0$, integrate $|f(t)|^2\le t\int_0^t|f'(s)|^2\,\rd s$ against $2a(t)\,\rd t$. Tonelli's theorem and $a(t)\le a(s)$ for $s\le t$ give
\be\lb{poincare1}
 2\int_0^1a(t)|f(t)|^2\,\rd t\le\int_0^1|f'(s)|^2\int_s^1 2t a(t)\,\rd t\,\rd s
 \le\int_0^1(1-s^2)a(s)|f'(s)|^2\,\rd s.
\ee
For a.e.~$r$, the axisymmetric slice $u|_{\pa B_r}\in H^1(\pa B_r)$ has an $H^1_{\rm loc}(-1,1)$ profile in $x_1/r$, hence a common equatorial value $u_{\rm eq}(r)$. Apply~\eq{poincare1} to $u-u_{\rm eq}(r)$ on each hemisphere. Since $\rd S=r^2\,\rd t\,\rd\theta$ and $r^2|\nabla_\tau u|^2=(1-t^2)|\pa_tu|^2$, we obtain
\be\lb{poincare2}
 \int_{\pa B_r}a|u-u_{\rm eq}(r)|^2\,\rd S\le\frac{r^2}{2}\int_{\pa B_r}a|\nabla_\tau u|^2\,\rd S.
\ee
Test with $\chi$ and $\chi u$, where the radial cutoff $\chi$ falls linearly from one to zero on $r<|x|<r+\delta$. As $\delta\to0$, coarea and Lebesgue differentiation give $\int_{\pa B_r}a\pa_ru\,\rd S=0$ for a.e.~$r$ and, by~\eq{poincare2},
\[
 E(r)=\int_{\pa B_r}a(u-u_{\rm eq}(r))\pa_ru\,\rd S
 \le\frac r{\sqrt2}\left(\int_{\pa B_r}a|\nabla_\tau u|^2\,\rd S\int_{\pa B_r}a|\pa_ru|^2\,\rd S\right)^{1/2}
 \le\frac{rE'(r)}{2\sqrt2}.
\]
The last step uses the arithmetic--geometric mean inequality and $E'(r)=\int_{\pa B_r}a|\nabla u|^2\,\rd S$. Hence $(r^{-2\sqrt2}E(r))'\ge0$ a.e., proving~\eq{energya} by local absolute continuity.\qedhere}
\end{proof}

{Thus $E(r)^{1/2}/r$ decays with the exponent $\alpha$ of the first angular mode. Gap averages and face traces transfer this decay to all phases without division by $k_i$.}

\begin{prop}[Oscillation of the angular mean]\lb{prop:axis}
{Let $\max\{\sqrt\varepsilon,\kappa\}\le R\le R_0$ and let $u$ be an axisymmetric solution of $\Div(a\nabla u)=0$ in $B_{4R}$. Take $c_0=1$, $\Sigma_{i,t}=S_i\cap\Omega_t$ and $\bar u_{\rm gap}(t)=\langle u_{\rm gap}\rangle_{B'_t}$. {For $\sqrt\varepsilon\le r\le R$ and $c_*\in\bR$,}
\[
\sum_{j=0}^2\langle |u-\bar u_{\rm gap}(r)|^2\rangle_{\Omega_r^j}^{1/2}+\sum_i\langle |u-\bar u_{\rm gap}(r)|^2\rangle_{\Sigma_{i,r}}^{1/2}\le C\Bigl(\frac rR\Bigr)^\alpha\max_j\langle|u-c_*|^2\rangle_{B_{4R}\cap\cB_j}^{1/2}.
\]
{The constant depends only on the radii.}}
\end{prop}
\begin{proof}
{Subtract $c_*$ and normalize the maximum on the right to one. Since $|B_{4R}\cap\cB_0|\le CR^4$ and $\kappa\le R$, Caccioppoli gives $E(2R)\le CR^{-2}(R^4+\kappa R^3)\le C'R^2$. For $r\le t\le R$, $|\zeta_i|\le Ct^2$ on $B'_t$, so $\Omega_t\subset B_{2t}$. By~\eq{energya}, $E(u;\Omega_t)\le E(2t)\le Ct^2(t/R)^{2\alpha}$. Now $\langle h\rangle_{B'_t}\ge t^2$ and $\rd S\le C\,\rd x'$, so~\eq{poincare} gives
\be\lb{averaged}
 \langle |u_{\rm gap}-\bar u_{\rm gap}(t)|^2\rangle_{B'_t}+\langle |u-\bar u_{\rm gap}(t)|^2\rangle_{\Omega_t^0}+
 \sum_i\langle |u-\bar u_{\rm gap}(t)|^2\rangle_{\Sigma_{i,t}}
 \le C\Bigl(\frac{t}{R}\Bigr)^{2\alpha}.
\ee
For $s=\max\{r,t/2\}$, $|\bar u_{\rm gap}(s)-\bar u_{\rm gap}(t)|\le 2\langle|u_{\rm gap}-\bar u_{\rm gap}(t)|^2\rangle_{B'_t}^{1/2}\le C(t/R)^\alpha$. Sum dyadically to $r$ ($\sum_{j\ge0}2^{-j\alpha}<\infty$), then use~\eq{averaged} and the triangle inequality on $\Sigma_{i,t}$ to obtain
\begin{align}
 |\bar u_{\rm gap}(t)-\bar u_{\rm gap}(r)|&\le C\Bigl(\frac{t}{R}\Bigr)^\alpha,\lb{means}\\
 \langle |u-\bar u_{\rm gap}(r)|^2\rangle_{\Sigma_{i,t}}^{1/2}&\le C\Bigl(\frac{t}{R}\Bigr)^\alpha,\qquad r\le t\le R.\lb{caps}
\end{align}
At $t=R$, $|\Omega_R^0|\ge cR^4$, so~\eq{averaged}--\eq{means} and normalization give $|\bar u_{\rm gap}(r)|\le C$.

Fix $i$ and set $v=u-\bar u_{\rm gap}(r)$. Since $|\Omega_R^i|=\pi R^3$, $\langle|v|^2\rangle_{\Omega_R^i}\le C$. Let $P_t$ be harmonic in $\Omega_t^i$ with trace $\chi v$ on $\Sigma_{i,t}$ and zero elsewhere, where $0\le\chi\le1$ is a smooth cutoff supported in the cap and equal to one on $\Sigma_{i,t/2}$. Since $t|\Sigma_{i,t}|\le C|\Omega_t^i|$,~\eq{poisson} and~\eq{caps} give $\langle|P_t|^2\rangle_{\Omega_t^i}^{1/2}\le C(t/R)^\alpha$. As $k_i>0$, $v-P_t$ is harmonic and vanishes on $\Sigma_{i,t/2}$. The rescaled caps are uniformly $C^2$, so the boundary gradient estimate gives
\[
 t\|\nabla(v-P_t)\|_{L^\infty(\Omega_{t/4}^i)}
 \le C\biggl[\langle|v|^2\rangle_{\Omega_t^i}^{1/2}+\Bigl(\frac{t}{R}\Bigr)^\alpha\biggr].
\]
Integrate from the cap over depth $\le\sigma t$ and use $|\Omega_{\sigma t}^i|=\sigma^3|\Omega_t^i|$ for $P_t$. For $0<\sigma<1/4$,
\[
 \Bigl(\frac{R}{\sigma t}\Bigr)^\alpha\langle |v|^2\rangle_{\Omega_{\sigma t}^i}^{1/2}
 \le C\sigma^{1-\alpha}\Bigl(\frac Rt\Bigr)^\alpha\langle |v|^2\rangle_{\Omega_t^i}^{1/2}+C\sigma^{-3/2-\alpha}.
\]
Fix $\sigma$ with $C\sigma^{1-\alpha}\le1/2$. Choose $j\ge0$ so $t=r\sigma^{-j}\in(\sigma R,R]$. By volume comparison $(R/t)^\alpha\langle|v|^2\rangle_{\Omega_t^i}^{1/2}\le C\sigma^{-3/2-\alpha}$. After $j$ steps geometric summation gives $\langle|v|^2\rangle_{\Omega_r^i}^{1/2}\le C(r/R)^\alpha$. Use~\eq{averaged} at $r$ and undo the normalization.\qedhere}
\end{proof}

\subsection{Oscillation decay and completion of Theorem~\ref{thm:general}}
\begin{lemma}[Homogeneous oscillation decay]\lb{lem:decay}
{Let $w\in H^1(\Omega_R)$ satisfy $\Div(a\nabla w)=0$. There exist $C_-,C$ depending only on $c_0$ and the radii such that for $C_-\lambda_-\le R\le R_0$,}
\be\lb{homogeneous}
\operatorname{osc}_2(w;\Omega_r)\le C{\Bigl(\frac{r}{R}\Bigr)^\alpha}\operatorname{osc}_2(w;\Omega_R),\qquad\sqrt\varepsilon\le r\le {\frac R2}.
\ee
\end{lemma}
\begin{proof}
{Set $t=c_0R/4$, $C_-=\max\{4/c_0,2C_{\mathrm{ang}}\}$. For $r>t$ use volume comparison after~\eq{oscillation}. Otherwise normalize to unit oscillation on $\Omega_R$ with minimizer zero. By rotation invariance $w_{\rm av}$ is a solution. As $B_{4t}\subset\Omega_R$, Jensen's inequality and volume comparison give $\langle |w_{\rm av}|^2\rangle_{B_{4t}\cap\cB_j}\le C$. Apply Proposition~\ref{prop:axis} at $t\ge\lambda_-$ with unit aperture and $c_*=0$. Keeping the mean over $B'_r$ and restricting to aperture $c_0$ (phase volume fractions $\ge c\,c_0^4$) gives $\operatorname{osc}_2(w_{\rm av};\Omega_r)\le C(r/t)^\alpha$. On $\Omega_r$,~\eq{angulare} at $R/2$ gives $|w_\perp|\le C(\rho/R)^\alpha\le C(r/R)^\alpha$. Subadditivity gives~\eq{homogeneous}.\qedhere}
\end{proof}
\begin{prop}[Oscillation with divergence data]\lb{prop:soft}
{Let $u\in H^1(\Omega_{R_0})$ solve $\Div(a\nabla u)=\Div\bm f$ and assume
$\operatorname{osc}_2(u;\Omega_{R_0})+\sum_{j=0}^2\|\bm g_j\|_{L^\infty(\Omega_{R_0}^j)}\le M$. With $C_-$ from Lemma~\ref{lem:decay},}
\be\lb{oscillations}
\operatorname{osc}_2(u;\Omega_r)\le CMr^\alpha,\quad C_-\lambda_-\le r\le {\frac{R_0}2},
\ee
where the phasewise mean oscillation \(\operatorname{osc}_2\) is defined in \eqref{oscillation}.
\end{prop}
\begin{proof}
{Take $R_j=2^{-j}R_0$, $0\le j\le J$, with $2r\le R_J<4r$. Let $w^{(j)}\in u+H^1_0(\Omega_{R_j})$ solve $\Div(a\nabla w^{(j)})=0$. As $\varepsilon\le R_j^2$,~\eq{remainder} applied to $u-w^{(j)}$ gives
\be\lb{outer}
 \sum_{\ell=0}^2\langle |u-w^{(j)}|^2\rangle_{\Omega_{R_j}^\ell}^{1/2}\le CMR_j.
\ee
On $\Omega_r$ write $u=w^{(0)}+\sum_{j=1}^J(w^{(j)}-w^{(j-1)})+(u-w^{(J)})$. By~\eq{outer}, $w^{(0)}$ has oscillation $\le CM$ on $\Omega_{R_0}$. Each difference solves the homogeneous equation on $\Omega_{R_j}$ with oscillation $\le CMR_j$ by~\eq{outer} and volume comparison from $2R_j$ to $R_j$. Apply~\eq{homogeneous} once to each homogeneous term since $C_-\lambda_-\le r\le R_j/2$. The remainder has oscillation $\le CMr$ by~\eq{outer} and $R_J<4r$. Summing with $\alpha<1$ and fixed $R_0$ gives
\[
 \operatorname{osc}_2(u;\Omega_r)\le CM\biggl[\Bigl(\frac{r}{R_0}\Bigr)^\alpha+r^\alpha\sum_{j=1}^JR_j^{1-\alpha}+r\biggr]\le C'Mr^\alpha.\qedhere
\]}
\end{proof}

\begin{proof}[Completion of Theorem~\ref{thm:general}]
{Theorem~\ref{thm:maximum} gives \textup{(iii)} since $\lambda_*\ge\eta$, and \textup{(ii)} unless $\lambda_*=\lambda_-$ is small. Fix $c_0$ as in Theorem~\ref{thm:source} for $C_0=1$. The phase volumes in $\Omega_{R_0}\subset D$ are bounded below, so~\eq{data} gives~\eq{oscillations} with $M=C_mM_m$.

Set $R=\rho$ in the gap and $R=|x-\bm z_i^*|$ in $\cB_i$. For $R$ and $\lambda_-$ small take $t=(4/c_0)\max\{R,C_-\lambda_-\}\le R_0/2$. If $R\le C_-\lambda_-$ then $x\in\Omega_{t/2}$, so apply Theorem~\ref{thm:matdata} at $t$ with $C_0=4C_-/c_0$. Otherwise use Theorem~\ref{thm:source} on $\Omega_\rho(x')$ in the gap and up to depth $\rho/4$, where $\rho\le R\le2\rho$ and $\varepsilon+\rho^2\le\rho$. Deeper inside, $\dist(x,S_i)\ge cR$, so use interior estimates for $\Delta u_i=\Div\bm g_i$ on $B_{cR}(x)$. By Subsection~\ref{sec:geometric} each patch lies in $\Omega_t$ with comparable volumes in each phase present. Subtract the minimizer on $\Omega_t$ to obtain
\[
 t^m|D^mu(x)|\le C_m(\operatorname{osc}_2(u;\Omega_t)+tM_m)\le C'_mM_m t^\alpha.
\]
Use $ct\le\lambda_-+R\le Ct$, $1+k_i\le2$ and~\eq{scaling}. Away from the poles use~\eq{sourced} and interior estimates for $k_i\le1$, Section~\ref{sec:hard} for $k_i\ge1$ and~\eq{mixeduniform} from Section~\ref{sec:mixed} otherwise.\qedhere}
\end{proof}

\begin{proof}[Proof of Corollary~\ref{cor:model}]
Take suprema in~\eq{upperh}--\eq{inners} for $r_i=1$, $k_i=k$ and apply Theorem~\ref{thm:general}\textup{(iii)} with $\eta=1/2$. For~\eq{equalh} use
$\lambda_\pm=\sqrt{\frac{\varepsilon}{2}}+2k^{\mp1}$ and $|L(ct)-\nobreak L(t)|\le\nobreak |\log c|$.
\end{proof}

\section{Affine fields attaining the derivative bounds}\lb{sec:sharpness}
{With the original radii take $H=x_1$ for $+$ and $H=x_2$ for $-$. We show that the moment of order $m-1$ gives the sharp rate in each phase.}
\begin{proof}[Proof of Theorem~\ref{thm:affine}]
{For $m=1$ apply Corollary~\ref{cor:midpoint} at the poles in the matrix. In the balls,~\eq{multiplier} and~\eq{affine1} give
$(1+k_i)\pa_{\nabla H}u_{i,\pm}(\bm z_i^*)\ge\|\widehat h_i^\pm\|_{\ell^1}$. Use~\eq{masses} and $\widehat h_i^\pm\ge\mathsf e_0$.

{\textit{Derivatives at the poles.} Let $m\ge2$ and $\lambda_\pm\le\rho_m:=\min\{r_*,1/(2m)\}$. For $p=m-1,m$, use~\eq{tail} at $r=\lambda_\pm$ and apply~\eq{resolvent} as in Corollary~\ref{cor:midpoint}. By~\eq{masses},
\[
 c_m\lambda_\pm^{-p}\|\widehat h_i^\pm\|_{\ell^1}
 \le\sum_{\lambda_\pm^{-1}\le n\le C/\lambda_\pm}(n+1)^p\widehat h_{i,n}^\pm
 \le\|\widehat h_i^\pm\|_{\ell^1_p}
 \le C_m\lambda_\pm^{-p}\|\widehat h_i^\pm\|_{\ell^1}.
\]
Throughout this band $n\ge2m$.} These moments justify termwise axial differentiation up to the poles. For $x=\bm o_i+r_i z\nu_i^*$, $0\le z\le1$,~\eq{incidence} gives $\pa_{\nabla H}h_i^\pm=\sum_n\widehat h_{i,n}^\pm z^n$. By~\eq{green} and~\eq{multiplier},
\[
 (1+k_i)\pa_{\nu_i^*}^p\pa_{\nabla H}u_{i,\pm}(\bm z_i^*)
 =\frac{1+k_i}{r_i^p}\sum_{n\ge p}\frac{n!}{(n-p)!}t_{i,n}\widehat h_{i,n}^\pm
 \ge c_m\lambda_\pm^{-p}\|\widehat h_i^\pm\|_{\ell^1},
\]
since $(1+k_i)t_{i,n}\ge1$ and $n!/(n-p)!\ge2^{-p}(n+1)^p$ for $n\ge2m$.

For even $p$, $\pa_1^p|x-\bm o_j|^{-n-3}=(n+3)\cdots(n+p+2)|x-\bm o_j|^{-n-3-p}$ on the gap segment for both spheres. Since $\theta_{j,n}^\pm\ge|\theta_j|/2\ge1/6$ by~\eq{transfer}, we may retain just the $i$th reflection in~\eq{green}. By~\eq{affine1},
\[
 \pa_1^p\pa_{\nabla H}u_{0,\pm}(\bm z_i^*)\ge
 \frac{1}{6r_i^p}\sum_{n\ge0}(n+1)^p\widehat h_{i,n}^\pm\ge c_m\lambda_\pm^{-p}\|\widehat h_i^\pm\|_{\ell^1}.
\]
Taking $p=m-1$ gives all interior bounds and the odd orders in the matrix by~\eq{masses}.

{\textit{Even orders in the matrix.} The two reflections have opposite signs for $p=m-1$. Take $p=m$. Set} $\mathcal D_+=-2\pa_1^{m-1}\pa_2$ and $\mathcal D_-=\pa_1^m$. At either pole,
\[
 \mathcal D_\pm u_{0,\pm}=0,\qquad \pa_2\mathcal D_\pm u_{0,\pm}=\pa_1^m\pa_{\nabla H}u_{0,\pm}\ge c_m\lambda_\pm^{-m}\|\widehat h_i^\pm\|_{\ell^1}.
\]
Indeed, $u_{0,-}$ is odd in $x_2$, while axial symmetry and harmonicity give $2\pa_2^2u_{0,+}=-\pa_1^2u_{0,+}$ on the axis. For the inequality take $p=m$ above.

Let $\gamma_i$ be the unit-speed meridian on $S_i$ with $\gamma_i(0)=\bm z_i^*$ and $\gamma_i'(0)=\bm e_2$. For $a=m+1,m+2$,~\eq{affine} and the lower bounds in~\eq{masses} give $\|D^a u_{0,\pm}\|_{L^\infty(\cB_0)}\le C_m\lambda_\pm^{1-a}\|\widehat h_i^\pm\|_{\ell^1}$. {Along $x=\gamma_i(t\lambda_\pm)$, $\mathcal D_\pm u_{0,\pm}(x)$ has derivative $\lambda_\pm\pa_2\mathcal D_\pm u_{0,\pm}(\bm z_i^*)$ at $t=0$ and second derivative bounded by $C_m\lambda_\pm^{1-m}\|\widehat h_i^\pm\|_{\ell^1}$ since $|\gamma_i''|=1/r_i$. Taylor's formula gives}
\[
 2|D^m u_{0,\pm}(x)|\ge|\mathcal D_\pm u_{0,\pm}(x)|
 \ge (c_m t-C_m t^2)\lambda_\pm^{1-m}\|\widehat h_i^\pm\|_{\ell^1}.
\]
{Fix $0<t<\min\{r_1+r_2,c_m/(2C_m)\}$, so $|x-\bm z_i^*|\le t\lambda_\pm$. By~\eq{masses} and continuity from the matrix, the lower bounds are $c'_m\lambda_+^{-m-1}/L(\lambda_+)$ and $c'_m\lambda_-^{\alpha-m}$, respectively.}

{Let $u$ solve~\eq{incident} for $H=x_1+x_2$. Since $\sigma=\diag(1,-1,1)$ preserves each phase, $2u_\pm=u\pm u\circ\sigma$ by uniqueness. For $x\in S_i$ and $j\in\{0,i\}$, orthogonality gives $|D^m u_{j,\pm}(x)|\le\max\{|D^m u_j(x)|,|D^m u_j(\sigma x)|\}$. As $\sigma$ fixes each pole, it preserves each cap.}\qedhere}
\end{proof}

\section{Uniform derivative bounds for opposite contrasts}\lb{sec:mixed}
{Cancellation between round trips removes the growth allowed by Theorem~\ref{thm:maximum}.}

{Recall the Kelvin extension and the energy norm from the proof of Lemma~\ref{lem:sphere}. For $h\in\cE_i$, expand $h(\bm o_i+r_i\omega)$ in spherical harmonics orthonormal in $L^2(S^2,\rd\omega)$, $\int_{S^2}\rd\omega=4\pi$, with coefficients $h_{\ell a}$. The interior and exterior weights $r_i\ell$ and $r_i(\ell+1)$ give}
\be\lb{mixedenergy}
{\|h\|_{\cE_i}^2=r_i\sum_{\ell\ge0,\,|a|\le\ell}(2\ell+1)|h_{\ell a}|^2.}
\ee
{The constant mode is $h(\bm o_i)$, so $\mathsf P_i h:=h-h(\bm o_i)$ projects orthogonally off constants.}
\begin{lemma}[Energy reciprocity]\lb{lem:mixedadjoint}
{For $i\ne j$ define $\cK_{ij}\colon\mathsf P_j\cE_j\to\mathsf P_i\cE_i$ by $\cK_{ij}v=\mathsf P_i(\widetilde v_j|_{\cB_i})$. For $0\le q_i\le1$, with $\cM_i=\mathsf P_i$ at $q_i=0$,}
\[
 \cK_{ij}^*=\cK_{ji},\qquad \|\cK_{ij}v\|_{\cE_i}\le\|v\|_{\cE_j},\qquad
 \frac12 I\le\cM_i\le I\quad\text{on }\mathsf P_i\cE_i.
\]
\end{lemma}
\begin{proof}
{For $v\in\mathsf P_j\cE_j$ put $w=\widetilde v_j|_{\cB_i}\in\cE_i$. Orthogonal projection and the restriction bound in the proof of Lemma~\ref{lem:sphere} give $\|\cK_{ij}v\|_{\cE_i}\le\|w\|_{\cE_i}\le\|v\|_{\cE_j}$.}
{For $h\in\mathsf P_i\cE_i$ the Dirichlet energy of $\widetilde h_i+t(\widetilde v_j-\widetilde w_i)$ is minimal at $t=0$, since the variation vanishes in $\cB_i$ and is $O(|x|^{-1})$ at infinity. Differentiating at zero, using $\mathsf P_i h=h$ and interchanging the balls, we obtain}
\[
{\langle \cK_{ij}v,h\rangle_{\cE_i}=\langle w,h\rangle_{\cE_i}=\int_{\bR^3}\nabla\widetilde v_j\cdot\nabla\widetilde h_i\,\rd x=\langle v,\cK_{ji}h\rangle_{\cE_j}.}
\]
{Finally, on degree $\ell\ge1$, $\cM_i$ acts by $\ell/(\ell+q_i)\in[1/2,1]$.}
\end{proof}

{Let $\mathscr H_i$ be $\mathsf P_i\cE_i$ with $\langle u,v\rangle_{\mathscr H_i}:=\langle\cM_i u,v\rangle_{\cE_i}$. For $A_{ij}=\cK_{ij}\cM_j\colon\mathscr H_j\to\mathscr H_i$, reciprocity gives $\langle A_{ij}u,v\rangle_{\mathscr H_i}=\langle\cM_j u,\cK_{ji}\cM_i v\rangle_{\cE_j}$. Thus, using $\cM_j^2\le\cM_j$,}
\[
A_{ij}^*=A_{ji},\qquad
\|A_{ij}u\|_{\mathscr H_i}\le\|\cM_j u\|_{\cE_j}\le\|u\|_{\mathscr H_j},\qquad
0\le A_{ij}A_{ji}\le I.
\]
Since $\mathsf P_i\cR_jh=\theta_j A_{ij}\mathsf P_jh$ on $\cB_i$, eliminating $h_j$ in~\eq{traces} gives
\be\lb{mixedresolventsystem}
(I-\theta_1\theta_2 A_{ij}A_{ji})\mathsf P_i h_i=\mathsf P_i g_i+\theta_j A_{ij}\mathsf P_j g_j,\qquad i\ne j.
\ee
{The projected round trip $\theta_1\theta_2 A_{ij}A_{ji}$ is self-adjoint and nonpositive in $\mathscr H_i$, so the inverse in~\eq{mixedresolventsystem} is contractive.}

\begin{lemma}[Iterated reflections]\lb{lem:mixedpowers}
For alternating indices $i_0,\ldots,i_l$ set $A^{(0)}=I$ and $A^{(l)}=A_{i_l i_{l-1}}\cdots A_{i_1i_0}$ for $l\ge1$. For $m\ge1$, $0<\gamma<1$ and $h\in\mathscr H_{i_0}\cap C^{m,\gamma}(\overline\cB_{i_0})$, uniformly in the gap and $q_i\in[0,1]$,
\be\lb{mixedpowers}
\|A^{(l)}h\|_{C^{m,\gamma}(\overline\cB_{i_l})}\le C_{m,\gamma}\frac{(l+1)^{m+\gamma}}{1+\log(l+2)}\|h\|_{C^{m,\gamma}(\overline\cB_{i_0})}.
\ee
\end{lemma}
\begin{proof}
{{Let $l\ge1$. Since $\cM_i$ annihilates constants, only the final projection matters. For $\cK_i\cM_i$ the derivation of~\eq{gradient} omits the factor $\theta_i$, even when $\theta_i=0$. Since $\max\{q_i,1-q_i\}t^{q_i}\le1$, the iteration in~\eq{branches} holds with each majorant $\mathscr P_i$ evaluated at $q_i=0$. In the bound preceding~\eq{words} we then have $\lambda_*=s=\sqrt{\varepsilon/(r_1+r_2)}$ and $e^{-csl}\le1$. Since $A^{(l)}h(\bm o_{i_l})=0$, for $h\in\mathscr H_{i_0}\cap C^p(\overline\cB_{i_0})$,}
\[
{\|A^{(l)}h\|_{C^p(\overline\cB_{i_l})}\le C_p\frac{(l+1)^p}{1+\log(l+2)}}
{\|h\|_{C^p(\overline\cB_{i_0})},\qquad p=m,m+1.}
\]
Assume $\|h\|_{C^{m,\gamma}(\overline\cB_{i_0})}\le1$. For $h_t(x)=h((1-t)x+t\bm o_{i_0})$, $0<t<1$, we have $\|h-h_t\|_{C^m(\overline\cB_{i_0})}\le Ct^\gamma$. On balls of radius $tr_{i_0}/2$ about the contracted points $D^mh$ oscillates by $O(t^\gamma)$, so $\|h_t\|_{C^{m+1}(\overline\cB_{i_0})}\le Ct^{\gamma-1}$ by interior estimates. For $x,y\in\overline\cB_{i_l}$ with $0<t=(l+1)|x-y|<1$, apply the two estimates to $h-h_t$ and $h_t$, respectively, to get
\[
|D^m(A^{(l)}h)(x)-D^m(A^{(l)}h)(y)|\le C\frac{(l+1)^m}{1+\log(l+2)}
 \big(t^\gamma+|x-y|(l+1)t^{\gamma-1}\big).
\]
Divide by $|x-y|^\gamma$. For $t\ge1$ use the $C^m$ bound alone.\qedhere}
\end{proof}
\begin{lemma}[An alternating resolvent estimate]\lb{lem:eulerresolvent}
Let $X\hookrightarrow Y\hookrightarrow\mathscr H$ be Banach spaces, $\mathscr H$ Hilbert, and $0\le T\le I$ self-adjoint on $\mathscr H$ with $TX\subset X$. Assume
\[
 \|v\|_Y\le C_I\|v\|_{\mathscr H}^\delta\|v\|_X^{1-\delta}\quad(v\in X),\qquad
 \|T^n\|_{X\to X}\le A(n+1)^p\quad(n\ge0),
\]
for some $0<\delta<1$ and $p\ge0$. Then, with $C=C(A,p,\delta,C_I)$,
\be\lb{abstractinterpolation}
\|(I+\Theta T)^{-1}F\|_Y\le C\|F\|_{\mathscr H}^\delta\|F\|_X^{1-\delta}\qquad(F\in X,\ 0\le\Theta\le1).
\ee
\end{lemma}
\begin{proof}
{Set $S=(I-T)/2$. Since $0\le S\le I/2$, expanding $((1+\Theta)I-2\Theta S)^{-1}$ in $\mathscr H$ gives
\[
 (I+\Theta T)^{-1}F=\frac1{1+\Theta}\sum_{n\ge0}\Bigl(\frac{2\Theta}{1+\Theta}\Bigr)^n S^nF,\qquad
 \|S^n\|_{\mathscr H\to\mathscr H}\le2^{-n}.
\]
As $S^n$ is a binomial average of $(-T)^j$, $0\le j\le n$, we have $\|S^n\|_{X\to X}\le A(n+1)^p$. Hence
\[
 \|S^nF\|_Y\le C_I A^{1-\delta}2^{-\delta n}(n+1)^{p(1-\delta)}
 \|F\|_{\mathscr H}^\delta\|F\|_X^{1-\delta}.
\]
Since $2\Theta/(1+\Theta)\le1$, the series converges absolutely in $Y\hookrightarrow\mathscr H$, proving~\eq{abstractinterpolation}.\qedhere}
\end{proof}

\begin{proof}[Proof of Theorem~\ref{thm:intromixed}]
Take $\mathscr H=\mathscr H_i$, $X=\mathscr H_i\cap C^{m,\gamma}(\overline\cB_i)$ and $Y=\mathscr H_i\cap C^m(\overline\cB_i)$ with the respective H\"older and $C^m$ norms. On degree $\ell\ge1$,~\eq{mixedenergy} gives $\|v\|_{\mathscr H_i}^2/\|\nabla v\|_{L^2(\cB_i)}^2=(2\ell+1)/(\ell+q_i)\in[3/2,3]$, so the embeddings are uniform by orthogonality. For $v\in X$,
\be\lb{mixedinterpolation}
\|v\|_{C^m(\overline\cB_i)}\le C\|v\|_{\mathscr H_i}^{\delta}\|v\|_{C^{m,\gamma}(\overline\cB_i)}^{1-\delta},\qquad
{\delta=\frac{2\gamma}{2m+2\gamma+1}>0.}
\ee
{For $x\in\overline\cB_i$ set $x_t=(1-t)x+t\bm o_i$, $0<t\le1$. For $1\le j\le m$, H\"older continuity and the interior estimate for $\nabla v$ on $B_{tr_i/2}(x_t)\subset\cB_i$ give
\[
 |D^jv(x)-D^jv(x_t)|\le Ct^\gamma\|v\|_{C^{m,\gamma}(\overline\cB_i)},\quad
 |D^jv(x_t)|\le Ct^{-j-1/2}\|\nabla v\|_{L^2(\cB_i)}.
\]
Since $v(\bm o_i)=0$, first derivatives control $v$. For $v\ne0$ sum and choose $t^{m+\gamma+1/2}=\|v\|_{\mathscr H_i}/(C_0\|v\|_{C^{m,\gamma}(\overline\cB_i)})$ {with $C_0$ the uniform embedding constant} to get~\eq{mixedinterpolation}.

Apply Lemma~\ref{lem:eulerresolvent} to~\eq{mixedresolventsystem} with $T=A_{ij}A_{ji}$ and $\Theta=-\theta_1\theta_2\in[0,1]$. By~\eq{mixedpowers} at lengths $2n$ and $1$, $\|T^n\|_{X\to X}\le C_{m,\gamma}(n+1)^{m+\gamma}$ and the $X$-norm of the right side is at most $C_{m,\gamma}{\sum_{a=1}^2\|\mathsf P_a g_a\|_{C^{m,\gamma}(\overline\cB_a)}}$. {Uniqueness in $\mathscr H_i$ identifies the Euler sum with $\mathsf P_i h_i$. Hence}}
\be\lb{mixedincoming}
\sum_i\|\mathsf P_ih_i\|_{C^m(\overline\cB_i)}\le C_{m,\gamma}\sum_i\|\mathsf P_ig_i\|_{C^{m,\gamma}(\overline\cB_i)}.
\ee
Since $D^p\mathsf P_i h_i=D^ph_i$ for $p\ge1$,~\eq{reduceddata}--\eq{reconstructionbound} give~\eq{mixeduniform}.
\end{proof}

{\textit{The mixed limit.} For $V=H$,~\eq{green}, \eq{transmit}, \eq{mixedincoming} and the reflection bound at the end of Proposition~\ref{prop:reduction} give, uniformly for $0<k_1\le1\le k_2$,}
\[
 \|D^m(u_0-H)\|_{L^\infty(\cB_0)}
 +\sum_i(1+k_i)\|D^m u_i\|_{L^\infty(\cB_i)}
 \le C_{m,\gamma}\sum_i {\|\mathsf P_i H\|_{C^{m,\gamma}(\overline\cB_i)}}.
\]
{For $j\ge1$, $q_it^{q_i+j-1}$ varies continuously in $L^1(0,1)$ up to $q_i=0$. Since $\cM_i h(\bm o_i)=0$, $\cM_i$ extends continuously to $\mathsf P_i$ at $q_i=0$ in operator norm on $C^m(\overline\cB_i)$. At fixed gap the $n$th Euler term is continuous in this space. By~\eq{mixedpowers}, \eq{mixedinterpolation} and Lemma~\ref{lem:eulerresolvent} its norm is at most $C_H2^{-\delta n}(n+1)^{(m+\gamma)(1-\delta)}$ uniformly in $\varepsilon,q_1,q_2$ for opposite contrasts. Pass to $(q_1,q_2)=(1,0)$ by dominated convergence, then use $h_i(\bm o_i)=H(\bm o_i)+(\cR_j\mathsf P_jh_j)(\bm o_i)$ in~\eq{green}. This gives $C^m_{\rm loc}$ convergence on each closed phase with the same unweighted bounds.

The limit satisfies Remark~\ref{rem:mixedlimit} by~\eq{transmission}, \eq{balance} and~\eq{transmit}. Each reflection and its gradient decay as $O(|x|^{-2})$ and $O(|x|^{-3})$ since $\cM_i h_i(\bm o_i)=0$. For the difference $v$ of two exterior solutions, Green's identity gives $\int_{\cB_0}|\nabla v|^2=-v|_{S_2}\int_{S_2}\pa_{\nu_2}v\,\rd S=0$. Decay fixes the exterior potential and its traces determine both interior fields.}

\bigskip\noindent\textbf{Acknowledgments.} The first author thanks Junhua Zhang for discussions and suggestions. H. Li was partially supported by the National Natural Science Foundation of China (Grant No.~12471191).

\section*{Declarations}

\noindent{\bf Data availability.} This is theoretical research, and no data was used or generated.

\noindent{\bf Conflict of interest.} The authors declare that they have no conflict of interest.

\noindent{\bf Declaration of AI use.} The authors used generative AI tools to edit the English and to help check parts of the mathematical exposition. The authors take responsibility for the statements, proofs, and references.

\end{document}